\documentclass[11pt]{amsart}
\usepackage[margin=1.0in]{geometry}
\usepackage{amsmath,amssymb,amsthm,mathtools,stmaryrd,microtype,xcolor,tikz,enumitem}
\usepackage[colorlinks=true,linkcolor=blue!55!black,urlcolor=blue!55!black,citecolor=blue!55!black]{hyperref}
\usepackage{booktabs,tabularx}

\newtheorem{theorem}{Theorem}[section]
\newtheorem{proposition}[theorem]{Proposition}
\newtheorem{lemma}[theorem]{Lemma}
\newtheorem{corollary}[theorem]{Corollary}
\theoremstyle{definition}
\newtheorem{notation}[theorem]{Notation}
\newtheorem{definition}[theorem]{Definition}
\newtheorem{construction}[theorem]{Construction}
\newtheorem{example}[theorem]{Example}
\theoremstyle{remark}
\newtheorem{remark}[theorem]{Remark}
\newtheorem{question}[theorem]{Question}

\newcommand{\Z}{\mathbb Z}
\newcommand{\C}{\mathbb C}
\newcommand{\Q}{\mathbb Q}
\newcommand{\F}{\mathbb F}
\newcommand{\R}{\mathbb Z[\tfrac12]}
\newcommand{\Kh}{\mathit{Kh}}
\newcommand{\im}{\operatorname{im}}

\newcommand{\coker}{\operatorname{coker}}
\newcommand{\rank}{\operatorname{rank}}
\newcommand{\Tot}{\operatorname{Tot}}
\newcommand{\cl}{\operatorname{cl}}
\newcommand{\Pk}[1][k]{\mathbb{P}_{#1}} 
\newcommand{\wordset}{\Sigma} 
\newcommand{\assemblydiagram}{\mathfrak{D}} 
\newcommand{\fourtoruslink}{\mathfrak{L}} 
\newcommand{\assemblybase}{\mathfrak{L}_0} 
\newcommand{\auxiliarytangle}{\tau_{22}} 
\newcommand{\quantumshift}{\Delta_{q}} 
\newcommand{\twistbox}[1][]{\if\relax\detokenize{#1}\relax B\else\mathcal{B}_{#1}\fi} 
\newcommand{\hackcenter}[1]{\vcenter{\hbox{#1}}}
\newcommand{\PSPACE}{\mathsf{PSPACE}}

\newcommand{\Pcross}[2]{\draw[black, very thick] (#1+1,#2) .. controls +(0,.45) and +(0,-.45) .. (#1,#2+1);
  \path[fill=white] (#1+.4,#2+.36) rectangle (#1+.6,#2+.64);
  \draw[black, very thick] (#1,#2) .. controls +(0,.45) and +(0,-.45) .. (#1+1,#2+1);}
\newcommand{\Pstr}[2]{\draw[black, very thick] (#1,#2) -- (#1,#2+1);}
\newcommand{\Pdot}[3]{\fill[black] (#1,#2) circle (0.12); \node[right] at (#1,#2) {$\scriptstyle #3$};}
\newcommand{\Pdotl}[3]{\fill[black] (#1,#2) circle (0.12); \node[left] at (#1,#2) {$\scriptstyle #3$};}

\hypersetup{pdftitle={Torsion and complexity of Khovanov homology},pdfauthor={Jernej Grlj, Aaron D. Lauda, Alexander Schmidhuber}}
\title{Torsion and complexity of Khovanov homology}

\author{Jernej Grlj}
\address{Department of Mathematics, University of Southern California, Los Angeles, CA 90089, USA}
\email{grlj@usc.edu}

\author{Aaron D. Lauda}
\address{Department of Mathematics, University of Southern California, Los Angeles, CA 90089, USA}
\email{lauda@usc.edu}

\author{Alexander Schmidhuber}
\address{Massachusetts Institute of Technology, Cambridge, MA 02139, USA}
\email{alexsc@mit.edu}

\date{December 15, 2026}
\begin{document}

\begin{abstract}
Motivated by the question of how hard it is to compute Khovanov homology, we develop a technique for realizing abelian groups with presentations of a specific form in a single bidegree of reduced integral Khovanov homology. We construct the link directly from the relations, without first determining the group they present.  We use this technique to show that every finitely generated abelian group admits such a presentation, so that in ordinary integral Khovanov homology, every possible torsion group occurs as a direct summand for some link.
The largest order of a torsion element among links admitting diagrams with at most $c$ crossings grows doubly exponentially in $c$, providing counterexamples to Shumakovitch's conjecture relating torsion to homological width.

Unless $\mathsf P=\mathsf{NP}$, the technique for prescribing Khovanov homology also shows that no polynomial-time algorithm can decide even whether the free part of the Khovanov homology of a link in a specified bidegree is nonzero. The same holds for detecting $p$-torsion for any fixed prime $p$. Both problems are $\PSPACE$-complete, even for families of links for which we can compute the entire Jones polynomial in polynomial time.
\end{abstract}

\maketitle

\section{Introduction}
\subsection{Torsion in Khovanov homology}\label{sec:intro-torsion}
Khovanov homology \cite{Kh00} assigns to an oriented link
$L\subset S^3$ a bigraded abelian group
$\Kh^{i,j}(L)=\Kh^{i,j}(L;\Z)$ whose graded Euler
characteristic is the Jones polynomial.
 Although torsion makes no contribution to the Euler
characteristic, $\Z/2$ appeared in almost every knot in the
first computations of Khovanov homology~\cite{BN02,Shumakovitch2014}. For non-split
alternating links it is the only possible torsion~\cite{AP04,Lee05,Shumakovitch2014,Shumakovitch2018}. Torsion
of other orders proved much harder to find~\cite{PS2014,MPSWY,Schuetz2020}.  
Mukherjee and Sch\"utz \cite{MukherjeeSchuetz2021} established that torsion of arbitrarily large order occurs,
constructing examples with $\Z/3^k$, $\Z/5^k$ and $\Z/7^k$
torsion for every $k$. In contrast, for odd Khovanov homology \cite{ORS13},
Ebert and Schelstraete \cite{ES} showed that every $\Z/m$
occurs.   An analogous result for knot Floer homology was recently
established by Cheng, Li and Wang~\cite{CLW2026}.

Here we settle the torsion question for Khovanov homology by showing that every finitely generated abelian group
occurs as a direct summand of Khovanov homology in a single
bidegree. In reduced Khovanov homology we can prescribe the
entire group. 

\begin{theorem}\label{thm:main}
Let $G\cong\Z^s\oplus\bigoplus_{\ell=1}^t\Z/m_\ell$ be a finitely generated abelian group with $m_\ell\ge2$, and put $N=1+s+\sum_\ell\log_2m_\ell$. There are a based link diagram $(\assemblydiagram,w)$ with $O(N)$ crossings and a bidegree $(i,j)$\footnote{We use the bracket gradings of Section~\ref{sec:conventions}. They differ from the usual normalization by a shift computed from an orientation, so our results hold in either grading.} such that
\[
 \widetilde{\Kh}^{i,j-1}(\assemblydiagram,w;\Z)\cong G,
 \qquad \Kh^{i,j}(\assemblydiagram;\Z)\cong G\oplus(\Z/2)^b
\]
for some $b\ge0$, where $\widetilde\Kh$ denotes reduced Khovanov homology at the basepoint $w$ (recalled in Section~\ref{sec:reduced}). Both homologies vanish in homological degrees greater than $i$. If $G$ has finite odd order we can take $b=0$.
\end{theorem}

 The group $G$ in Theorem~\ref{thm:main} also occurs as a direct summand in one fixed normalized bidegree for infinitely many distinct hyperbolic links (Corollary~\ref{cor:hyperbolic}). 
 Taking $G=\Z/m$ in Theorem~\ref{thm:main}, we obtain a link with $O(1+\log m)$ crossings whose Khovanov homology contains an element of order $m$.  In particular, this result shows that the torsion order can grow exponentially in the crossing number. We show something even stronger.  

\begin{theorem}\label{thm:sharp-growth}
Let $T(c)$ be the maximum order of a torsion element in the integral Khovanov homology of a link admitting a diagram with at most $c$ crossings. Then
$
 T(c)=2^{2^{\Theta(c)}},
$ so that torsion can grow doubly-exponentially in the crossing number. 
\end{theorem}

The upper bound is elementary. Crossingless components contribute only shifted copies of the homology, so we may discard them.  The remaining complex has rank at most $2^{3c}$, and each
column of the differential has at most $2c$ nonzero entries,
all equal to $\pm1$.  The torsion estimate of~\cite[Lemma~3.1]{Sauer2016}
then gives the upper bound $2^{2^{O(c)}}$.

For the lower bound, we construct links with $O(k)$
crossings whose Khovanov homology contains a direct summand
$\Z/2^{2^k}$ (Theorem~\ref{thm:torsion-powers}). The mod~$2$
Khovanov homology of these links is supported on only $O(k)$
adjacent diagonals, disproving a conjecture of
Shumakovitch~\cite[Conjecture~3]{Shumakovitch2018} relating
torsion to homological width
(Corollary~\ref{cor:torsion-width}). Our examples have many
components, and the conjecture remains open for knots.

 We came to these results on torsion while trying to understand the computational complexity of Khovanov homology. 

\subsection{Computing Khovanov homology}
\label{sec:intro-pspace}

For a diagram $D$ with $c$ crossings the cube of resolutions
has $2^c$ vertices. We consider the problem of deciding
whether $\Kh^{i,j}(D;\Q)$ is nonzero for a given
bidegree $(i,j)$.

Computing the Jones polynomial is $\#\mathsf P$-hard~\cite{JVW1990},
and hence at least as hard as counting the satisfying assignments
of a Boolean formula. Since its coefficient in degree $j$ is
\[
    \sum_i(-1)^i\dim_{\Q}\Kh^{i,j}(D;\Q),
\]
the same lower bound holds for computing Khovanov
homology~\cite{KelomakiSchuetz2026}.
This argument leaves open the complexity of deciding whether
a single Khovanov group vanishes and says nothing about torsion.
Moreover, contributions in consecutive homological degrees
can cancel, and knots with the same Jones polynomial can have
different Khovanov Betti numbers~\cite[Theorem~3]{BN02}.

We show that even for families of links whose entire Jones
polynomial can be computed in polynomial time, it is
computationally hard to decide whether a single Khovanov
group vanishes. This holds even when the Betti number in
question is known to be either zero or one.

The computational complexity of a problem can be measured
in terms of the time or the memory required to solve it.
The class $\mathsf P$ consists of decision problems that
can be solved in time polynomial in the length of the
input. The class $\PSPACE$ consists of those that can be
solved using a polynomial amount of memory. An algorithm
using polynomial space can take exponential time, since
the same memory can be used repeatedly throughout the
computation.

The distinction is already apparent in the cube of
resolutions. To compute the Jones polynomial we can
enumerate the enhanced states one at a time, adding
$(-1)^i q^j$ for each state of bidegree $(i,j)$. Although
there are exponentially many states, we need only keep
track of the current state and the running sum. Both
require polynomial space. Computing the individual Betti
numbers in polynomial space is more subtle, since even
writing down the matrices of the differentials can
require exponential space.

The familiar complexity classes satisfy
\[
    \mathsf P\subseteq\mathsf{NP}\subseteq\PSPACE.
\]
Indeed, a problem in $\mathsf{NP}$ admits a polynomial-length
certificate for a positive answer that can be verified in
polynomial time. Enumerating all possible certificates
and checking them one at a time requires only polynomial
space. It is conjectured that both inclusions are strict.

A decision problem is $\PSPACE$-hard if every problem in
$\PSPACE$ can be reduced to it in polynomial time, and
$\PSPACE$-complete if it is also in $\PSPACE$
\cite{AroraBarak2009}. We show that every decision problem that can be solved
using polynomial space can be encoded in the question of
whether a single Khovanov group is nonzero.

\begin{theorem}\label{thm:intro-detection}
Given an oriented link diagram $D$ and a bidegree $(i,j)$, each of the following problems is $\PSPACE$-complete.
\begin{enumerate}[label=\textup{(\roman*)}]
\item For a fixed field $\F$, decide whether $\Kh^{i,j}(D;\F)\ne0$.
\item For a fixed prime $p$, decide whether $\Kh^{i,j}(D;\Z)$ contains an element of order $p$.
\end{enumerate}
The reductions can be chosen so that in~\textup{(i)} the
dimension is one on yes instances and zero on no instances,
and in~\textup{(ii)} the entire integral group is $\Z/p$
on yes instances and zero on no instances. If $\F$ has
characteristic $p$, the same diagram and bidegree serve for both
problems, and $\Kh^{i,j}(D;\Q)=0$.

All of the above hardness results hold even for families
of links for which the entire Jones polynomial can be
computed in polynomial time.
\end{theorem}
 
The above theorem shows that from a complexity-theoretic perspective, computing an individual bidegree of Khovanov homology is a harder class of problems than computing the entire Jones polynomial. 

To establish membership in $\PSPACE$, we use the fact
that each enhanced state has a short description and
that from two such descriptions we can compute the
corresponding matrix entry. We can therefore use a polynomial-space rank algorithm that recomputes entries as needed (Lemma~\ref{lem:rank}). To detect $p$-torsion it suffices to check whether the differential \emph{into} the specified bidegree has smaller rank over $\F_p$ than over $\Q$ (Section~\ref{sec:upper-bounds}). The reduced versions of the problems are treated in Theorem~\ref{thm:reduction} and Remark~\ref{rem:reduced-hardness}.
The efficiency of the Jones polynomial calculation (Corollary~\ref{cor:jones}) is established by showing that the diagrams in Theorem~\ref{thm:intro-detection} admit
a sweep by a vertical line meeting at most a fixed number
of strands at each regular cut. 
Thus a polynomial-time algorithm for either problem in Theorem~\ref{thm:intro-detection} would imply $\mathsf P=\PSPACE$ and hence $\mathsf P=\mathsf{NP}$.

We do not know whether detecting torsion is hard for knots (Question~\ref{q:knot-torsion-complexity}). For comparison, Khovanov homology detects the unknot~\cite{KM2011}, and unknot recognition and its complement both belong to $\mathsf{NP}$~\cite{HLP1999,Kuperberg2014,Lackenby2021}.

\subsection{Writing relations into homology}\label{sec:intro-complexity}
We use the same class of presentations of abelian groups to prescribe torsion and to prove Theorem~\ref{thm:intro-detection}. We can construct the link directly from the relations, even when we do not know the group they present.
The links in Theorems~\ref{thm:main},
\ref{thm:sharp-growth} and~\ref{thm:intro-detection} all come
from Theorem~\ref{thm:intro-realization} together with a choice
of presentation. Deciding which group a list of words presents is where the difficulty lies.

These presentations grew out of the XZ quantum $6$-SAT problem of Ma and Natarajan~\cite{ma2025twobases}. The problem is to decide whether there is a nonzero vector in $(\C^2)^{\otimes n}$ satisfying a collection of constraints, each involving at most six tensor factors. Each constraint specifies a tensor product of subspaces of the dual of $\C^2$ on which the vector must vanish. 
Fix a dual basis $e_0,e_1$. Each factor is either the
whole space or a line. For each constraint, the lines
are all spanned by elements of the same basis, either
$e_0,e_1$ or $e_0+e_1,e_0-e_1$. Thus, the solution
space is dual to the quotient by the sum of these
products.

For the applications in this paper, we can work over the integers and use just three of the four lines. Put
\[
 W_\cdot=W,\quad W=\Z e_0\oplus\Z e_1,\qquad
 W_0=\Z e_0,\quad W_1=\Z e_1,\quad W_+=\Z(e_0+e_1).
\]
A word $\omega$ of length $n$ in the letters $0,1,+,\cdot$ specifies the subgroup
$W_\omega=W_{\omega_1}\otimes\cdots\otimes W_{\omega_n}$ of $W^{\otimes n}$.
We call $W_\omega$ the product row of $\omega$ and the relations it imposes product relations.
For example, the single word $(+,\cdot,\ldots,\cdot)$ imposes $e_0\otimes u+e_1\otimes u=0$ for every basis tensor $u$ of $W^{\otimes(n-1)}$. One word gives $2^{n-1}$ relations, so that a short list of words can therefore present a group with exponentially many generators and relations. Both the growth of torsion and the hardness results rely on this.  

\begin{theorem}[Realization by product relations]\label{thm:intro-realization}
Given $n\ge1$ tensor factors, which we call sites, and a finite collection $\wordset$ of words of length $n$, each with at least one letter different from $\cdot$, put
\begin{equation}\label{eq:product-presentation}
                  G_\wordset=W^{\otimes n}\Big/\sum_{\omega\in\wordset}W_\omega .
\end{equation}
We can construct a based oriented link diagram $(\assemblydiagram,w)$ and a bidegree $(i,j)$ in time polynomial in the number of sites and the length of the list of words, such that
\[
 \widetilde\Kh^{i,j-1}(\assemblydiagram,w;\Z)\cong G_\wordset,\qquad
 \Kh^{i,j}(\assemblydiagram;\Z)\cong G_\wordset\oplus(\Z/2)^b
\]
for some $b\ge0$. Both homologies vanish in homological degrees greater than $i$.
\end{theorem}

Khovanov homology supplies all of these ingredients.  Disjoint union gives us the tensor product. Indeed, if the homologies of two links vanish above degrees $r$ and $s$, the K\"unneth formula identifies the homology of their disjoint union in degree $r+s$ with the tensor product of the rows in degrees $r$ and $s$, even over $\Z$ (Lemma~\ref{lem:kunneth}). We call these the top rows and allow them to be zero.

A basepoint on a diagram acts on its homology by multiplication by $x$ in $\Z[x]/(x^2)$~\cite{Kh03,HN2013,BLS}. From four copies of the torus link $T(4,4)$ we obtain a quotient isomorphic to $W$. The images of two basepoint actions and one product of two such actions give the three lines (Proposition~\ref{prop:frame}).

To impose several relations involving the same site we use long twists. In the connected sums of Mukherjee and Sch\"utz~\cite{MukherjeeSchuetz2021}, summing along two components identifies their basepoint actions. A long twist between two arcs gives such an identification, up to sign, in the top row (Theorem~\ref{thm:twist}). An auxiliary link turns these identifications into the vanishing of a product of basepoint actions (Proposition~\ref{prop:monomial}). We use Bar-Natan's cobordism calculus~\cite{BN05,BNfast} to carry this out for all the rows at once.
The fourth line, spanned by $e_0-e_1$, can be obtained over $\C$ using additional sites~\cite[Lemma~21]{LSRZL}. Our companion paper uses these actions to study the Khovanov Laplacian.

\subsection{Presentations by product relations}\label{sec:intro-presentations}
A product row is spanned by sums of distinct basis tensors, each with coefficient one. To present $\mathbb Z/m$ we must build the multiple $mx$ from such sums.

A word with several plus signs allows us to add distinct
generators representing the same element. For example,
if $u+x=v+x=0$, the relation $u+v+y=0$ gives $y=2x$.
Reading the binary expansion of $m$ from the left, we
double at each step and add $x$ whenever the next digit
is $1$. Thus $13=(1101)_2$ gives the successive multiples
$x,3x,6x,13x$. Setting the last equal to zero gives the
desired relation $mx=0$.
Lemma~\ref{lem:word-existence} explains how to do this
with product relations. In Section~\ref{sec:torsion-growth}
we arrange them along a line so that each step costs
only a bounded number of crossings.

\begin{corollary}\label{cor:all-orders}
For every integer $m\ge2$ there are a link diagram $L$ and a bidegree $(i,j)$ such that
\[
 \Kh^{i,j}(L;\Z)\cong\Z/m\oplus(\Z/2)^b
\]
for some $b\ge0$. The link can be taken to have $O(1+\log m)$ crossings. In particular, $\Z/p^k$ occurs as a direct summand for every prime $p$ and every $k\ge1$.
\end{corollary}

The constants are large. The diagram for $\Z/13$ in Section~\ref{sec:example} has $81$ components and at least $170{,}141$ crossings with our original global choice of twist length.

For the lower bound in Theorem~\ref{thm:sharp-growth} we use a $k$-bit counter to index the generators $h_0,\ldots,h_{2^k-1}$. Each increment doubles the generator, so $h_{a+1}=2h_a$. At overflow we impose $2h_{2^k-1}=0$. Then $h_0$ has order $2^{2^k}$. Each carry rule involves only neighboring cells. Using dots at the other sites, we impose all $2^k$ relations with $O(k)$ sites and crossings.

\subsubsection*{Computations}
We can also use product relations to record the steps of a computation. Give each configuration $c$ of a Turing machine, meaning the contents of its tape with the position and state of its head, a generator $e_c$. Impose $e_c=e_{c'}$ whenever the machine goes from $c$ to $c'$ in one step. A step involves only the cell under the head and at most one neighbor, so the dots in a word let us impose the relation for every choice of the contents of the rest of the tape.

These relations give one free generator for each connected component of the configuration graph, including those that do not contain the initial configuration. In Section~\ref{sec:source} we arrange that every configuration leads to a halting one and impose additional relations so that exactly one free generator survives if the machine accepts and none survives if it rejects.

A variation of the construction realizes the output of any
polynomial-space computation of a nonnegative integer with
polynomially many bits as a single Khovanov Betti number
(Remark~\ref{rem:multiplicity}).

\subsection{Organization}
Sections~\ref{sec:arithmetic}--\ref{sec:construction} introduce product relations, fix conventions and construct the link. Sections~\ref{sec:twists}--\ref{sec:integral} prove Theorem~\ref{thm:intro-realization}. We use it to prescribe abelian groups and bound the growth of torsion in Section~\ref{sec:torsion-growth}, and to encode computations in Section~\ref{sec:complexity}. Section~\ref{sec:example} gives a worked example and open questions. 

\subsection*{Note on AI use}
The construction underlying this paper arose from AI-assisted investigations into the computational complexity of Khovanov homology. AI identified how tools from link homology could be combined to encode instances of XZ quantum satisfiability in a specified Khovanov bidegree. We recognized that this construction could also be used to prescribe torsion and used AI to adapt and develop the proofs for this purpose. AI also assisted with subsequent mathematical exploration, verification, and exposition.

\subsection*{Acknowledgments}
We thank Paolo Zanardi and Seth Lloyd for discussions from which the construction emerged. The authors thank Anubhav Mukherjee for discussions on $4$-manifolds and finger moves and Marko Sto\v{s}i\'c for discussions on torsion in torus links.
A.D.L.\ and J.G.\ were partially supported by NSF grants DMS-2200419 and DMS-2601214 and the Simons Foundation Collaboration Grant on New Structures in Low-Dimensional Topology MPS-LDT-00920756 and SFI-MPS-LDT-00014760-01 and thank the IPAM semester program \textit{Quantum Topology, Character Varieties, and Low-Dimensional Geometry} that supported the two through NSF grant DMS-2422832. J.G.\ was partially supported by Simons Dissertation Fellowship in Mathematics SFI-MPS-SDF-00026689. A.S. was partially supported by a Google PhD Fellowship and the Simons Foundation (MP-SIP-00001553, AWH).

\section{Presentations by product rows}\label{sec:arithmetic}
We first describe the presentations that we will realize in Khovanov homology. We show how to put any presentation by a binary matrix into this form and work out the case of $\Z/2$. In Section~\ref{sec:local-words} we will use the unrestricted factors of a product row to shorten the presentations.  

\begin{definition}\label{def:product-rows}
Let $W=\Z e_0\oplus\Z e_1$ and put
\[
 W_\cdot=W,\qquad   W_0=\Z e_0,\qquad W_1=\Z e_1,\qquad
 W_+=\Z(e_0+e_1).
\]
For $n\ge1$, a \emph{word} of length $n$ is a sequence $\omega=(\omega_1,\dots,\omega_n)$ of letters from $\{0,1,+,\cdot\}$ with nonempty \emph{support} $\operatorname{supp}\omega=\{i\in\{1,\dots,n\}:\omega_i\ne\cdot\}$. Its \emph{product row} is the submodule
\[
 W_\omega=\bigotimes_{i=1}^nW_{\omega_i}\subseteq W^{\otimes n}.
\]
Its \emph{physical length} is
\[
 \ell(\omega)=|\operatorname{supp}\omega|+|\{i\in\{1,\dots,n\}:\omega_i=+\}|,
\]
so each letter $0$ or $1$ contributes one, each $+$ contributes two, and each dot contributes zero.  The physical length counts the basepoint actions used to realize the product row in Section~\ref{sec:construction}.
\end{definition}

\begin{definition}
Let $\wordset$ be a finite set of words of length $n$ and put
\[
G_\wordset = W^{\otimes n}\Big/\sum_{\omega\in\wordset}W_\omega.
\]
A \emph{site} is one tensor factor of $W^{\otimes n}$, and $n$ is called the \emph{number of sites}. 
\end{definition}

The standard basis of $W^{\otimes n}$ consists of tensors $e_U$, indexed by subsets $U\subseteq\{1,\dots,n\}$, with $e_1$ in the positions belonging to $U$ and $e_0$ elsewhere. 
To realize a binary presentation matrix, we first quotient out the tensors with $|U|=0$ or $|U|\ge2$, leaving the $n$ generators $x_i=e_{\{i\}}$, and then impose the column relations using further product rows.   For example, when $n=3$ the row for $(+,+,0)$ is generated by
\[
 (e_0+e_1)\otimes(e_0+e_1)\otimes e_0
 =e_{\{\}}+e_{\{1\}}+e_{\{2\}}+e_{\{1,2\}}.
\]
In the quotient, this vector becomes $x_1+x_2$, so its product row imposes precisely the relation $x_1+x_2=0$. The next lemma carries out this procedure in general.

\begin{lemma}\label{lem:rows}
Let $n\ge1$, $q\ge0$, and let $A=(a_{ij})\in\{0,1\}^{n\times q}$ have pairwise distinct nonzero columns. Put
\[
 T_j=\{i\in\{1,\dots,n\}:a_{ij}=1\}\quad(1\le j\le q),
 \qquad
 w=\sum_{j=1}^q|T_j|.
\]
Let $\wordset(A)$ be a set consisting of the following words of length $n$:
\begin{itemize}
\item for each pair $i<i'$ the word with the letter $1$ at positions $i$ and $i'$ and $\cdot$ elsewhere;
\item the word $0^n$;
\item for each column $j$, the word with $+$ at the positions in $T_j$ and $0$ elsewhere.
\end{itemize}
There is an isomorphism
\[
 W^{\otimes n}\Big/\sum_{\omega\in\wordset(A)}W_\omega
 \cong \Z^n/A\Z^q.
\]
It holds that $|\wordset(A)|=\binom n2+q+1$, the total support of $\wordset(A)$ is $\sum_{\omega \in \wordset(A)} |\operatorname{supp}\omega| = n^2+nq$, {and the total physical length} of $\wordset(A)$ is
\[
 \sum_{\omega \in \wordset(A)} \ell(\omega)=n^2+nq+w\le n^2+2nq.
\]
\end{lemma}

\begin{proof}
{As $i<i'$ vary, the words with $1$ in positions $i$ and $i'$ and dots elsewhere kill precisely the basis tensors $e_U$ with $|U|\ge2$}, and the product row $0^n$ kills $e_{\{\}}$. Hence, the quotient by these rows is free on $x_i=e_{\{i\}}$, $i\in\{1,\dots,n\}$.

For column $j$, let $\omega$ be the word with $+$ at the positions in $T_j$ and $0$ elsewhere. The product row $W_\omega$ is generated by
\[
 \bigotimes_{i=1}^n(e_0+a_{ij}e_1) =\sum_{U\subseteq T_j}e_U.
\]
In the quotient, the terms with $|U|=0$ or $|U|\ge2$ vanish, so $ \sum_{U\subseteq T_j}e_U$ maps to
\[
 \sum_{i\in T_j}x_i=\sum_{i=1}^n a_{ij}x_i.
\]
Thus the image of $W_\omega$ is the subgroup generated by the $j$-th relation. Quotienting by all of these gives $\Z^n/A\Z^q$ as desired.

The pair words contribute $n(n-1)$ to both total support and physical length, and $0^n$ contributes $n$ to each. The $q$ relation words have total support $nq$ and total physical length $nq+w$, since every $+$ costs one more than a $0$. This gives the stated counts and bounds. 
\end{proof}

For example, take the columns of $A$ to be $(1,1,0)^t$, $(0,1,1)^t$ and $(1,0,1)^t$. The seven words are
\[
 (1,1,\cdot),\quad(1,\cdot,1),\quad(\cdot,1,1),\quad(0,0,0),\quad
 (+,+,0),\quad(0,+,+),\quad(+,0,+).
\]
The first four words leave only the three generators $x_1,x_2,x_3$. The last three give
\[
 x_1+x_2=0,\qquad x_2+x_3=0,\qquad x_1+x_3=0.
\]
The first two relations give $x_1=-x_2=x_3$ and the third gives $2x_1=0$. Thus the quotient is $\Z/2$ over $\Z$ and vanishes over $\Q$.
Figure~\ref{fig:ztwo} shows how we realize this presentation by a link.
Having two plus signs in one word is important. If each word has at most one $+$, changing the sign of each basis tensor with an odd number of $e_1$ factors turns every relation into the vanishing of one generator or the identification of two, so the quotient is free.  

Binary presentations of cyclic groups can be obtained
from Shah's construction of binary matrices with prescribed
determinant~\cite{Shah2022}. Instead, we give a simple, explicit construction using the binary expansion of the group order, which we will
adapt in Section~\ref{sec:torsion-growth}.

\begin{lemma}\label{lem:word-existence}
For every finitely generated abelian group $G$ there is a finite set $\wordset$ of words of the same positive length, each with nonempty support, such that $G_\wordset\cong G$.
\end{lemma}

\begin{proof}
By Lemma~\ref{lem:rows} it suffices to present $G$ by relations each of which sets a sum of distinct generators equal to zero. We first do this for $\Z/m$ with $m\ge2$. Start with a generator $x$ and put $y=x$, corresponding to the leading $1$ in the binary expansion of $m$. For each successive digit $b$ introduce new generators $u,v,z$ for both $b = 0$ and $b =1$, and a fourth generator $t$ when $b=1$. Impose
\[
 u+y=v+y=0,\qquad
 \begin{cases}
 z+u+v=0 &\text{if }b=0,\\
 t+x=z+u+v+t=0 &\text{if }b=1,
 \end{cases}
\]
where in the second case $t$ is also new. Thus $z=2y+bx$. Take $z$ as the new $y$ and continue. Set the final $y$ equal to zero. Eliminating the new generators leaves just $mx=0$.

Use disjoint sets of generators for the cyclic summands and add a generator without relations for each free summand. For the zero group take the single relation $x=0$.
\end{proof}

\section{Conventions for Khovanov homology}\label{sec:conventions}
In this section we fix the grading and tangle conventions, define the basepoint actions and reduced homology, and record the tensor product formula for the highest homological degree.

\subsection{The Khovanov complex}
We use Bar-Natan's formulation \cite{BN02,BN05} of the Khovanov bracket. For an oriented diagram with $n_+$ positive and $n_-$ negative crossings, bracket bidegree $(i,j)$ corresponds to the bidegree $(i-n_-,j+n_+-2n_-)$ of Khovanov homology. With these conventions Reidemeister moves of types I and II shift the bracket gradings. In particular, adding a Reidemeister II pair raises both gradings by one. We use bracket degrees throughout unless explicitly stated otherwise.

{Let $A=\Z[x]/(x^2)$ with $1$ in quantum degree $1$ and $x$ in quantum degree $-1$. We write $a\{s\}$ for the shift raising the quantum degree of $a\in A$ by $s$. Let $D$ be a link diagram with $u$ crossings. A resolution $\sigma\in\{0,1\}^u$ has $c(\sigma)$ circles, and $|\sigma|$ counts the ones in $\sigma$.}
The resolution $\sigma$ contributes $A^{\otimes c(\sigma)}\{|\sigma|\}$ to homological degree $|\sigma|$.
This defines the unnormalized complex or Khovanov bracket $\llbracket D\rrbracket$, and the edge maps are the merge $m$ and the split $\Delta$ of the Frobenius algebra $A$. {A resolution together with a label $1$ or $x$ on each of its circles is an \emph{enhanced state}, and the enhanced states form a basis of the complex.} For a commutative ring $k$ we write
\begin{equation}\label{eq:normalization}
 C(D)=\llbracket D\rrbracket,\qquad
 \Kh^{i,j}(D;k)=H^i(\llbracket D\rrbracket\otimes k)_j.
\end{equation}

For tangles we use Bar-Natan's category of dotted cobordisms modulo the local relations, in which a dot on a circle is multiplication by $x$ and a disk with a dot evaluates to $1$ \cite{BN05}. Planar composition of tangle complexes is the tensor product with the Koszul sign rule.

\begin{definition}\label{def:alpha beta gamma delta}
For a tangle with four boundary points we fix a numbering of them as $0,1,2,3$ going clockwise starting from the northwest. We write $I$ for the crossingless tangle with arcs $(03)$ and $(12)$, and $E$ for the one with arcs $(01)$ and $(23)$. We use the notation $E,I$ instead of $0,1$--resolution to keep track of the particular tangle and its boundary points. Denote by $s\colon I\to E$ and $\bar s\colon E\to I$ the saddle cobordisms. Dots on the arcs $(01)$ and $(23)$ of $E$ are denoted $\alpha$ and $\beta$, and dots on the arcs $(03)$ and $(12)$ of $I$ are denoted $\gamma$ and $\delta$. Thus $\alpha$, $\beta$, $\gamma$, $\delta$ are endomorphisms of degree $-2$ and both saddles have degree $-1$. See Figure~\ref{fig:IE}. Neck-cutting gives $\bar s s=\gamma+\delta$ and $s\bar s=\alpha+\beta$.
\begin{figure}[htbp]
\centering
\begin{tikzpicture}[x=10mm,y=10mm,line width=.9pt]
  \begin{scope}
    \draw (0,0)--(0,1.6); \draw (1.3,0)--(1.3,1.6);
    \foreach \x/\y/\lab in {0/1.82/0,1.3/1.82/1,1.3/-.22/2,0/-.22/3}
      \node at (\x,\y) {$\scriptstyle\lab$};
    \fill (0,.8) circle (1.5pt); \node[left] at (0,.8) {$\gamma$};
    \fill (1.3,.8) circle (1.5pt); \node[right] at (1.3,.8) {$\delta$};
    \node at (.65,-.55) {$I=(03)(12)$};
  \end{scope}
  \begin{scope}[xshift=4.5cm]
    \draw (0,1.6) .. controls (0,.9) and (1.3,.9) .. (1.3,1.6);
    \draw (0,0) .. controls (0,.7) and (1.3,.7) .. (1.3,0);
    \foreach \x/\y/\lab in {0/1.82/0,1.3/1.82/1,1.3/-.22/2,0/-.22/3}
      \node at (\x,\y) {$\scriptstyle\lab$};
    \fill (.65,1.075) circle (1.5pt); \node[above] at (.65,1.075) {$\alpha$};
    \fill (.65,.525) circle (1.5pt); \node[below] at (.65,.525) {$\beta$};
    \node at (.65,-.55) {$E=(01)(23)$};
  \end{scope}
\end{tikzpicture}
\caption{The two crossingless tangles $E,I$ and the locations of the named dots. Each of $\alpha,\beta,\gamma,\delta$ denotes an endomorphism carrying a single dot on the indicated arc.}
\label{fig:IE}
\end{figure}
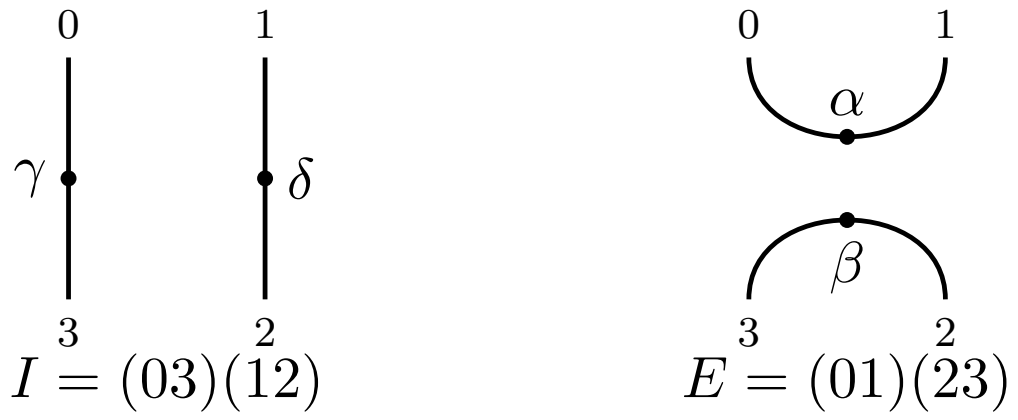
\end{definition}

\subsection{Basepoint actions}\label{sec:basepoints}

{Let $p$ be a point of $D$ away from the crossings. In each resolution we multiply by $x$ on the factor for the circle through $p$. This defines a chain map of bidegree $(0,-2)$}
\[
 X_p\colon C(D)\longrightarrow C(D).
\]
{We have $X_p^2=0$ and the actions at distinct points commute~\cite{Kh03,BLS}. We call $X_p$ the \emph{basepoint action} and use the same notation on homology. We also call a chosen basepoint a \emph{mark}, and a diagram or tangle with chosen basepoints \emph{marked}. These maps intertwine Reidemeister equivalences away from the marks~\cite[Lemma~2.2]{BLS}. If $p,p'$ lie on the same component, then $X_{p'}\simeq\pm X_p$. Each crossing changes the sign, which is absorbed in the convention of~\cite[Lemma~2.3]{BLS}. These signs do not affect the construction.}

\subsection{Reduced Khovanov homology}\label{sec:reduced}

For a diagram $D$ with basepoint $w$, the reduced complex and
its homology are
\begin{equation}\label{eq:reduced-complex}
 \widetilde C(D,w)=(C(D)/X_wC(D))\{-1\},
 \qquad
 \widetilde\Kh^{a,q}(D,w;\Z)=H^a(\widetilde C(D,w))_q.
\end{equation}
We use the standard reduced shift of \cite[Section~2.2]{BLS},
so the reduced unknot has homology $\Z$ in bidegree $(0,0)$.

{Multiplication by $x$ at $w$ identifies the reduced complex with $X_wC(D)\{1\}$, as we explain in Section~\ref{sec:realization}.}

\subsection{Disjoint unions and top rows}

In this section, we introduce the notion of top rows in Khovanov homology. Disjoint unions of links supply tensor factors needed in Definition~\ref{def:product-rows}, while the basepoint actions provide relations. The tensor product formula takes a particularly simple form in the top homological degree as shown in Lemma \ref{lem:kunneth}.

The Khovanov complex of a disjoint union is the tensor product of the complexes of the pieces,
\[
 C(D_1\sqcup D_2)=C(D_1)\otimes C(D_2),
\]
with the Koszul sign rule, and a basepoint action at a point of $D_1$ acts on it as $X_p\otimes1$.

\begin{definition}\label{def:top-degree}
Let $h\in\Z$. A diagram $D$ has \emph{top degree at most $h$ over $\Z$} if \[
  \Kh^{a,*}(D;\Z)=0
  \qquad\text{for all }a>h.
\]
In this case, the bigraded abelian group $\Kh^{h,*}(D;\Z)$, together with its basepoint actions, is called the \emph{top row} of $D$.
\end{definition}

\begin{lemma}\label{lem:kunneth}
Let $k$ be a principal ideal domain and let $C_1,\dots,C_s$ be bounded complexes of free $k$-modules with $H^a(C_t)=0$ for $a>h_t$. Then $H^a(C_1\otimes\cdots\otimes C_s)=0$ for $a>\sum_th_t$, and
\begin{equation}\label{eq:kunneth}
 H^{\sum_th_t}(C_1\otimes\cdots\otimes C_s)\cong\bigotimes_tH^{h_t}(C_t).
\end{equation}
The isomorphism is natural with respect to chain maps of the factors and preserves any additional grading.
\end{lemma}

\begin{proof}
By induction it suffices to treat $s=2$. The K\"unneth formula for bounded complexes of free modules over a principal ideal domain \cite[Theorem~3.6.3]{Weibel} gives a natural short exact sequence
\[
 0\to\bigoplus_{a+b=n}H^a(C_1)\otimes H^b(C_2)\to H^n(C_1\otimes C_2)\to\bigoplus_{a+b=n+1}\operatorname{Tor}(H^a(C_1),H^b(C_2))\to0.
\]
For $n\ge h_1+h_2$ the tensor terms with $a\le h_1$ and $b\le h_2$ force $n=h_1+h_2$, $a=h_1$ and $b=h_2$, and the Tor terms vanish because $a+b=n+1>h_1+h_2$.
\end{proof}

Applied to disjoint unions of link diagrams, the lemma says that if $D_1$ and $D_2$ have top degrees at most $h_1$ and $h_2$ over $\Z$, then $D_1\sqcup D_2$ has top degree at most $h_1+h_2$ and its top row is the tensor product of the top rows, with the basepoints acting factorwise. 

{To compute the top row of a complex assembled from several pieces we use the following standard consequence of the spectral sequence of a bicomplex.}

\begin{lemma}\label{lem:topcokernel}
Let $B^{p,t}$ be a bicomplex of modules over a commutative ring, with finitely many nonzero columns, all of them indexed by $p\le0$, and with vertical differential of degree $(0,1)$ and horizontal differential of degree $(1,0)$. Suppose that the vertical cohomology $H_v^t(B^{p,*})$ vanishes for $t>h$ and every $p$. Then the total cohomology $H^n(\Tot B)$ vanishes for $n>h$, and
\[
 H^h(\Tot B)\cong\coker\bigl(H_v^h(B^{-1,*})\longrightarrow H_v^h(B^{0,*})\bigr),
\]
with the map being induced by the horizontal differential. The isomorphism is natural for maps of bicomplexes and preserves any additional grading.
\end{lemma}

\begin{proof}
Filter $\Tot B$ by columns. Since only finitely many columns are nonzero, the associated spectral sequence
\[
 E_1^{p,t}=H_v^t(B^{p,*})\Longrightarrow H^{p+t}(\Tot B)
\]
converges by \cite[\href{https://stacks.math.columbia.edu/tag/012X}{Tag~012X}, Lemmas~12.25.1]{stacks-project}. Due to the degrees of the boundary maps and the boundedness conditions, it holds that
\[
 E_\infty^{0,h}= E_2^{0,h}=\coker\bigl(H_v^h(B^{-1,*})\longrightarrow H_v^h(B^{0,*})\bigr).
\]
An application of \cite[\href{https://stacks.math.columbia.edu/tag/012X}{Tag~012X}, Lemma 12.25.3]{stacks-project} completes the proof. 
\end{proof}

\section{The link construction}\label{sec:construction}

Fix $n\ge1$ and a set $\wordset$ of words on $n$ sites as in Section~\ref{sec:arithmetic}. We describe how to construct an oriented link diagram $\assemblydiagram$ with a basepoint $w$ from this data. We will identify its reduced homology in one bidegree with $G_\wordset$ in Section~\ref{sec:integral}.

\subsection{Two building blocks}\label{sec:gadget-definitions}
We introduce marked copies of $T(4,4)$ and the auxiliary links $\Pk$ as the building blocks of the link construction. 

Fix a diagram of the torus link $T(4,4)$ given by the closure of the positive braid $(\sigma_1\sigma_2\sigma_3)^4$ on four strands. This is a twelve-crossing diagram with four components. Mark the strands at the top of the braid by $0,1,2,3$ from left to right. The closing arcs carry these labels to the corresponding bottom endpoints without passing through any crossings components (see Figure~\ref{fig:tau}).

\begin{definition}
Let $\auxiliarytangle$ be the $(2,2)$-tangle obtained from the positive three-strand braid $(\sigma_1\sigma_2)^3$ by closing its third strand to the right and leaving the first two strands open. Number its boundary points $0,1,2,3$ and mark its closed component by a basepoint $z$ as in Figure~\ref{fig:tau}. 
For each integer $k\ge1$, define
$
 \Pk=\cl(\auxiliarytangle^k\sigma_1),
$
where $\auxiliarytangle^k\sigma_1$ is formed by stacking $k$ copies of $\auxiliarytangle$ on top of a single positive crossing $\sigma_1$ as shown in Figure~\ref{fig:tau}.

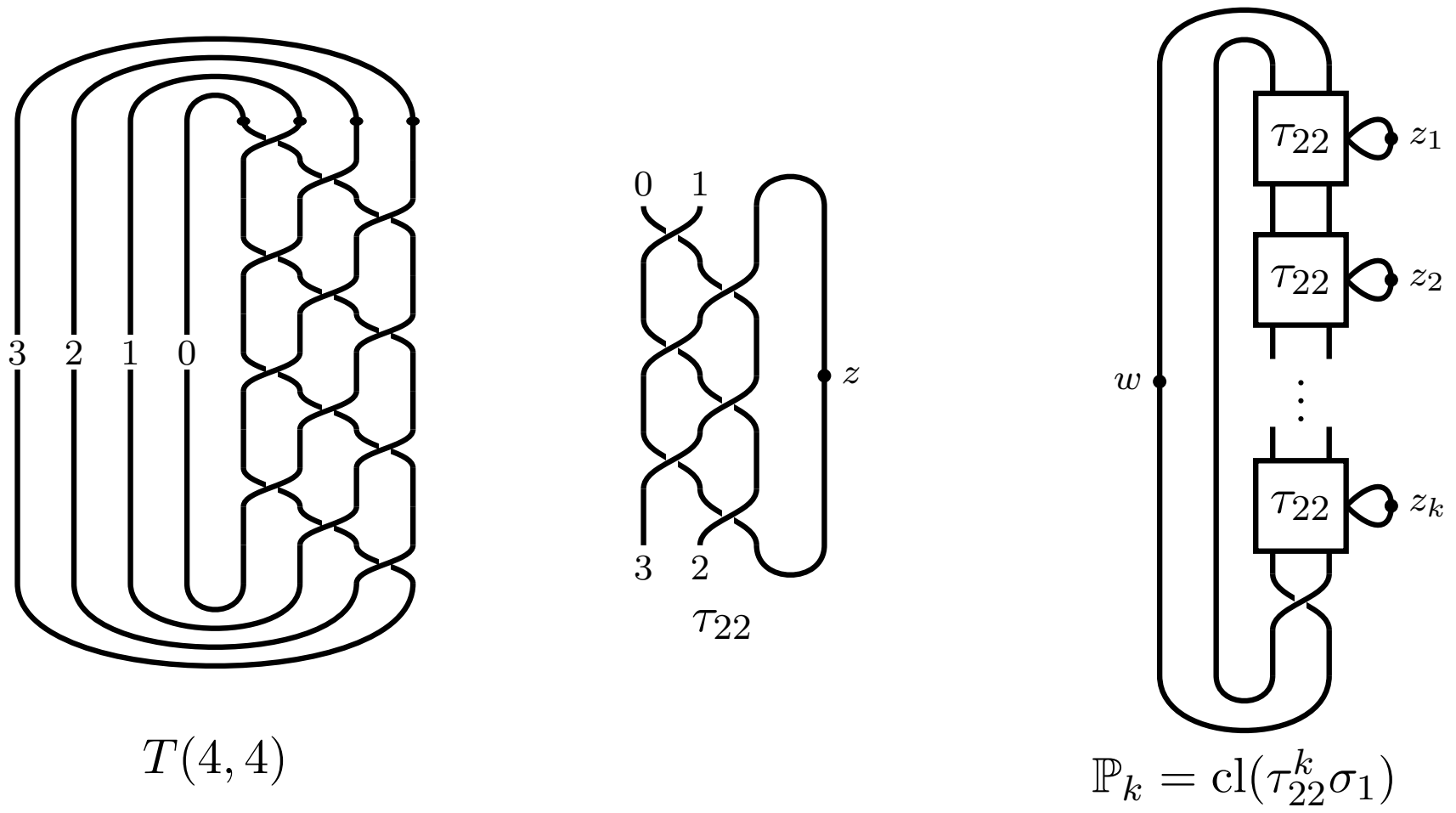
\begin{figure}[htbp]
\centering
$
\hackcenter{\begin{tikzpicture}[x=.44cm,y=.3cm]
  \foreach \y/\a in {11/0,10/1,9/2,8/0,7/1,6/2,5/0,4/1,3/2,2/0,1/1,0/2}{
    \pgfmathtruncatemacro{\b}{\a+1}
    \foreach \j in {0,1,2,3}{\ifnum\j=\a\relax\else\ifnum\j=\b\relax\else\Pstr{\j}{\y}\fi\fi}
    \Pcross{\a}{\y}}
  \foreach \j in {0,1,2,3}{
    \draw[black, very thick] (\j,12) .. controls +(0,{.9+.65*\j}) and +(0,{.9+.65*\j}) .. ({-1-\j},12) -- ({-1-\j},0)
      .. controls +(0,{-.9-.65*\j}) and +(0,{-.9-.65*\j}) .. (\j,0);
    \fill[black] (\j,12) circle (0.12);
    \node[fill=white,inner sep=1.2pt] at (-1-\j,6) {$\scriptstyle\j$};}
  \node at (-.5,-4.6) {$T(4,4)$};
\end{tikzpicture}}
\qquad\qquad
\hackcenter{\begin{tikzpicture}[scale=.44]
  \Pcross{0}{5} \Pstr{2}{5}
  \Pcross{1}{4} \Pstr{0}{4}
  \Pcross{0}{3} \Pstr{2}{3}
  \Pcross{1}{2} \Pstr{0}{2}
  \Pcross{0}{1} \Pstr{2}{1}
  \Pcross{1}{0} \Pstr{0}{0}
  \draw[black, very thick] (2,6) .. controls +(0,.7) and +(0,.7) .. (3.2,6) -- (3.2,0)
      .. controls +(0,-.7) and +(0,-.7) .. (2,0);
  \Pdot{3.2}{3}{z}
  \node at (0,6.4) {$\scriptstyle 0$}; \node at (1,6.4) {$\scriptstyle 1$};
  \node at (1,-.4) {$\scriptstyle 2$}; \node at (0,-.4) {$\scriptstyle 3$};
  \node at (1.4,-1.4) {$\auxiliarytangle$};
\end{tikzpicture}}
\qquad\qquad
\hackcenter{\begin{tikzpicture}[scale=.44]
  \foreach \y/\lab in {7.5/1, 5/2, 1/k}{
    \draw[black, very thick, fill=white] (-.3,\y) rectangle (1.3,\y+1.6);
    \node at (.5,\y+.8) {$\auxiliarytangle$};
    \draw[black, very thick] (1.3,\y+.8) .. controls +(.5,.5) and +(0,.4) .. (2.1,\y+.8)
        .. controls +(0,-.4) and +(.5,-.5) .. (1.3,\y+.8);
    \fill[black] (2.1,\y+.8) circle (0.12); \node[right] at (2.1,\y+.8) {$\scriptstyle z_{\lab}$};
  }
  \draw[black, very thick] (0,6.6) -- (0,7.5); \draw[black, very thick] (1,6.6) -- (1,7.5);
  \draw[black, very thick] (0,9.1) -- (0,9.6); \draw[black, very thick] (1,9.1) -- (1,9.6);
  \draw[black, very thick] (0,2.6) -- (0,3.2); \draw[black, very thick] (1,2.6) -- (1,3.2);
  \draw[black, very thick] (0,4.4) -- (0,5); \draw[black, very thick] (1,4.4) -- (1,5);
  \node at (.5,3.9) {$\vdots$};
  \draw[black, very thick] (0,.6) -- (0,1); \draw[black, very thick] (1,.6) -- (1,1);
  \Pcross{0}{-.4}
  \draw[black, very thick] (0,-.4) -- (0,-1.2); \draw[black, very thick] (1,-.4) -- (1,-1.2);
  \draw[black, very thick] (0,9.6) .. controls +(0,.6) and +(0,.6) .. (-1,9.6) -- (-1,-1.2)
      .. controls +(0,-.6) and +(0,-.6) .. (0,-1.2);
  \draw[black, very thick] (1,9.6) .. controls +(0,1.3) and +(0,1.3) .. (-2,9.6) -- (-2,-1.2)
      .. controls +(0,-1.3) and +(0,-1.3) .. (1,-1.2);
  \Pdotl{-2}{4}{w}
  \node at (-.5,-3) {$\Pk=\cl(\auxiliarytangle^k\sigma_1)$};
\end{tikzpicture}}
$
\caption{The marked diagram of $T(4,4)$, with the number of each component on its closing arc, the tangle $\auxiliarytangle$ and the link $\Pk$. The boundary points of $\auxiliarytangle$ are numbered clockwise from the northwest. The closed strand of each copy of $\auxiliarytangle$ carries a basepoint $z_i$, and the closing component of $\Pk$ carries a basepoint $w$.}
\label{fig:tau}
\end{figure}
The diagram $\Pk$ has $6k+1$ crossings and $k+1$ components. The $k$ closed components inherited from the copies of $\auxiliarytangle$ will be referred to as \emph{internal components} and their basepoints will be marked by $z_1,\ldots,z_k$, in order from the product $\auxiliarytangle^k\sigma_1 = (\auxiliarytangle)_1 \cdots(\auxiliarytangle)_k \sigma_1$. The last component is called the \emph{outer component} and carries a basepoint $w$.
\end{definition}

\subsection{Fingers and twist boxes}
We explain a procedure of adding crossings to a link with two distinguished basepoints so that, in the top homological degree, the two basepoint actions agree up to sign (Theorem~\ref{thm:twist}). This is the mechanism by which the relations of Section~\ref{sec:arithmetic} are imposed.  In this section we write $\sigma$ to denote the positive crossing on two strands, and $\sigma^\lambda$ to denote {$\lambda$ consecutive} positive crossings on two strands.

\begin{construction}\label{con:fingers}
Let $L$ be a link diagram and let $(p_1,p'_1),\dots,(p_{\twistbox},p'_{\twistbox})$ be pairs of distinct points on $L$ away from the crossings. The points in a pair may lie on the same component. Choose $\twistbox$ disjoint disks, also referred to as \emph{twist boxes}, $\twistbox[1],\dots,\twistbox[\twistbox]$ in the plane, disjoint from $L$, and on the boundary of each $\twistbox[e]$ mark four points $0,1,2,3$ in clockwise order. For each $e$ remove a small arc of $L$ around $p_e$ and join its two endpoints to the points $0$ and $1$ of $\partial \twistbox[e]$, and likewise remove a small arc around $p'_e$ and join its endpoints to the points $3$ and $2$. The pair of arcs connecting the link to the marked points $0,1$ or $2,3$ of a twist box is called a \emph{finger} (this is analogous to fingers in manifold theory \cite{Quinn1986}). The fingers may cross $L$ and one another transversally, in which case both arcs of a finger pass on the same side of the strand they cross. We call the crossings that appear during the routing of fingers \emph{routing crossings}. The removed arcs around $p_e$ and $p_e'$ {are called \emph{attachment arcs}. We call each arc of $L$ left fixed a \emph{retained exterior arc}.} 

Let $D_0$ be the diagram obtained by filling every $\twistbox[e]$ with the tangle $E$, and for even integers $\lambda_1,\dots,\lambda_{\twistbox}\ge2$ let $D=D(\lambda_1,\dots,\lambda_{\twistbox})$ be the diagram obtained by filling each $\twistbox[e]$ with $\sigma^{\lambda_e}$. See Figure~\ref{fig:fingers}. Choose the routing so that, in every filling by $I$ and $E$,
the fingers capped by $E$ can be retracted by Reidemeister~II
moves and planar isotopy relative to the remaining fingers and
retained arcs. The routing described in the proof of Lemma~\ref{prop:assembly-counts}
has this property. In particular, retracting all the fingers in
$D_0$ recovers $L$. 
 For a link diagram $D'$ write $c(D')$ for its number of crossings, and put $c_0=c(D_0)$ and $\Lambda=\sum_e\lambda_e$. 
For each twist box $\twistbox[e]$ let $\rho_e$ be the number of routing crossings that involve at least one strand of one of its two fingers, each crossing counted once, and put $\rho=\max_e\rho_e$. These numbers depend only on the routing of the fingers and not on the twist lengths. 

\newcommand{\fingerbase}{\draw[black, very thick] (-3,5.5) -- (-3,4) .. controls +(0,-.5) and +(-.5,0) .. (-2.2,3.3)
      -- (-.2,3.3) .. controls +(.5,0) and +(0,.5) .. (.4,2.4);
  \draw[black, very thick] (.9,2.4) .. controls +(0,.9) and +(.6,0) .. (-.2,3.8)
      -- (-2.2,3.8) .. controls +(-.5,0) and +(0,-.5) .. (-2.5,4.4) -- (-2.5,5.5);
  \draw[black, very thick] (-3,-3.5) -- (-3,-2) .. controls +(0,.5) and +(-.5,0) .. (-2.2,-1.3)
      -- (-.2,-1.3) .. controls +(.5,0) and +(0,-.5) .. (.4,-.4);
  \draw[black, very thick] (.9,-.4) .. controls +(0,-.9) and +(.6,0) .. (-.2,-1.8)
      -- (-2.2,-1.8) .. controls +(-.5,0) and +(0,.5) .. (-2.5,-2.4) -- (-2.5,-3.5);
  \Pdotl{-3}{4.8}{p_e} \Pdotl{-3}{-2.8}{p'_e}
  \draw[thick, red, dashed] (-.15,-.55) rectangle (1.45,2.55);
}
\begin{figure}[htbp]
\centering
$
\hackcenter{\begin{tikzpicture}[scale=.46]
  \fingerbase
  \draw[black, very thick] (.4,2.4) .. controls +(0,-.7) and +(0,-.7) .. (.9,2.4);
  \draw[black, very thick] (.4,-.4) .. controls +(0,.7) and +(0,.7) .. (.9,-.4);
  \node[red] at (2.1,1) {$E$};
  \node at (-1,-4.4) {$D_0\simeq L$};
\end{tikzpicture}}
\qquad\longrightarrow\qquad
\hackcenter{\begin{tikzpicture}[scale=.46]
  \fingerbase
  \begin{scope}[shift={(.4,-.4)}, xscale=.5, yscale=.7]
    \Pcross{0}{0} \Pcross{0}{1} \Pcross{0}{2} \Pcross{0}{3}
  \end{scope}
  \node[red] at (2.1,1) {$\sigma^{\lambda}$};
  \node at (-1,-4.4) {$D$};
\end{tikzpicture}}
$
\caption{Two fingers pulled out of $L$ at $p_e$ and $p'_e$ meet at a box. Filling it with $E$ caps the fingers separately, so $D_0$ is isotopic to $L$. An even twist joins the marked components when they are distinct. Four crossings are shown.}
\label{fig:fingers}
\end{figure}
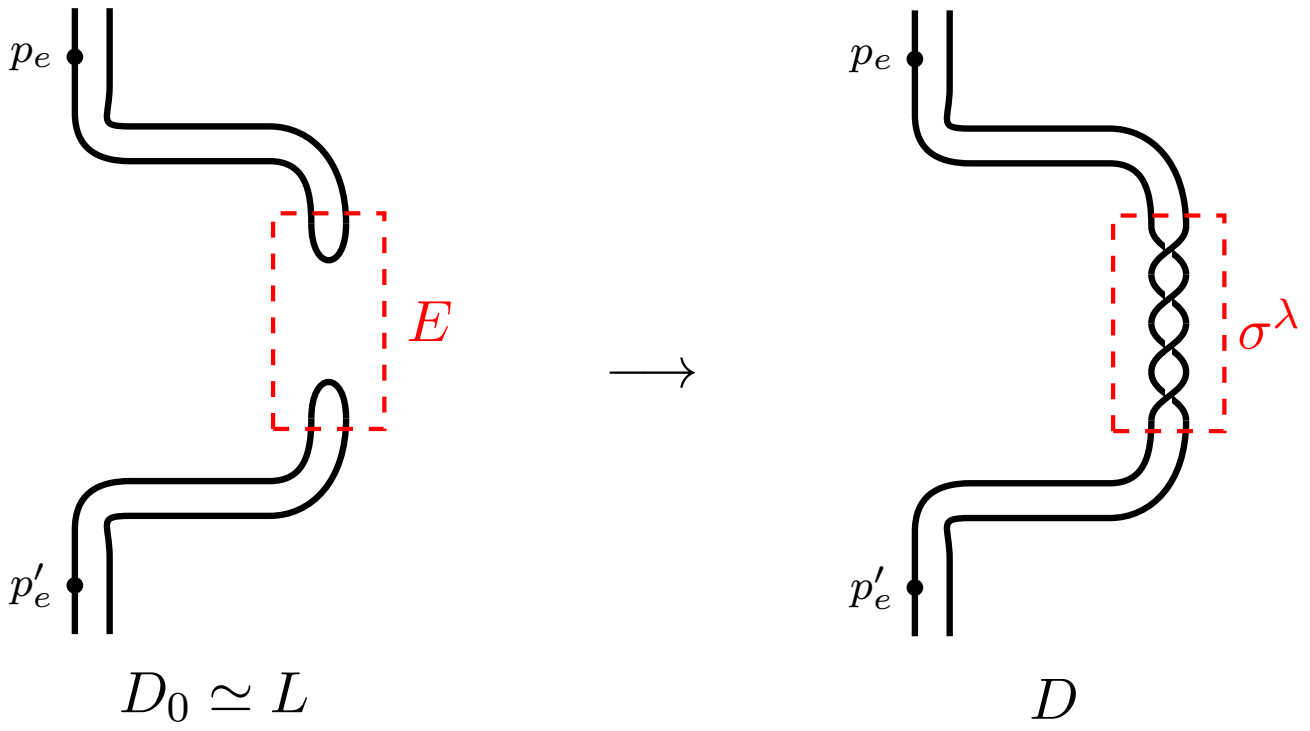
\end{construction}

\subsection{The attachment data}\label{sec:base}
Consider again the presentation of $\Z/2$ from
Section~\ref{sec:arithmetic}. The word $(+,+,0)$
imposes the relation $x_1+x_2=0$. At each site, four copies of $T(4,4)$ supply a copy of the rank-two
group $W$ with three distinguished lines $W_0, W_1,$ and $ W_+$. The line $W_0$ is the image
of one basepoint action, and $W_+$ is the image of a product of two.
The word $(+,+,0)$ therefore calls for five basepoint actions.

We attach one auxiliary link $\Pk[5]$, with one internal mark for
each of these five actions. After quotienting by its outer basepoint
action, the internal actions satisfy $z_1z_2z_3z_4z_5=0$.
The five twist boxes identify the $z_i$ with the five
chosen actions on the torus links, up to sign. Thus the link attachment quotients by
the image of their product. In the distinguished {bidegree} this image
is $W_+\otimes W_+\otimes W_0$, precisely the row that imposes
$x_1+x_2=0$.  Figure~\ref{fig:ztwo} shows the complete diagram for the group of this example, and the auxiliary link $\Pk[5]$ is the band labelled $(+,+,0)$. 

 The general construction uses one auxiliary link of this kind for each of the following monomials in basepoint actions. 

\begin{definition}[Monomials]\label{def:monomials}
Let $\wordset$ be a finite set of words of length $n$ with nonempty support, let $r=|\wordset|$ be the number of words and $k=\sum_{\omega\in\wordset}\ell(\omega)$ their total physical length. At each site $1\le i\le n$ take four copies $T^{(i,1)},\dots,T^{(i,4)}$ of the marked diagram $T(4,4)$, and let $\mathcal T$ be the disjoint union of these $4n$ diagrams. For $a\in\{0,1,2,3\}$ write $X_a^{(i,c)}$ for the basepoint action on component $a$ of $T^{(i,c)}$. We use the following monomials in these actions.
\begin{enumerate}[label=\textup{(\alph*)}]
\item For each site $i$ the ten \emph{frame monomials}
\begin{gather*}
 X_0^{(i,c)}X_1^{(i,c)}\quad(1\le c\le4),\qquad
 X_0^{(i,1)}X_0^{(i,3)}X_0^{(i,4)},\qquad
 X_0^{(i,2)}X_0^{(i,3)}X_0^{(i,4)},\\
 X_0^{(i,1)}X_0^{(i,2)},\qquad
 X_a^{(i,1)}X_a^{(i,2)}X_a^{(i,3)}X_a^{(i,4)}\quad(1\le a\le3).
\end{gather*}
\item For each word $\omega\in\wordset$ the \emph{word monomial}
\[
 F_\omega=\prod_{i\in\operatorname{supp}\omega}F_{\omega_i}^{(i)},
 \qquad\text{where}\qquad
 F_0^{(i)}=X_0^{(i,1)},\quad F_1^{(i)}=X_0^{(i,2)},\quad F_+^{(i)}=X_0^{(i,3)}X_0^{(i,4)}.
\]
\end{enumerate}
List these $\mu=10n+r$ monomials in any fixed order as $F_1,\dots,F_\mu$. Write $|F|$ for the number of factors of a monomial $F$, so that $|F_\omega|=\ell(\omega)$, and put
\[
 K=\sum_{a=1}^{\mu}|F_a|=28n+k.
\]
\end{definition}

The word monomials generalize the example above. The monomial $F_\omega$ calls for $\ell(\omega)$ basepoint actions, and its image in the relevant degree is the product row $W_\omega$ (Proposition~\ref{prop:corner}). The frame monomials make this possible. At each site they cut the top row of the four copies of $T(4,4)$ down, in that degree, to a copy of $W$ in which the images of $F_0^{(i)}$, $F_1^{(i)}$ and $F_+^{(i)}$ are the lines $W_0$, $W_1$ and $W_+$ (Lemma~\ref{lem:torus} and Proposition~\ref{prop:frame}).

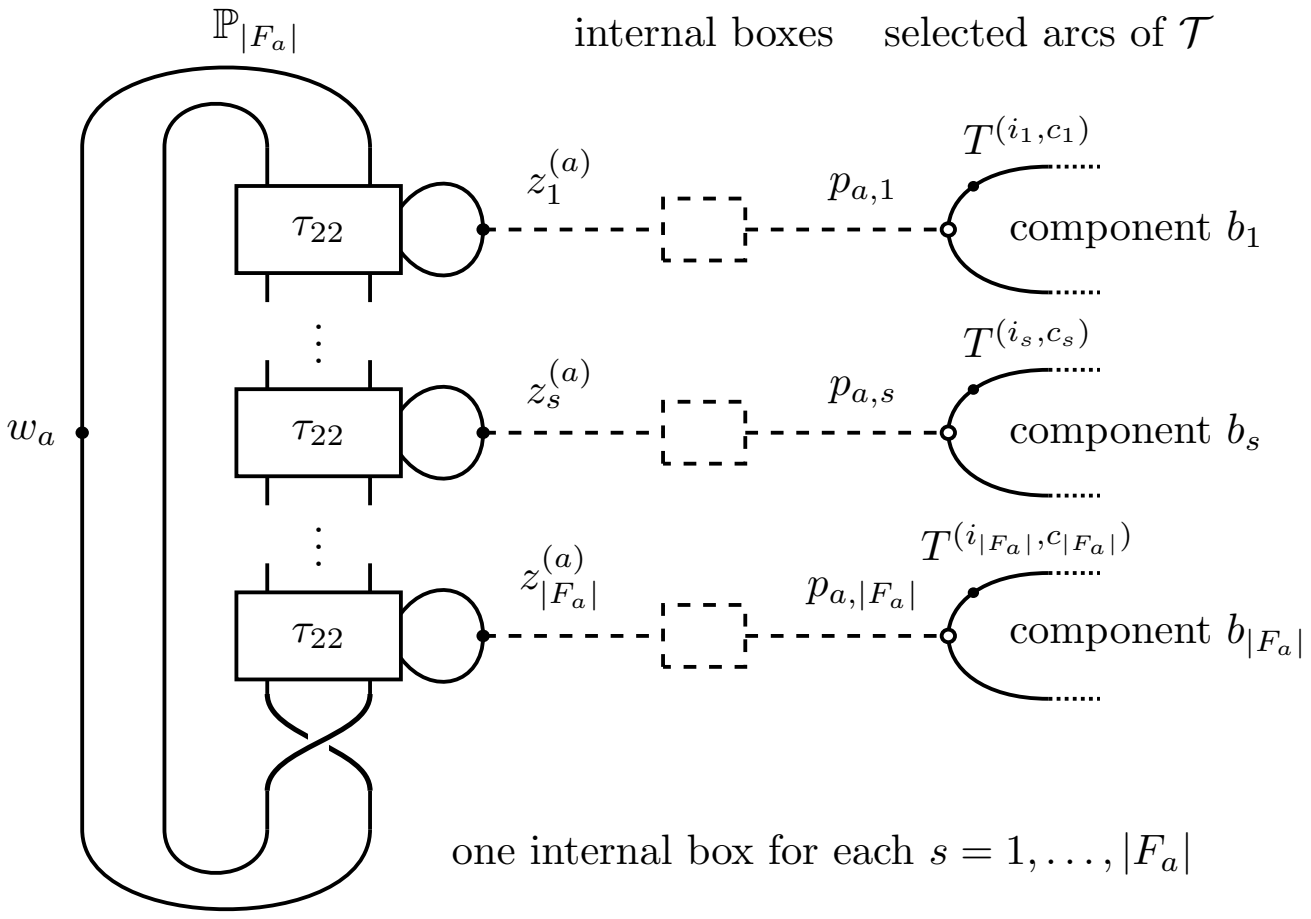
\begin{figure}[htbp]
\centering
\scalebox{.8}{\begin{tikzpicture}[x=.85cm,y=.8cm,color=black,
                    line width=.9pt,font=\small]
  \node at (-.1,7.45) {$\Pk[|F_a|]$};
  \node at (4.25,7.45) {internal boxes};
  \node at (7.6,7.45) {selected arcs of $\mathcal T$};
  \foreach \y/\s in {5.4/1,3.3/s,1.2/{|F_a|}}{
    \draw[fill=white] (-.3,\y-.45) rectangle (1.3,\y+.45);
    \node at (.5,\y) {$\auxiliarytangle$};
    \draw (1.3,\y+.23)
      .. controls (1.6,\y+.65) and (2.1,\y+.5) .. (2.1,\y)
      .. controls (2.1,\y-.5) and (1.6,\y-.65) .. (1.3,\y-.23);
    \fill (2.1,\y) circle (.065);
    \node[above] at (2.85,\y+.08) {$z_{\s}^{(a)}$};
    \draw[dashed] (2.1,\y)--(3.85,\y);
    \draw[dashed,fill=white]
      (3.85,\y-.32) rectangle (4.65,\y+.32);
    \draw[dashed] (4.65,\y)--(6.625,\y);
    \node[above] at (5.8,\y+.08) {$p_{a,\s}$};
    \draw (7.6,\y+.65)
      .. controls (6.3,\y+.65) and (6.3,\y-.65) .. (7.6,\y-.65);
    \draw[densely dotted] (7.6,\y+.65)--(8.1,\y+.65);
    \draw[densely dotted] (7.6,\y-.65)--(8.1,\y-.65);
    \node at (7.4,\y+.98) {$T^{(i_{\s},c_{\s})}$};
    \node[right] at (7.05,\y) {component $b_{\s}$};
    \draw[fill=white] (6.625,\y) circle (.065);
    \fill (6.86875,\y+.446875) circle (.055);
  }
  \foreach \x in {0,1}{
    \draw (\x,5.85)--(\x,6.25);
    \draw (\x,4.65)--(\x,4.95);
    \draw (\x,3.75)--(\x,4.05);
    \draw (\x,2.55)--(\x,2.85);
    \draw (\x,1.65)--(\x,1.95);
    \draw (\x,.6)--(\x,.75);
    \draw (\x,-.4)--(\x,-.8);
  }
  \node at (.5,4.35) {$\vdots$};
  \node at (.5,2.25) {$\vdots$};
  \Pcross{0}{-.4}
  \draw (0,6.25)
    .. controls +(0,.6) and +(0,.6) .. (-1,6.25)
    -- (-1,-.8)
    .. controls +(0,-.6) and +(0,-.6) .. (0,-.8);
  \draw (1,6.25)
    .. controls +(0,1.1) and +(0,1.1) .. (-1.8,6.25)
    -- (-1.8,-.8)
    .. controls +(0,-1.1) and +(0,-1.1) .. (1,-.8);
  \fill (-1.8,3.3) circle (.065);
  \node[left] at (-1.87,3.3) {$w_a$};
  \node at (5.4,-1.05)
    {one internal box for each $s=1,\ldots,|F_a|$};
\end{tikzpicture}}
\caption{The internal attachments of step~2 of Construction~\ref{con:assembly} for one auxiliary link $\Pk[|F_a|]$, with $F_a=\prod_{s=1}^{|F_a|}X_{b_s}^{(i_s,c_s)}$. Dashed horizontal lines record the attachment data, and the fingers and twists are added in step~4.}
\label{fig:assembly}
\end{figure}

 \begin{construction}[Assembly of the link]\label{con:assembly}
Let $\wordset$ and the monomials $F_1,\dots,F_\mu$ be as in Definition~\ref{def:monomials}. We construct a marked link diagram $\assemblydiagram$ in four steps. We explain the effect of the construction on the basepoint actions in the top homological degree (as proved in Sections~\ref{sec:twists}--\ref{sec:integral}) along the way. 
\begin{enumerate}[label=\textup{\arabic*.}]
\item \emph{The split base} (Figure~\ref{fig:ztwo}). For each $1\le a\le\mu$ add to $\mathcal T$ a disjoint copy of $\Pk[|F_a|]$, with internal basepoints $z_1^{(a)},\dots,z_{|F_a|}^{(a)}$ and outer basepoint $w_a$. The resulting diagram of $4n+\mu$ disjoint links is
\[
 \assemblybase=\mathcal T\sqcup\bigsqcup_{a=1}^{\mu}\Pk[|F_a|].
\]

\noindent  \emph{Effect.} The top row of $\assemblybase$ is the tensor product of the top rows of its pieces (Lemma~\ref{lem:kunneth}), so the basepoint actions of different pieces are independent. Each auxiliary link contributes one relation. {We use $z_s^{(a)}$ for both the marked point and its basepoint action.} After quotienting by the action at $w_a$, these actions satisfy $z_1^{(a)}z_2^{(a)}\cdots z_{|F_a|}^{(a)}=0$ (Lemma~\ref{lem:integral-cyclic}). 
 
\item \emph{Internal attachments} (Figure~\ref{fig:assembly}). We assign one twist box to each factor of each monomial. If the $s$-th factor of $F_a$ is $X_b^{(i,c)}$, choose a point $p_{a,s}$ on component $b$ of $T^{(i,c)}$, away from its crossings and marked points, and prescribe a twist box for the pair $(z_s^{(a)},p_{a,s})$. The points $p_{a,s}$ are chosen pairwise distinct. This gives $K$ internal twist boxes.

\noindent  \emph{Effect.} The box for the pair $(z_s^{(a)},p_{a,s})$ imposes $z_s^{(a)}=\pm X_b^{(i,c)}$ (Theorem~\ref{thm:twist}). The relation of step~1 becomes $F_a=0$, in the sense that the image of the monomial $F_a$ is quotiented out of the top row of $\mathcal T$ (Lemma~\ref{lem:evaluation}). 
 
\item \emph{The outer chain} (Figure~\ref{fig:ztwo}). For each $1\le a<\mu$ prescribe a twist box joining the outer components of $\Pk[|F_a|]$ and $\Pk[|F_{a+1}|]$. Use pairwise disjoint attachment arcs that avoid the basepoints $w_1,\dots,w_\mu$. This gives $\mu-1$ outer twist boxes. Hence, the total number of twist boxes is $\twistbox=K+\mu-1$.

\noindent \emph{Effect.} The box between $\Pk[|F_a|]$ and $\Pk[|F_{a+1}|]$ makes the actions at $w_a$ and $w_{a+1}$ agree up to sign. Reduced homology at the basepoint $w_1$ quotients the top row by the action at $w_1$ (Lemma~\ref{lem:reduced-top}), and therefore by the action at every $w_a$, as the relations of step~1 require. 
 
\item \emph{Fingers and twists} (Figure~\ref{fig:fingers}). Apply Construction~\ref{con:fingers} to $\assemblybase$ and all $\twistbox$ prescribed pairs at once, retaining the basepoints $w_a$ and the marked points on the copies $T^{(i,c)}$. Let $\rho$ be the number defined there, and let $\lambda$ be the smallest even integer with
\[
 \lambda\ge\frac{\rho}{2}+72n+2k+2.
\]

{We may instead choose a common even length $\lambda$ satisfying the local bound~\eqref{eq:local-deficit} at every box (Lemma~\ref{lem:local-length}). This is how we obtain the linear crossing bound in Theorem~\ref{thm:main}. Fill every twist box} with $\sigma^\lambda$ and call the resulting diagram $\assemblydiagram$. Choose an orientation of each component, and let $w=w_1$ be the distinguished basepoint.

\noindent  \emph{Effect.} No further relation is imposed. The twist regions are long enough for Theorem~\ref{thm:twist} to apply at all boxes at once, and the gradings of the top row shift as recorded in \eqref{eq:final-degrees}. 
\end{enumerate}
\end{construction}

 The number $72n+2k$ in step~4 equals $16n+2K$. It is the sum, over the pieces of $\assemblybase$, of the number of crossings minus the top degree, which is $12-8$ for each copy of $T(4,4)$ and $(6\ell+1)-(4\ell+1)$ for $\Pk[\ell]$ (Lemma~\ref{lem:torus} and Proposition~\ref{prop:cyclic}). With this value, $\lambda$ satisfies the hypothesis of Theorem~\ref{thm:twist} at every twist box. 
The four steps described above give the reduced top row of $\assemblydiagram$ as the top row of $\mathcal T$ modulo the images of $F_1,\dots,F_\mu$, up to a grading shift. This recovers $G_\wordset$ in the relevant quantum degree (Proposition~\ref{prop:corner} and Theorem~\ref{thm:realization-Z}). 

{Figure~\ref{fig:one-torus} shows steps~2 and~4 in full in the smallest case. One copy of $T(4,4)$ and the frame monomial $X_0X_1$ require the auxiliary link $\Pk[2]$ and two twist boxes. The fingers cross no other strand, and the bound of step~4 for this split base is $(12-8)+(13-9)+2=10$. We compute the top row of this diagram in Example~\ref{ex:one-torus}.}

\begin{figure}[htbp]
\centering
\begin{tikzpicture}[x=1mm,y=1mm,line cap=round,line join=round]
  \def\ZtwoTorus{\foreach \y/\a in {11/0,10/1,9/2,8/0,7/1,6/2,5/0,4/1,3/2,2/0,1/1,0/2}{
      \pgfmathtruncatemacro{\b}{\a+1}
      \foreach \j in {0,1,2,3}{\ifnum\j=\a\relax\else\ifnum\j=\b\relax\else\Pstr{\j}{\y}\fi\fi}
      \Pcross{\a}{\y}}
    \foreach \j in {0,1,2,3}{
      \draw (\j,12) .. controls +(0,{.9+.65*\j}) and +(0,{.9+.65*\j}) .. ({-1-\j},12) -- ({-1-\j},0)
        .. controls +(0,{-.9-.65*\j}) and +(0,{-.9-.65*\j}) .. (\j,0);
      \fill (\j,12) circle[radius=.11mm];}}
  \tikzset{zband/.style={line width=.42mm,black!38},
           zfinger/.style={line width=.3pt,preaction={draw,white,line width=1.1pt}},
           zchain/.style={line width=.3pt},
           zbox/.style={fill=black,draw=black,line width=.15pt},
           zcbox/.style={fill=black!30,draw=black,line width=.2pt},
           znode/.style={fill=white,draw=black,line width=.2pt}}
  \draw[black!25,line width=.3pt,rounded corners=1mm] (-0.2,-32.5) rectangle (38.7,14.46);
  \node[font=\footnotesize,anchor=south] at (19.1,14.36) {site $1$};
  \draw[black!25,line width=.3pt,rounded corners=1mm] (41.2,-32.5) rectangle (80.1,14.46);
  \node[font=\footnotesize,anchor=south] at (60.5,14.36) {site $2$};
  \draw[black!25,line width=.3pt,rounded corners=1mm] (82.6,-32.5) rectangle (121.5,14.46);
  \node[font=\footnotesize,anchor=south] at (101.9,14.36) {site $3$};
  \draw[zband] (0.5,0) -- (6.55,0);
  \draw[zband] (0.5,-3.5) -- (15.55,-3.5);
  \draw[zband] (0.5,-7) -- (24.55,-7);
  \draw[zband] (0.5,-10.5) -- (33.55,-10.5);
  \draw[zband] (0.5,-14) -- (34.55,-14);
  \draw[zband] (0.5,-17.5) -- (35.55,-17.5);
  \draw[zband] (0.5,-21) -- (17.55,-21);
  \draw[zband] (0.5,-24.5) -- (32.55,-24.5);
  \draw[zband] (0.5,-28) -- (30.55,-28);
  \draw[zband] (0.5,-31.5) -- (39.8,-31.5);
  \draw[zband] (41.9,0) -- (47.95,0);
  \draw[zband] (41.9,-3.5) -- (56.95,-3.5);
  \draw[zband] (41.9,-7) -- (65.95,-7);
  \draw[zband] (41.9,-10.5) -- (74.95,-10.5);
  \draw[zband] (41.9,-14) -- (75.95,-14);
  \draw[zband] (41.9,-17.5) -- (76.95,-17.5);
  \draw[zband] (41.9,-21) -- (58.95,-21);
  \draw[zband] (41.9,-24.5) -- (73.95,-24.5);
  \draw[zband] (41.9,-28) -- (71.95,-28);
  \draw[zband] (41.9,-31.5) -- (81.2,-31.5);
  \draw[zband] (83.3,0) -- (89.35,0);
  \draw[zband] (83.3,-3.5) -- (98.35,-3.5);
  \draw[zband] (83.3,-7) -- (107.35,-7);
  \draw[zband] (83.3,-10.5) -- (116.35,-10.5);
  \draw[zband] (83.3,-14) -- (117.35,-14);
  \draw[zband] (83.3,-17.5) -- (118.35,-17.5);
  \draw[zband] (83.3,-21) -- (100.35,-21);
  \draw[zband] (83.3,-24.5) -- (115.35,-24.5);
  \draw[zband] (83.3,-28) -- (113.35,-28);
  \draw[zband] (83.3,-31.5) -- (121.35,-31.5);
  \draw[zband] (0.5,-36.2) -- (92.35,-36.2);
  \draw[zband] (0.5,-39.7) -- (59.95,-39.7);
  \draw[zband] (0.5,-43.2) -- (101.35,-43.2);
  \draw[zband] (0.5,-46.7) -- (102.35,-46.7);
  \draw[zband] (0.5,-50.2) -- (93.35,-50.2);
  \draw[zband] (0.5,-53.7) -- (119.35,-53.7);
  \draw[zband] (0.5,-57.2) -- (120.35,-57.2);
  \draw[zchain] (1.2,0) -- (1.2,-3.5);
  \draw[zchain] (1.2,-3.5) -- (1.2,-7);
  \draw[zchain] (1.2,-7) -- (1.2,-10.5);
  \draw[zchain] (1.2,-10.5) -- (1.2,-14);
  \draw[zchain] (1.2,-14) -- (1.2,-17.5);
  \draw[zchain] (1.2,-17.5) -- (1.2,-21);
  \draw[zchain] (1.2,-21) -- (1.2,-24.5);
  \draw[zchain] (1.2,-24.5) -- (1.2,-28);
  \draw[zchain] (1.2,-28) -- (1.2,-31.5);
  \draw[zchain] (39.8,-31.5) -- (39.8,0) -- (41.9,0);
  \draw[zchain] (42.6,0) -- (42.6,-3.5);
  \draw[zchain] (42.6,-3.5) -- (42.6,-7);
  \draw[zchain] (42.6,-7) -- (42.6,-10.5);
  \draw[zchain] (42.6,-10.5) -- (42.6,-14);
  \draw[zchain] (42.6,-14) -- (42.6,-17.5);
  \draw[zchain] (42.6,-17.5) -- (42.6,-21);
  \draw[zchain] (42.6,-21) -- (42.6,-24.5);
  \draw[zchain] (42.6,-24.5) -- (42.6,-28);
  \draw[zchain] (42.6,-28) -- (42.6,-31.5);
  \draw[zchain] (81.2,-31.5) -- (81.2,0) -- (83.3,0);
  \draw[zchain] (84,0) -- (84,-3.5);
  \draw[zchain] (84,-3.5) -- (84,-7);
  \draw[zchain] (84,-7) -- (84,-10.5);
  \draw[zchain] (84,-10.5) -- (84,-14);
  \draw[zchain] (84,-14) -- (84,-17.5);
  \draw[zchain] (84,-17.5) -- (84,-21);
  \draw[zchain] (84,-21) -- (84,-24.5);
  \draw[zchain] (84,-24.5) -- (84,-28);
  \draw[zchain] (84,-28) -- (84,-31.5);
  \draw[zchain] (84,-31.5) -- (84,-36.2);
  \draw[zchain] (1.2,-36.2) -- (1.2,-39.7);
  \draw[zchain] (1.2,-39.7) -- (1.2,-43.2);
  \draw[zchain] (1.2,-43.2) -- (1.2,-46.7);
  \draw[zchain] (1.2,-46.7) -- (1.2,-50.2);
  \draw[zchain] (1.2,-50.2) -- (1.2,-53.7);
  \draw[zchain] (1.2,-53.7) -- (1.2,-57.2);
  \draw[zcbox] (0.84,-2.11) rectangle (1.56,-1.39);
  \draw[zcbox] (0.84,-5.61) rectangle (1.56,-4.89);
  \draw[zcbox] (0.84,-9.11) rectangle (1.56,-8.39);
  \draw[zcbox] (0.84,-12.61) rectangle (1.56,-11.89);
  \draw[zcbox] (0.84,-16.11) rectangle (1.56,-15.39);
  \draw[zcbox] (0.84,-19.61) rectangle (1.56,-18.89);
  \draw[zcbox] (0.84,-23.11) rectangle (1.56,-22.39);
  \draw[zcbox] (0.84,-26.61) rectangle (1.56,-25.89);
  \draw[zcbox] (0.84,-30.11) rectangle (1.56,-29.39);
  \draw[zcbox] (39.44,-16.11) rectangle (40.16,-15.39);
  \draw[zcbox] (42.24,-2.11) rectangle (42.96,-1.39);
  \draw[zcbox] (42.24,-5.61) rectangle (42.96,-4.89);
  \draw[zcbox] (42.24,-9.11) rectangle (42.96,-8.39);
  \draw[zcbox] (42.24,-12.61) rectangle (42.96,-11.89);
  \draw[zcbox] (42.24,-16.11) rectangle (42.96,-15.39);
  \draw[zcbox] (42.24,-19.61) rectangle (42.96,-18.89);
  \draw[zcbox] (42.24,-23.11) rectangle (42.96,-22.39);
  \draw[zcbox] (42.24,-26.61) rectangle (42.96,-25.89);
  \draw[zcbox] (42.24,-30.11) rectangle (42.96,-29.39);
  \draw[zcbox] (80.84,-16.11) rectangle (81.56,-15.39);
  \draw[zcbox] (83.64,-2.11) rectangle (84.36,-1.39);
  \draw[zcbox] (83.64,-5.61) rectangle (84.36,-4.89);
  \draw[zcbox] (83.64,-9.11) rectangle (84.36,-8.39);
  \draw[zcbox] (83.64,-12.61) rectangle (84.36,-11.89);
  \draw[zcbox] (83.64,-16.11) rectangle (84.36,-15.39);
  \draw[zcbox] (83.64,-19.61) rectangle (84.36,-18.89);
  \draw[zcbox] (83.64,-23.11) rectangle (84.36,-22.39);
  \draw[zcbox] (83.64,-26.61) rectangle (84.36,-25.89);
  \draw[zcbox] (83.64,-30.11) rectangle (84.36,-29.39);
  \draw[zcbox] (83.64,-34.21) rectangle (84.36,-33.49);
  \draw[zcbox] (0.84,-38.31) rectangle (1.56,-37.59);
  \draw[zcbox] (0.84,-41.81) rectangle (1.56,-41.09);
  \draw[zcbox] (0.84,-45.31) rectangle (1.56,-44.59);
  \draw[zcbox] (0.84,-48.81) rectangle (1.56,-48.09);
  \draw[zcbox] (0.84,-52.31) rectangle (1.56,-51.59);
  \draw[zcbox] (0.84,-55.81) rectangle (1.56,-55.09);
  \draw[zfinger] (7.336,5.4) .. controls (7.336,4.1) and (5.7,3.6) .. (5.7,2.3) -- (5.7,0.4);
  \draw[zfinger] (7.548,5.4) .. controls (7.548,4.1) and (6.7,3.6) .. (6.7,2.3) -- (6.7,-13.6);
  \draw[zfinger] (7.76,5.4) .. controls (7.76,4.1) and (7.7,3.6) .. (7.7,2.3) -- (7.7,-20.6);
  \draw[zfinger] (7.972,5.4) .. controls (7.972,4.1) and (8.7,3.6) .. (8.7,2.3) -- (8.7,-35.8);
  \draw[zfinger] (8.184,5.4) .. controls (8.184,4.1) and (9.7,3.6) .. (9.7,2.3) -- (9.7,-53.3);
  \draw[zfinger] (5.958,5.4) .. controls (5.958,4.1) and (3.7,3.6) .. (3.7,2.3) -- (3.7,0.4);
  \draw[zfinger] (6.382,5.4) .. controls (6.382,4.1) and (4.7,3.6) .. (4.7,2.3) -- (4.7,-24.1);
  \draw[zfinger] (4.58,5.4) .. controls (4.58,4.1) and (2.7,3.6) .. (2.7,2.3) -- (2.7,-27.6);
  \draw[zfinger] (9.35,5.4) .. controls (9.35,4.1) and (10.7,3.6) .. (10.7,2.3) -- (10.7,-31.1);
  \draw[zfinger] (16.336,5.4) .. controls (16.336,4.1) and (14.7,3.6) .. (14.7,2.3) -- (14.7,-3.1);
  \draw[zfinger] (16.548,5.4) .. controls (16.548,4.1) and (15.7,3.6) .. (15.7,2.3) -- (15.7,-17.1);
  \draw[zfinger] (16.76,5.4) .. controls (16.76,4.1) and (16.7,3.6) .. (16.7,2.3) -- (16.7,-20.6);
  \draw[zfinger] (16.972,5.4) .. controls (16.972,4.1) and (17.7,3.6) .. (17.7,2.3) -- (17.7,-39.3);
  \draw[zfinger] (17.184,5.4) .. controls (17.184,4.1) and (18.7,3.6) .. (18.7,2.3) -- (18.7,-42.8);
  \draw[zfinger] (14.958,5.4) .. controls (14.958,4.1) and (12.7,3.6) .. (12.7,2.3) -- (12.7,-3.1);
  \draw[zfinger] (15.382,5.4) .. controls (15.382,4.1) and (13.7,3.6) .. (13.7,2.3) -- (13.7,-24.1);
  \draw[zfinger] (13.58,5.4) .. controls (13.58,4.1) and (11.7,3.6) .. (11.7,2.3) -- (11.7,-27.6);
  \draw[zfinger] (18.35,5.4) .. controls (18.35,4.1) and (19.7,3.6) .. (19.7,2.3) -- (19.7,-31.1);
  \draw[zfinger] (25.336,5.4) .. controls (25.336,4.1) and (23.7,3.6) .. (23.7,2.3) -- (23.7,-6.6);
  \draw[zfinger] (25.548,5.4) .. controls (25.548,4.1) and (24.7,3.6) .. (24.7,2.3) -- (24.7,-13.6);
  \draw[zfinger] (25.76,5.4) .. controls (25.76,4.1) and (25.7,3.6) .. (25.7,2.3) -- (25.7,-17.1);
  \draw[zfinger] (25.972,5.4) .. controls (25.972,4.1) and (26.7,3.6) .. (26.7,2.3) -- (26.7,-49.8);
  \draw[zfinger] (26.184,5.4) .. controls (26.184,4.1) and (27.7,3.6) .. (27.7,2.3) -- (27.7,-56.8);
  \draw[zfinger] (23.958,5.4) .. controls (23.958,4.1) and (21.7,3.6) .. (21.7,2.3) -- (21.7,-6.6);
  \draw[zfinger] (24.382,5.4) .. controls (24.382,4.1) and (22.7,3.6) .. (22.7,2.3) -- (22.7,-24.1);
  \draw[zfinger] (22.58,5.4) .. controls (22.58,4.1) and (20.7,3.6) .. (20.7,2.3) -- (20.7,-27.6);
  \draw[zfinger] (27.35,5.4) .. controls (27.35,4.1) and (28.7,3.6) .. (28.7,2.3) -- (28.7,-31.1);
  \draw[zfinger] (34.336,5.4) .. controls (34.336,4.1) and (32.7,3.6) .. (32.7,2.3) -- (32.7,-10.1);
  \draw[zfinger] (34.548,5.4) .. controls (34.548,4.1) and (33.7,3.6) .. (33.7,2.3) -- (33.7,-13.6);
  \draw[zfinger] (34.76,5.4) .. controls (34.76,4.1) and (34.7,3.6) .. (34.7,2.3) -- (34.7,-17.1);
  \draw[zfinger] (34.972,5.4) .. controls (34.972,4.1) and (35.7,3.6) .. (35.7,2.3) -- (35.7,-49.8);
  \draw[zfinger] (35.184,5.4) .. controls (35.184,4.1) and (36.7,3.6) .. (36.7,2.3) -- (36.7,-56.8);
  \draw[zfinger] (32.958,5.4) .. controls (32.958,4.1) and (30.7,3.6) .. (30.7,2.3) -- (30.7,-10.1);
  \draw[zfinger] (33.382,5.4) .. controls (33.382,4.1) and (31.7,3.6) .. (31.7,2.3) -- (31.7,-24.1);
  \draw[zfinger] (31.58,5.4) .. controls (31.58,4.1) and (29.7,3.6) .. (29.7,2.3) -- (29.7,-27.6);
  \draw[zfinger] (36.35,5.4) .. controls (36.35,4.1) and (37.7,3.6) .. (37.7,2.3) -- (37.7,-31.1);
  \draw[zfinger] (48.736,5.4) .. controls (48.736,4.1) and (47.1,3.6) .. (47.1,2.3) -- (47.1,0.4);
  \draw[zfinger] (48.948,5.4) .. controls (48.948,4.1) and (48.1,3.6) .. (48.1,2.3) -- (48.1,-13.6);
  \draw[zfinger] (49.16,5.4) .. controls (49.16,4.1) and (49.1,3.6) .. (49.1,2.3) -- (49.1,-20.6);
  \draw[zfinger] (49.372,5.4) .. controls (49.372,4.1) and (50.1,3.6) .. (50.1,2.3) -- (50.1,-35.8);
  \draw[zfinger] (49.584,5.4) .. controls (49.584,4.1) and (51.1,3.6) .. (51.1,2.3) -- (51.1,-56.8);
  \draw[zfinger] (47.358,5.4) .. controls (47.358,4.1) and (45.1,3.6) .. (45.1,2.3) -- (45.1,0.4);
  \draw[zfinger] (47.782,5.4) .. controls (47.782,4.1) and (46.1,3.6) .. (46.1,2.3) -- (46.1,-24.1);
  \draw[zfinger] (45.98,5.4) .. controls (45.98,4.1) and (44.1,3.6) .. (44.1,2.3) -- (44.1,-27.6);
  \draw[zfinger] (50.75,5.4) .. controls (50.75,4.1) and (52.1,3.6) .. (52.1,2.3) -- (52.1,-31.1);
  \draw[zfinger] (57.736,5.4) .. controls (57.736,4.1) and (56.1,3.6) .. (56.1,2.3) -- (56.1,-3.1);
  \draw[zfinger] (57.948,5.4) .. controls (57.948,4.1) and (57.1,3.6) .. (57.1,2.3) -- (57.1,-17.1);
  \draw[zfinger] (58.16,5.4) .. controls (58.16,4.1) and (58.1,3.6) .. (58.1,2.3) -- (58.1,-20.6);
  \draw[zfinger] (58.372,5.4) .. controls (58.372,4.1) and (59.1,3.6) .. (59.1,2.3) -- (59.1,-39.3);
  \draw[zfinger] (58.584,5.4) .. controls (58.584,4.1) and (60.1,3.6) .. (60.1,2.3) -- (60.1,-46.3);
  \draw[zfinger] (56.358,5.4) .. controls (56.358,4.1) and (54.1,3.6) .. (54.1,2.3) -- (54.1,-3.1);
  \draw[zfinger] (56.782,5.4) .. controls (56.782,4.1) and (55.1,3.6) .. (55.1,2.3) -- (55.1,-24.1);
  \draw[zfinger] (54.98,5.4) .. controls (54.98,4.1) and (53.1,3.6) .. (53.1,2.3) -- (53.1,-27.6);
  \draw[zfinger] (59.75,5.4) .. controls (59.75,4.1) and (61.1,3.6) .. (61.1,2.3) -- (61.1,-31.1);
  \draw[zfinger] (66.736,5.4) .. controls (66.736,4.1) and (65.1,3.6) .. (65.1,2.3) -- (65.1,-6.6);
  \draw[zfinger] (66.948,5.4) .. controls (66.948,4.1) and (66.1,3.6) .. (66.1,2.3) -- (66.1,-13.6);
  \draw[zfinger] (67.16,5.4) .. controls (67.16,4.1) and (67.1,3.6) .. (67.1,2.3) -- (67.1,-17.1);
  \draw[zfinger] (67.372,5.4) .. controls (67.372,4.1) and (68.1,3.6) .. (68.1,2.3) -- (68.1,-49.8);
  \draw[zfinger] (67.584,5.4) .. controls (67.584,4.1) and (69.1,3.6) .. (69.1,2.3) -- (69.1,-53.3);
  \draw[zfinger] (65.358,5.4) .. controls (65.358,4.1) and (63.1,3.6) .. (63.1,2.3) -- (63.1,-6.6);
  \draw[zfinger] (65.782,5.4) .. controls (65.782,4.1) and (64.1,3.6) .. (64.1,2.3) -- (64.1,-24.1);
  \draw[zfinger] (63.98,5.4) .. controls (63.98,4.1) and (62.1,3.6) .. (62.1,2.3) -- (62.1,-27.6);
  \draw[zfinger] (68.75,5.4) .. controls (68.75,4.1) and (70.1,3.6) .. (70.1,2.3) -- (70.1,-31.1);
  \draw[zfinger] (75.736,5.4) .. controls (75.736,4.1) and (74.1,3.6) .. (74.1,2.3) -- (74.1,-10.1);
  \draw[zfinger] (75.948,5.4) .. controls (75.948,4.1) and (75.1,3.6) .. (75.1,2.3) -- (75.1,-13.6);
  \draw[zfinger] (76.16,5.4) .. controls (76.16,4.1) and (76.1,3.6) .. (76.1,2.3) -- (76.1,-17.1);
  \draw[zfinger] (76.372,5.4) .. controls (76.372,4.1) and (77.1,3.6) .. (77.1,2.3) -- (77.1,-49.8);
  \draw[zfinger] (76.584,5.4) .. controls (76.584,4.1) and (78.1,3.6) .. (78.1,2.3) -- (78.1,-53.3);
  \draw[zfinger] (74.358,5.4) .. controls (74.358,4.1) and (72.1,3.6) .. (72.1,2.3) -- (72.1,-10.1);
  \draw[zfinger] (74.782,5.4) .. controls (74.782,4.1) and (73.1,3.6) .. (73.1,2.3) -- (73.1,-24.1);
  \draw[zfinger] (72.98,5.4) .. controls (72.98,4.1) and (71.1,3.6) .. (71.1,2.3) -- (71.1,-27.6);
  \draw[zfinger] (77.75,5.4) .. controls (77.75,4.1) and (79.1,3.6) .. (79.1,2.3) -- (79.1,-31.1);
  \draw[zfinger] (90.136,5.4) .. controls (90.136,4.1) and (88.5,3.6) .. (88.5,2.3) -- (88.5,0.4);
  \draw[zfinger] (90.348,5.4) .. controls (90.348,4.1) and (89.5,3.6) .. (89.5,2.3) -- (89.5,-13.6);
  \draw[zfinger] (90.56,5.4) .. controls (90.56,4.1) and (90.5,3.6) .. (90.5,2.3) -- (90.5,-20.6);
  \draw[zfinger] (90.772,5.4) .. controls (90.772,4.1) and (91.5,3.6) .. (91.5,2.3) -- (91.5,-35.8);
  \draw[zfinger] (90.984,5.4) .. controls (90.984,4.1) and (92.5,3.6) .. (92.5,2.3) -- (92.5,-49.8);
  \draw[zfinger] (88.758,5.4) .. controls (88.758,4.1) and (86.5,3.6) .. (86.5,2.3) -- (86.5,0.4);
  \draw[zfinger] (89.182,5.4) .. controls (89.182,4.1) and (87.5,3.6) .. (87.5,2.3) -- (87.5,-24.1);
  \draw[zfinger] (87.38,5.4) .. controls (87.38,4.1) and (85.5,3.6) .. (85.5,2.3) -- (85.5,-27.6);
  \draw[zfinger] (92.15,5.4) .. controls (92.15,4.1) and (93.5,3.6) .. (93.5,2.3) -- (93.5,-31.1);
  \draw[zfinger] (99.136,5.4) .. controls (99.136,4.1) and (97.5,3.6) .. (97.5,2.3) -- (97.5,-3.1);
  \draw[zfinger] (99.348,5.4) .. controls (99.348,4.1) and (98.5,3.6) .. (98.5,2.3) -- (98.5,-17.1);
  \draw[zfinger] (99.56,5.4) .. controls (99.56,4.1) and (99.5,3.6) .. (99.5,2.3) -- (99.5,-20.6);
  \draw[zfinger] (99.772,5.4) .. controls (99.772,4.1) and (100.5,3.6) .. (100.5,2.3) -- (100.5,-42.8);
  \draw[zfinger] (99.984,5.4) .. controls (99.984,4.1) and (101.5,3.6) .. (101.5,2.3) -- (101.5,-46.3);
  \draw[zfinger] (97.758,5.4) .. controls (97.758,4.1) and (95.5,3.6) .. (95.5,2.3) -- (95.5,-3.1);
  \draw[zfinger] (98.182,5.4) .. controls (98.182,4.1) and (96.5,3.6) .. (96.5,2.3) -- (96.5,-24.1);
  \draw[zfinger] (96.38,5.4) .. controls (96.38,4.1) and (94.5,3.6) .. (94.5,2.3) -- (94.5,-27.6);
  \draw[zfinger] (101.15,5.4) .. controls (101.15,4.1) and (102.5,3.6) .. (102.5,2.3) -- (102.5,-31.1);
  \draw[zfinger] (108.136,5.4) .. controls (108.136,4.1) and (106.5,3.6) .. (106.5,2.3) -- (106.5,-6.6);
  \draw[zfinger] (108.348,5.4) .. controls (108.348,4.1) and (107.5,3.6) .. (107.5,2.3) -- (107.5,-13.6);
  \draw[zfinger] (108.56,5.4) .. controls (108.56,4.1) and (108.5,3.6) .. (108.5,2.3) -- (108.5,-17.1);
  \draw[zfinger] (108.772,5.4) .. controls (108.772,4.1) and (109.5,3.6) .. (109.5,2.3) -- (109.5,-53.3);
  \draw[zfinger] (108.984,5.4) .. controls (108.984,4.1) and (110.5,3.6) .. (110.5,2.3) -- (110.5,-56.8);
  \draw[zfinger] (106.758,5.4) .. controls (106.758,4.1) and (104.5,3.6) .. (104.5,2.3) -- (104.5,-6.6);
  \draw[zfinger] (107.182,5.4) .. controls (107.182,4.1) and (105.5,3.6) .. (105.5,2.3) -- (105.5,-24.1);
  \draw[zfinger] (105.38,5.4) .. controls (105.38,4.1) and (103.5,3.6) .. (103.5,2.3) -- (103.5,-27.6);
  \draw[zfinger] (110.15,5.4) .. controls (110.15,4.1) and (111.5,3.6) .. (111.5,2.3) -- (111.5,-31.1);
  \draw[zfinger] (117.136,5.4) .. controls (117.136,4.1) and (115.5,3.6) .. (115.5,2.3) -- (115.5,-10.1);
  \draw[zfinger] (117.348,5.4) .. controls (117.348,4.1) and (116.5,3.6) .. (116.5,2.3) -- (116.5,-13.6);
  \draw[zfinger] (117.56,5.4) .. controls (117.56,4.1) and (117.5,3.6) .. (117.5,2.3) -- (117.5,-17.1);
  \draw[zfinger] (117.772,5.4) .. controls (117.772,4.1) and (118.5,3.6) .. (118.5,2.3) -- (118.5,-53.3);
  \draw[zfinger] (117.984,5.4) .. controls (117.984,4.1) and (119.5,3.6) .. (119.5,2.3) -- (119.5,-56.8);
  \draw[zfinger] (115.758,5.4) .. controls (115.758,4.1) and (113.5,3.6) .. (113.5,2.3) -- (113.5,-10.1);
  \draw[zfinger] (116.182,5.4) .. controls (116.182,4.1) and (114.5,3.6) .. (114.5,2.3) -- (114.5,-24.1);
  \draw[zfinger] (114.38,5.4) .. controls (114.38,4.1) and (112.5,3.6) .. (112.5,2.3) -- (112.5,-27.6);
  \draw[zfinger] (119.15,5.4) .. controls (119.15,4.1) and (120.5,3.6) .. (120.5,2.3) -- (120.5,-31.1);
  \draw[znode] (5.7,0) circle[radius=.34mm];
  \draw[zbox] (5.4,0.42) rectangle (6,1.02);
  \draw[znode] (6.7,-14) circle[radius=.34mm];
  \draw[zbox] (6.4,-13.58) rectangle (7,-12.98);
  \draw[znode] (7.7,-21) circle[radius=.34mm];
  \draw[zbox] (7.4,-20.58) rectangle (8,-19.98);
  \draw[znode] (8.7,-36.2) circle[radius=.34mm];
  \draw[zbox] (8.4,-35.78) rectangle (9,-35.18);
  \draw[znode] (9.7,-53.7) circle[radius=.34mm];
  \draw[zbox] (9.4,-53.28) rectangle (10,-52.68);
  \draw[znode] (3.7,0) circle[radius=.34mm];
  \draw[zbox] (3.4,0.42) rectangle (4,1.02);
  \draw[znode] (4.7,-24.5) circle[radius=.34mm];
  \draw[zbox] (4.4,-24.08) rectangle (5,-23.48);
  \draw[znode] (2.7,-28) circle[radius=.34mm];
  \draw[zbox] (2.4,-27.58) rectangle (3,-26.98);
  \draw[znode] (10.7,-31.5) circle[radius=.34mm];
  \draw[zbox] (10.4,-31.08) rectangle (11,-30.48);
  \draw[znode] (14.7,-3.5) circle[radius=.34mm];
  \draw[zbox] (14.4,-3.08) rectangle (15,-2.48);
  \draw[znode] (15.7,-17.5) circle[radius=.34mm];
  \draw[zbox] (15.4,-17.08) rectangle (16,-16.48);
  \draw[znode] (16.7,-21) circle[radius=.34mm];
  \draw[zbox] (16.4,-20.58) rectangle (17,-19.98);
  \draw[znode] (17.7,-39.7) circle[radius=.34mm];
  \draw[zbox] (17.4,-39.28) rectangle (18,-38.68);
  \draw[znode] (18.7,-43.2) circle[radius=.34mm];
  \draw[zbox] (18.4,-42.78) rectangle (19,-42.18);
  \draw[znode] (12.7,-3.5) circle[radius=.34mm];
  \draw[zbox] (12.4,-3.08) rectangle (13,-2.48);
  \draw[znode] (13.7,-24.5) circle[radius=.34mm];
  \draw[zbox] (13.4,-24.08) rectangle (14,-23.48);
  \draw[znode] (11.7,-28) circle[radius=.34mm];
  \draw[zbox] (11.4,-27.58) rectangle (12,-26.98);
  \draw[znode] (19.7,-31.5) circle[radius=.34mm];
  \draw[zbox] (19.4,-31.08) rectangle (20,-30.48);
  \draw[znode] (23.7,-7) circle[radius=.34mm];
  \draw[zbox] (23.4,-6.58) rectangle (24,-5.98);
  \draw[znode] (24.7,-14) circle[radius=.34mm];
  \draw[zbox] (24.4,-13.58) rectangle (25,-12.98);
  \draw[znode] (25.7,-17.5) circle[radius=.34mm];
  \draw[zbox] (25.4,-17.08) rectangle (26,-16.48);
  \draw[znode] (26.7,-50.2) circle[radius=.34mm];
  \draw[zbox] (26.4,-49.78) rectangle (27,-49.18);
  \draw[znode] (27.7,-57.2) circle[radius=.34mm];
  \draw[zbox] (27.4,-56.78) rectangle (28,-56.18);
  \draw[znode] (21.7,-7) circle[radius=.34mm];
  \draw[zbox] (21.4,-6.58) rectangle (22,-5.98);
  \draw[znode] (22.7,-24.5) circle[radius=.34mm];
  \draw[zbox] (22.4,-24.08) rectangle (23,-23.48);
  \draw[znode] (20.7,-28) circle[radius=.34mm];
  \draw[zbox] (20.4,-27.58) rectangle (21,-26.98);
  \draw[znode] (28.7,-31.5) circle[radius=.34mm];
  \draw[zbox] (28.4,-31.08) rectangle (29,-30.48);
  \draw[znode] (32.7,-10.5) circle[radius=.34mm];
  \draw[zbox] (32.4,-10.08) rectangle (33,-9.48);
  \draw[znode] (33.7,-14) circle[radius=.34mm];
  \draw[zbox] (33.4,-13.58) rectangle (34,-12.98);
  \draw[znode] (34.7,-17.5) circle[radius=.34mm];
  \draw[zbox] (34.4,-17.08) rectangle (35,-16.48);
  \draw[znode] (35.7,-50.2) circle[radius=.34mm];
  \draw[zbox] (35.4,-49.78) rectangle (36,-49.18);
  \draw[znode] (36.7,-57.2) circle[radius=.34mm];
  \draw[zbox] (36.4,-56.78) rectangle (37,-56.18);
  \draw[znode] (30.7,-10.5) circle[radius=.34mm];
  \draw[zbox] (30.4,-10.08) rectangle (31,-9.48);
  \draw[znode] (31.7,-24.5) circle[radius=.34mm];
  \draw[zbox] (31.4,-24.08) rectangle (32,-23.48);
  \draw[znode] (29.7,-28) circle[radius=.34mm];
  \draw[zbox] (29.4,-27.58) rectangle (30,-26.98);
  \draw[znode] (37.7,-31.5) circle[radius=.34mm];
  \draw[zbox] (37.4,-31.08) rectangle (38,-30.48);
  \draw[znode] (47.1,0) circle[radius=.34mm];
  \draw[zbox] (46.8,0.42) rectangle (47.4,1.02);
  \draw[znode] (48.1,-14) circle[radius=.34mm];
  \draw[zbox] (47.8,-13.58) rectangle (48.4,-12.98);
  \draw[znode] (49.1,-21) circle[radius=.34mm];
  \draw[zbox] (48.8,-20.58) rectangle (49.4,-19.98);
  \draw[znode] (50.1,-36.2) circle[radius=.34mm];
  \draw[zbox] (49.8,-35.78) rectangle (50.4,-35.18);
  \draw[znode] (51.1,-57.2) circle[radius=.34mm];
  \draw[zbox] (50.8,-56.78) rectangle (51.4,-56.18);
  \draw[znode] (45.1,0) circle[radius=.34mm];
  \draw[zbox] (44.8,0.42) rectangle (45.4,1.02);
  \draw[znode] (46.1,-24.5) circle[radius=.34mm];
  \draw[zbox] (45.8,-24.08) rectangle (46.4,-23.48);
  \draw[znode] (44.1,-28) circle[radius=.34mm];
  \draw[zbox] (43.8,-27.58) rectangle (44.4,-26.98);
  \draw[znode] (52.1,-31.5) circle[radius=.34mm];
  \draw[zbox] (51.8,-31.08) rectangle (52.4,-30.48);
  \draw[znode] (56.1,-3.5) circle[radius=.34mm];
  \draw[zbox] (55.8,-3.08) rectangle (56.4,-2.48);
  \draw[znode] (57.1,-17.5) circle[radius=.34mm];
  \draw[zbox] (56.8,-17.08) rectangle (57.4,-16.48);
  \draw[znode] (58.1,-21) circle[radius=.34mm];
  \draw[zbox] (57.8,-20.58) rectangle (58.4,-19.98);
  \draw[znode] (59.1,-39.7) circle[radius=.34mm];
  \draw[zbox] (58.8,-39.28) rectangle (59.4,-38.68);
  \draw[znode] (60.1,-46.7) circle[radius=.34mm];
  \draw[zbox] (59.8,-46.28) rectangle (60.4,-45.68);
  \draw[znode] (54.1,-3.5) circle[radius=.34mm];
  \draw[zbox] (53.8,-3.08) rectangle (54.4,-2.48);
  \draw[znode] (55.1,-24.5) circle[radius=.34mm];
  \draw[zbox] (54.8,-24.08) rectangle (55.4,-23.48);
  \draw[znode] (53.1,-28) circle[radius=.34mm];
  \draw[zbox] (52.8,-27.58) rectangle (53.4,-26.98);
  \draw[znode] (61.1,-31.5) circle[radius=.34mm];
  \draw[zbox] (60.8,-31.08) rectangle (61.4,-30.48);
  \draw[znode] (65.1,-7) circle[radius=.34mm];
  \draw[zbox] (64.8,-6.58) rectangle (65.4,-5.98);
  \draw[znode] (66.1,-14) circle[radius=.34mm];
  \draw[zbox] (65.8,-13.58) rectangle (66.4,-12.98);
  \draw[znode] (67.1,-17.5) circle[radius=.34mm];
  \draw[zbox] (66.8,-17.08) rectangle (67.4,-16.48);
  \draw[znode] (68.1,-50.2) circle[radius=.34mm];
  \draw[zbox] (67.8,-49.78) rectangle (68.4,-49.18);
  \draw[znode] (69.1,-53.7) circle[radius=.34mm];
  \draw[zbox] (68.8,-53.28) rectangle (69.4,-52.68);
  \draw[znode] (63.1,-7) circle[radius=.34mm];
  \draw[zbox] (62.8,-6.58) rectangle (63.4,-5.98);
  \draw[znode] (64.1,-24.5) circle[radius=.34mm];
  \draw[zbox] (63.8,-24.08) rectangle (64.4,-23.48);
  \draw[znode] (62.1,-28) circle[radius=.34mm];
  \draw[zbox] (61.8,-27.58) rectangle (62.4,-26.98);
  \draw[znode] (70.1,-31.5) circle[radius=.34mm];
  \draw[zbox] (69.8,-31.08) rectangle (70.4,-30.48);
  \draw[znode] (74.1,-10.5) circle[radius=.34mm];
  \draw[zbox] (73.8,-10.08) rectangle (74.4,-9.48);
  \draw[znode] (75.1,-14) circle[radius=.34mm];
  \draw[zbox] (74.8,-13.58) rectangle (75.4,-12.98);
  \draw[znode] (76.1,-17.5) circle[radius=.34mm];
  \draw[zbox] (75.8,-17.08) rectangle (76.4,-16.48);
  \draw[znode] (77.1,-50.2) circle[radius=.34mm];
  \draw[zbox] (76.8,-49.78) rectangle (77.4,-49.18);
  \draw[znode] (78.1,-53.7) circle[radius=.34mm];
  \draw[zbox] (77.8,-53.28) rectangle (78.4,-52.68);
  \draw[znode] (72.1,-10.5) circle[radius=.34mm];
  \draw[zbox] (71.8,-10.08) rectangle (72.4,-9.48);
  \draw[znode] (73.1,-24.5) circle[radius=.34mm];
  \draw[zbox] (72.8,-24.08) rectangle (73.4,-23.48);
  \draw[znode] (71.1,-28) circle[radius=.34mm];
  \draw[zbox] (70.8,-27.58) rectangle (71.4,-26.98);
  \draw[znode] (79.1,-31.5) circle[radius=.34mm];
  \draw[zbox] (78.8,-31.08) rectangle (79.4,-30.48);
  \draw[znode] (88.5,0) circle[radius=.34mm];
  \draw[zbox] (88.2,0.42) rectangle (88.8,1.02);
  \draw[znode] (89.5,-14) circle[radius=.34mm];
  \draw[zbox] (89.2,-13.58) rectangle (89.8,-12.98);
  \draw[znode] (90.5,-21) circle[radius=.34mm];
  \draw[zbox] (90.2,-20.58) rectangle (90.8,-19.98);
  \draw[znode] (91.5,-36.2) circle[radius=.34mm];
  \draw[zbox] (91.2,-35.78) rectangle (91.8,-35.18);
  \draw[znode] (92.5,-50.2) circle[radius=.34mm];
  \draw[zbox] (92.2,-49.78) rectangle (92.8,-49.18);
  \draw[znode] (86.5,0) circle[radius=.34mm];
  \draw[zbox] (86.2,0.42) rectangle (86.8,1.02);
  \draw[znode] (87.5,-24.5) circle[radius=.34mm];
  \draw[zbox] (87.2,-24.08) rectangle (87.8,-23.48);
  \draw[znode] (85.5,-28) circle[radius=.34mm];
  \draw[zbox] (85.2,-27.58) rectangle (85.8,-26.98);
  \draw[znode] (93.5,-31.5) circle[radius=.34mm];
  \draw[zbox] (93.2,-31.08) rectangle (93.8,-30.48);
  \draw[znode] (97.5,-3.5) circle[radius=.34mm];
  \draw[zbox] (97.2,-3.08) rectangle (97.8,-2.48);
  \draw[znode] (98.5,-17.5) circle[radius=.34mm];
  \draw[zbox] (98.2,-17.08) rectangle (98.8,-16.48);
  \draw[znode] (99.5,-21) circle[radius=.34mm];
  \draw[zbox] (99.2,-20.58) rectangle (99.8,-19.98);
  \draw[znode] (100.5,-43.2) circle[radius=.34mm];
  \draw[zbox] (100.2,-42.78) rectangle (100.8,-42.18);
  \draw[znode] (101.5,-46.7) circle[radius=.34mm];
  \draw[zbox] (101.2,-46.28) rectangle (101.8,-45.68);
  \draw[znode] (95.5,-3.5) circle[radius=.34mm];
  \draw[zbox] (95.2,-3.08) rectangle (95.8,-2.48);
  \draw[znode] (96.5,-24.5) circle[radius=.34mm];
  \draw[zbox] (96.2,-24.08) rectangle (96.8,-23.48);
  \draw[znode] (94.5,-28) circle[radius=.34mm];
  \draw[zbox] (94.2,-27.58) rectangle (94.8,-26.98);
  \draw[znode] (102.5,-31.5) circle[radius=.34mm];
  \draw[zbox] (102.2,-31.08) rectangle (102.8,-30.48);
  \draw[znode] (106.5,-7) circle[radius=.34mm];
  \draw[zbox] (106.2,-6.58) rectangle (106.8,-5.98);
  \draw[znode] (107.5,-14) circle[radius=.34mm];
  \draw[zbox] (107.2,-13.58) rectangle (107.8,-12.98);
  \draw[znode] (108.5,-17.5) circle[radius=.34mm];
  \draw[zbox] (108.2,-17.08) rectangle (108.8,-16.48);
  \draw[znode] (109.5,-53.7) circle[radius=.34mm];
  \draw[zbox] (109.2,-53.28) rectangle (109.8,-52.68);
  \draw[znode] (110.5,-57.2) circle[radius=.34mm];
  \draw[zbox] (110.2,-56.78) rectangle (110.8,-56.18);
  \draw[znode] (104.5,-7) circle[radius=.34mm];
  \draw[zbox] (104.2,-6.58) rectangle (104.8,-5.98);
  \draw[znode] (105.5,-24.5) circle[radius=.34mm];
  \draw[zbox] (105.2,-24.08) rectangle (105.8,-23.48);
  \draw[znode] (103.5,-28) circle[radius=.34mm];
  \draw[zbox] (103.2,-27.58) rectangle (103.8,-26.98);
  \draw[znode] (111.5,-31.5) circle[radius=.34mm];
  \draw[zbox] (111.2,-31.08) rectangle (111.8,-30.48);
  \draw[znode] (115.5,-10.5) circle[radius=.34mm];
  \draw[zbox] (115.2,-10.08) rectangle (115.8,-9.48);
  \draw[znode] (116.5,-14) circle[radius=.34mm];
  \draw[zbox] (116.2,-13.58) rectangle (116.8,-12.98);
  \draw[znode] (117.5,-17.5) circle[radius=.34mm];
  \draw[zbox] (117.2,-17.08) rectangle (117.8,-16.48);
  \draw[znode] (118.5,-53.7) circle[radius=.34mm];
  \draw[zbox] (118.2,-53.28) rectangle (118.8,-52.68);
  \draw[znode] (119.5,-57.2) circle[radius=.34mm];
  \draw[zbox] (119.2,-56.78) rectangle (119.8,-56.18);
  \draw[znode] (113.5,-10.5) circle[radius=.34mm];
  \draw[zbox] (113.2,-10.08) rectangle (113.8,-9.48);
  \draw[znode] (114.5,-24.5) circle[radius=.34mm];
  \draw[zbox] (114.2,-24.08) rectangle (114.8,-23.48);
  \draw[znode] (112.5,-28) circle[radius=.34mm];
  \draw[zbox] (112.2,-27.58) rectangle (112.8,-26.98);
  \draw[znode] (120.5,-31.5) circle[radius=.34mm];
  \draw[zbox] (120.2,-31.08) rectangle (120.8,-30.48);
  \begin{scope}[shift={(3.52mm,7.74mm)},x={(0mm,-0.78mm)},y={(0.53mm,0mm)},line width=.3pt,very thick/.style={line width=.3pt}]
    \ZtwoTorus
  \end{scope}
  \node[font=\scriptsize,anchor=south] at (6.7,11.16) {$T^{(1,1)}$};
  \begin{scope}[shift={(12.52mm,7.74mm)},x={(0mm,-0.78mm)},y={(0.53mm,0mm)},line width=.3pt,very thick/.style={line width=.3pt}]
    \ZtwoTorus
  \end{scope}
  \node[font=\scriptsize,anchor=south] at (15.7,11.16) {$T^{(1,2)}$};
  \begin{scope}[shift={(21.52mm,7.74mm)},x={(0mm,-0.78mm)},y={(0.53mm,0mm)},line width=.3pt,very thick/.style={line width=.3pt}]
    \ZtwoTorus
  \end{scope}
  \node[font=\scriptsize,anchor=south] at (24.7,11.16) {$T^{(1,3)}$};
  \begin{scope}[shift={(30.52mm,7.74mm)},x={(0mm,-0.78mm)},y={(0.53mm,0mm)},line width=.3pt,very thick/.style={line width=.3pt}]
    \ZtwoTorus
  \end{scope}
  \node[font=\scriptsize,anchor=south] at (33.7,11.16) {$T^{(1,4)}$};
  \begin{scope}[shift={(44.92mm,7.74mm)},x={(0mm,-0.78mm)},y={(0.53mm,0mm)},line width=.3pt,very thick/.style={line width=.3pt}]
    \ZtwoTorus
  \end{scope}
  \node[font=\scriptsize,anchor=south] at (48.1,11.16) {$T^{(2,1)}$};
  \begin{scope}[shift={(53.92mm,7.74mm)},x={(0mm,-0.78mm)},y={(0.53mm,0mm)},line width=.3pt,very thick/.style={line width=.3pt}]
    \ZtwoTorus
  \end{scope}
  \node[font=\scriptsize,anchor=south] at (57.1,11.16) {$T^{(2,2)}$};
  \begin{scope}[shift={(62.92mm,7.74mm)},x={(0mm,-0.78mm)},y={(0.53mm,0mm)},line width=.3pt,very thick/.style={line width=.3pt}]
    \ZtwoTorus
  \end{scope}
  \node[font=\scriptsize,anchor=south] at (66.1,11.16) {$T^{(2,3)}$};
  \begin{scope}[shift={(71.92mm,7.74mm)},x={(0mm,-0.78mm)},y={(0.53mm,0mm)},line width=.3pt,very thick/.style={line width=.3pt}]
    \ZtwoTorus
  \end{scope}
  \node[font=\scriptsize,anchor=south] at (75.1,11.16) {$T^{(2,4)}$};
  \begin{scope}[shift={(86.32mm,7.74mm)},x={(0mm,-0.78mm)},y={(0.53mm,0mm)},line width=.3pt,very thick/.style={line width=.3pt}]
    \ZtwoTorus
  \end{scope}
  \node[font=\scriptsize,anchor=south] at (89.5,11.16) {$T^{(3,1)}$};
  \begin{scope}[shift={(95.32mm,7.74mm)},x={(0mm,-0.78mm)},y={(0.53mm,0mm)},line width=.3pt,very thick/.style={line width=.3pt}]
    \ZtwoTorus
  \end{scope}
  \node[font=\scriptsize,anchor=south] at (98.5,11.16) {$T^{(3,2)}$};
  \begin{scope}[shift={(104.32mm,7.74mm)},x={(0mm,-0.78mm)},y={(0.53mm,0mm)},line width=.3pt,very thick/.style={line width=.3pt}]
    \ZtwoTorus
  \end{scope}
  \node[font=\scriptsize,anchor=south] at (107.5,11.16) {$T^{(3,3)}$};
  \begin{scope}[shift={(113.32mm,7.74mm)},x={(0mm,-0.78mm)},y={(0.53mm,0mm)},line width=.3pt,very thick/.style={line width=.3pt}]
    \ZtwoTorus
  \end{scope}
  \node[font=\scriptsize,anchor=south] at (116.5,11.16) {$T^{(3,4)}$};
  \fill (0.45,0) circle[radius=.3mm];
  \node[font=\scriptsize,anchor=south,inner sep=.5mm] at (0.6,0.3) {$w$};
  \node[font=\tiny,anchor=east,inner sep=0] at (-0.9,0) {$X_0^{(1)}X_1^{(1)}$};
  \node[font=\tiny,anchor=east,inner sep=0] at (-0.9,-3.5) {$X_0^{(2)}X_1^{(2)}$};
  \node[font=\tiny,anchor=east,inner sep=0] at (-0.9,-7) {$X_0^{(3)}X_1^{(3)}$};
  \node[font=\tiny,anchor=east,inner sep=0] at (-0.9,-10.5) {$X_0^{(4)}X_1^{(4)}$};
  \node[font=\tiny,anchor=east,inner sep=0] at (-0.9,-14) {$X_0^{(1)}X_0^{(3)}X_0^{(4)}$};
  \node[font=\tiny,anchor=east,inner sep=0] at (-0.9,-17.5) {$X_0^{(2)}X_0^{(3)}X_0^{(4)}$};
  \node[font=\tiny,anchor=east,inner sep=0] at (-0.9,-21) {$X_0^{(1)}X_0^{(2)}$};
  \node[font=\tiny,anchor=east,inner sep=0] at (-0.9,-24.5) {$\textstyle\prod_cX_1^{(c)}$};
  \node[font=\tiny,anchor=east,inner sep=0] at (-0.9,-28) {$\textstyle\prod_cX_2^{(c)}$};
  \node[font=\tiny,anchor=east,inner sep=0] at (-0.9,-31.5) {$\textstyle\prod_cX_3^{(c)}$};
  \node[font=\scriptsize,anchor=east,inner sep=0] at (-0.9,-36.2) {$(0,0,0)$};
  \node[font=\tiny,anchor=west,inner sep=0] at (122.2,-36.2) {$e_{\{\}}=0$};
  \node[font=\scriptsize,anchor=east,inner sep=0] at (-0.9,-39.7) {$(1,1,\cdot)$};
  \node[font=\tiny,anchor=west,inner sep=0] at (122.2,-39.7) {$e_U=0$, $U\supseteq\{1,2\}$};
  \node[font=\scriptsize,anchor=east,inner sep=0] at (-0.9,-43.2) {$(1,\cdot,1)$};
  \node[font=\tiny,anchor=west,inner sep=0] at (122.2,-43.2) {$e_U=0$, $U\supseteq\{1,3\}$};
  \node[font=\scriptsize,anchor=east,inner sep=0] at (-0.9,-46.7) {$(\cdot,1,1)$};
  \node[font=\tiny,anchor=west,inner sep=0] at (122.2,-46.7) {$e_U=0$, $U\supseteq\{2,3\}$};
  \node[font=\scriptsize,anchor=east,inner sep=0] at (-0.9,-50.2) {$(+,+,0)$};
  \node[font=\tiny,anchor=west,inner sep=0] at (122.2,-50.2) {$x_1+x_2=0$};
  \node[font=\scriptsize,anchor=east,inner sep=0] at (-0.9,-53.7) {$(0,+,+)$};
  \node[font=\tiny,anchor=west,inner sep=0] at (122.2,-53.7) {$x_2+x_3=0$};
  \node[font=\scriptsize,anchor=east,inner sep=0] at (-0.9,-57.2) {$(+,0,+)$};
  \node[font=\tiny,anchor=west,inner sep=0] at (122.2,-57.2) {$x_1+x_3=0$};
  \draw[zband] (-9,-61.6) -- (-4,-61.6);
  \node[font=\scriptsize,anchor=west,inner sep=0] at (-3,-61.6) {auxiliary link};
  \draw[zband] (18,-61.6) -- (21,-61.6);
  \draw[znode] (19.5,-61.6) circle[radius=.34mm];
  \node[font=\scriptsize,anchor=west,inner sep=0] at (22,-61.6) {copy of $\auxiliarytangle$};
  \draw[zbox] (42,-61.9) rectangle (42.6,-61.3);
  \node[font=\scriptsize,anchor=west,inner sep=0] at (43.6,-61.6) {twist region $\sigma^\lambda$};
  \draw[zcbox] (70,-61.96) rectangle (70.72,-61.24);
  \node[font=\scriptsize,anchor=west,inner sep=0] at (71.7,-61.6) {twist region $\sigma^\lambda$ of the outer chain};
  \draw[zchain] (121,-61.6) -- (125,-61.6);
  \node[font=\scriptsize,anchor=west,inner sep=0] at (126,-61.6) {finger};
\end{tikzpicture}
\caption{The diagram $\assemblydiagram$ of Construction~\ref{con:assembly} for $G=\Z/2$, drawn schematically. The presentation $x_1+x_2=x_2+x_3=x_1+x_3=0$ of Section~\ref{sec:arithmetic} gives $n=3$ sites and the seven words on the left (Lemma~\ref{lem:rows}), each with the relation that it imposes on the right. At the top are the twelve copies of $T(4,4)$, and the auxiliary links are laid on their sides. Without the fingers and the twist regions this is the split base $\assemblybase$. In each site the ten short bands belong to the  monomials of Definition~\ref{def:monomials}, listed on the left without the site index, and the seven long bands belong to the word monomials. In each copy of $T(4,4)$ the nine fingers come from the components $2,1,1,0,0,0,0,0,3$, from left to right. Each finger passes over the bands that it crosses, and each passage stands for eight crossings. Here $\mu=37$, $K=108$ and $\twistbox=144$. For this routing $\rho=120$ and $\lambda=326$, and the diagram has $49$ components and $51{,}253$ crossings.}
\label{fig:ztwo}
\end{figure}
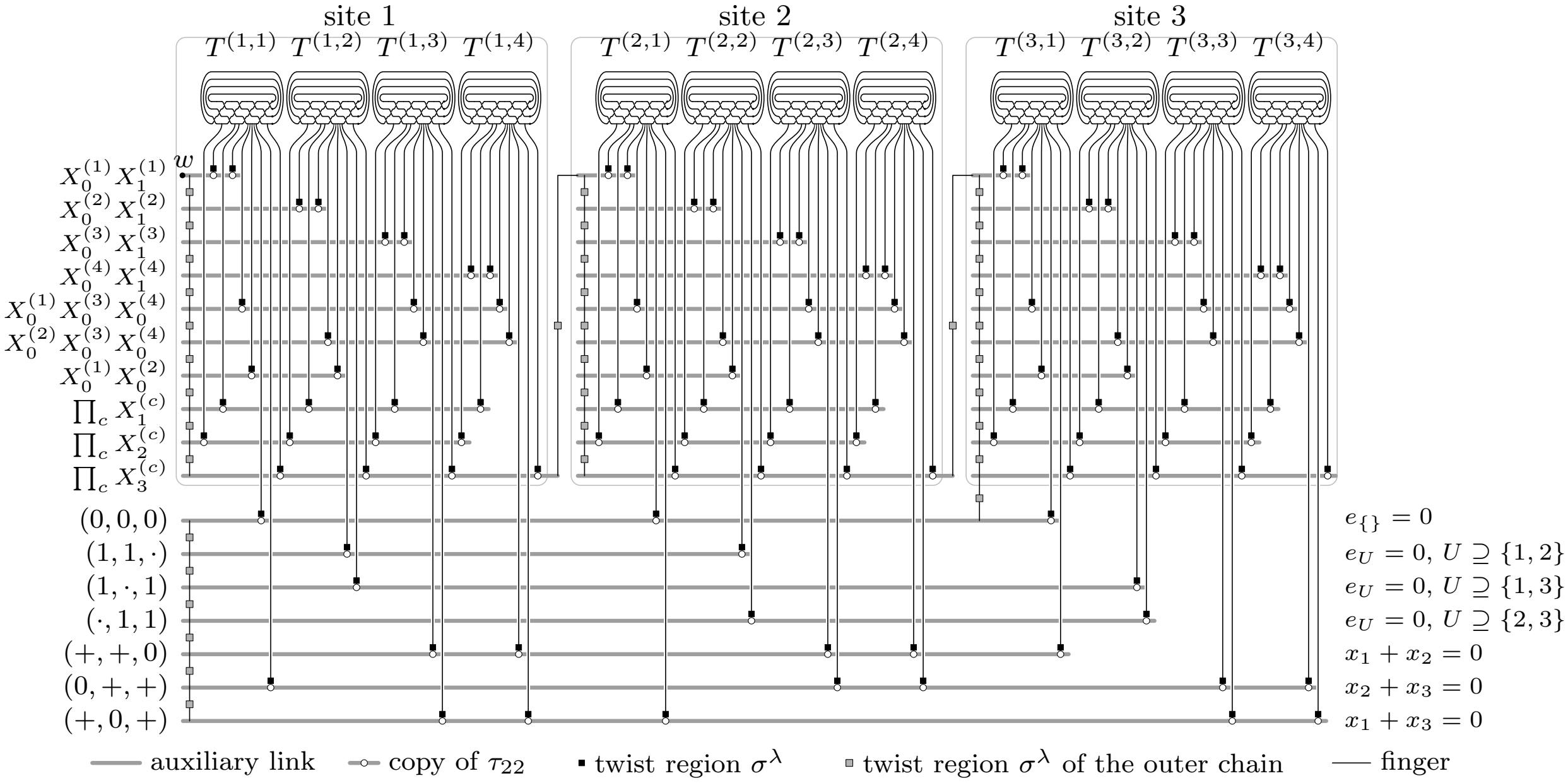

\begin{figure}[htbp]
\centering
{\begin{tikzpicture}[scale=.27,line width=.83pt,line cap=round,
  upmark/.pic={\fill (-.061,-.081)--(0,.088)--(.061,-.081)--cycle;}]
\def\occCross#1#2{\draw (#1+1,#2) .. controls +(0,.43) and +(0,-.43) .. (#1,#2+1);
  \fill[white] (#1+.5,#2+.5) circle[radius=.182];
  \draw (#1,#2) .. controls +(0,.43) and +(0,-.43) .. (#1+1,#2+1);}
\foreach \h in {4,-4}{
  \foreach \j in {0,2,4}{
    \occCross{0}{\h+2-\j}
    \draw (2,\h+2-\j)--(2,\h+3-\j);
    \occCross{1}{\h+1-\j}
    \draw (0,\h+1-\j)--(0,\h+2-\j);
  }
  \foreach \e in {1,-1}{
    \draw (2,\h+3*\e) .. controls +(0,1.05*\e) and +(0,1.05*\e)
      .. (3.3,\h+3*\e) -- (3.3,\h+1.45*\e)
      .. controls +(0,-.57*\e) and +(-.62,0) .. (4.3,\h+.50*\e);
  }
  \begin{scope}[shift={(4.3,\h+.5)},rotate=-90,draw={rgb,255:red,19;green,77;blue,101}]
    \foreach \j in {0,...,9}{\occCross{0}{\j}}
  \end{scope}
}
\occCross{0}{-8}
\foreach \a in {0,1}{
  \draw (\a,1)--(\a,-1);
  \draw (\a,7) .. controls +(0,.99+1.19*\a) and +(0,.99+1.19*\a)
     .. (-1-\a,7) -- (-1-\a,-8)
     .. controls +(0,-.99-1.19*\a) and +(0,-.99-1.19*\a) .. (\a,-8);
  \pic at (-1-\a,-.55) {upmark};
}
\begin{scope}[shift={(18,0)}]
  \foreach \j in {0,3,6,9}{
    \occCross{0}{5-\j}
    \occCross{1}{4-\j}
    \occCross{2}{3-\j}
    \draw (0,5-\j)--(0,3-\j);
    \draw (1,4-\j)--(1,3-\j);
    \draw (2,6-\j)--(2,5-\j);
    \draw (3,6-\j)--(3,4-\j);
  }
\end{scope}
\foreach \a in {0,1}{
  \draw (21-\a,6) .. controls +(0,1+1.16*\a) and +(0,1+1.16*\a)
    .. (22+\a,6) -- (22+\a,-6)
    .. controls +(0,-1-1.16*\a) and +(0,-1-1.16*\a) .. (21-\a,-6);
  \pic at (22+\a,-.55) {upmark};
}
\draw (18,6) .. controls +(0,1) and +(0,1) .. (17,6)
  -- (17,5.4) .. controls +(0,-.55) and +(.55,0) .. (16.1,4.5)--(14.3,4.5);
\draw (18,-6) .. controls +(0,-1) and +(0,-1) .. (17,-6)
  -- (17,2.6) .. controls +(0,.55) and +(.55,0) .. (16.1,3.5)--(14.3,3.5);
\draw (19,-6) .. controls +(0,-2.16) and +(0,-2.16) .. (16,-6)
  -- (16,-4.35) .. controls +(0,.53) and +(.53,0) .. (15.15,-3.5)--(14.3,-3.5);
\draw (19,6) .. controls +(0,3.32) and +(0,3.32) .. (24,6)
  -- (24,-6) .. controls +(0,-1.75) and +(1.75,0) .. (21.4,-8.55)
  -- (17.3,-8.55) .. controls +(-1.6,0) and +(0,-1.6) .. (15,-6.25)
  -- (15,-5.15) .. controls +(0,.40) and +(.4,0) .. (14.3,-4.5);
\pic at (17,-.55) {upmark};
\pic at (24,-.55) {upmark};
\pic[rotate=180] at (3.3,6) {upmark};
\pic at (3.3,-2) {upmark};
\fill (-2,3) circle[radius=.2];
\node[left,font=\scriptsize] at (-2.1,3) {$w$};
\node[right,font=\scriptsize] at (3.4,6.9) {$z_1$};
\node[right,font=\scriptsize] at (3.4,-1.1) {$z_2$};
\node[left,font=\scriptsize] at (16.95,.9) {$0$};
\node[right,font=\scriptsize] at (24.05,.9) {$1$};
\node[font=\small] at (.65,-10.9) {$\Pk[2]$};
\node[font=\small] at (19.9,-10.9) {$T(4,4)$};
\end{tikzpicture}}
\caption{{A complete diagram with $45$ crossings. The auxiliary link $\Pk[2]$ is attached to one copy of $T(4,4)$ by two twist boxes, each filled with $\sigma^{10}$ and drawn horizontally. They join the internal components of $\Pk[2]$ carrying $z_1$ and $z_2$ to the torus components $0$ and $1$, respectively. The basepoint $w$ lies on the outer component. Capping both boxes gives $T(4,4)\sqcup\Pk[2]$ with $25$ crossings. Arrows give an orientation.}}
\label{fig:one-torus}
\end{figure}
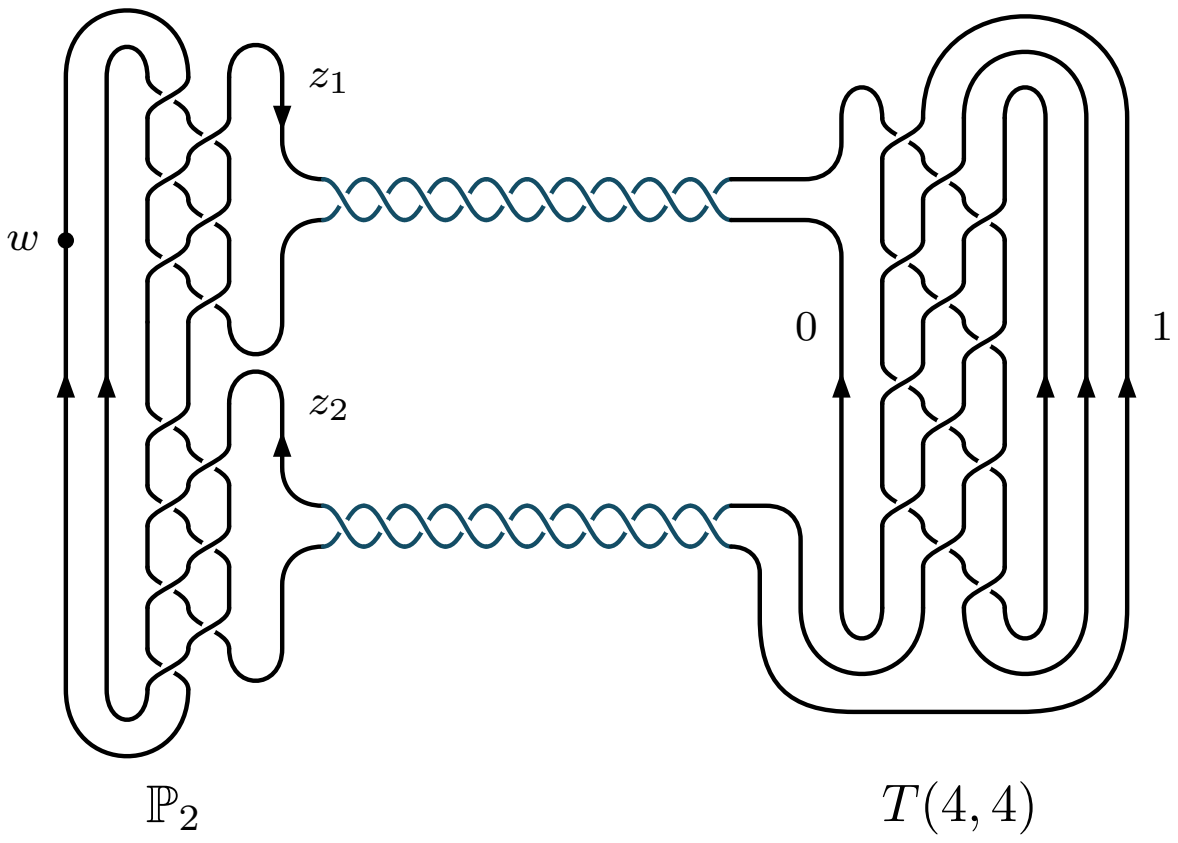

\begin{lemma}\label{prop:assembly-counts}\label{lem:routing}
The diagram in Construction~\ref{con:assembly} has $16n+1$ components. The fingers can be routed so that it has $O((n+k+r)^2)$ crossings.  There is an algorithm that computes such a diagram from $\wordset$, together with the numbers $c_0$, $\rho$ and $\lambda$, in time polynomial in $n+k+r$. 
\end{lemma}

\begin{proof}
The split base $\assemblybase$ has $16n+K+\mu$ components. The $K$ internal attachments join distinct auxiliary internal components to torus components, and the $\mu-1$ outer attachments join the auxiliary outer components into a single component. Hence $\assemblydiagram$ has $16n+K+\mu-(K+\mu-1)=16n+1$ components. The split diagram $\assemblybase$ and the $\twistbox$ pairs of attachment arcs are written down from $\wordset$. 

Place the pieces of the split base in rectangles below a horizontal line, with disjoint projections to the horizontal axis. Choose the attachment arcs with distinct horizontal coordinates, avoiding the retained marks. A small planar isotopy in each rectangle allows us to start a vertical segment at each attachment arc, missing the crossings and vertices of the drawing. For each pair, run the two segments up to a common height above the line and join their tops horizontally. Use a different height for every pair. Place the twist box on this horizontal segment away from the vertical segments, rotating the box so the two ends of each finger will be capped together by $E$.

Thicken the two paths leading to the box into narrow bands. Both strands of a band pass over the base diagram, and the bands of a later box pass over those of an earlier box. A crossing of a band with a base strand contributes two crossings, and a crossing of two bands contributes four. Starting at the tip of a capped finger, we can pull the cap back past each strand in turn by a Reidemeister~II move. The two sides of the band pass on the same side of that strand. This retracts the finger relative to the other fingers and retained arcs, whatever the fillings of the other boxes. Figure~\ref{fig:ztwo} illustrates the construction for $G=\Z/2$.

Put $S=n+k+r$. The split base consists of $4n$ copies of $T(4,4)$ and the links $\Pk[|F_a|]$, which have $6|F_a|+1$ crossings. Drawing each repeated tangle with a fixed number of straight segments gives $O(n+K+\mu)=O(S)$ segments in all. Each vertical segment meets only its own base rectangle. The paths for two distinct boxes intersect at most twice, since only the lower horizontal segment can meet the vertical sides of the other path. Thus $\rho_e=O(S)$ for every box $e$ and $c_0-c(\assemblybase)=O(S^2)$. Step~4 of Construction~\ref{con:assembly} gives $\lambda=O(S)$. Since $\twistbox=O(S)$, the diagram has $c_0+\twistbox\lambda=O(S^2)$ crossings.

We can use rational coordinates of polynomial bit length. For example, start with the fixed polygonal pieces on a grid, subdivide their edges to separate the attachment points, and avoid the finitely many forbidden horizontal coordinates when drawing the vertical segments. Choose the bands narrower than the separation of consecutive intersections and use disjoint neighborhoods of the bends. The algorithm lists the resulting crossings, counts $c_0$ and $\rho=\max_e\rho_e$, and evaluates $\lambda$.
\end{proof}

\section{Twist regions and quotients of top rows}\label{sec:twists}

Construction~\ref{con:fingers} joins pairs of marked points $p_e,p'_e$ of a diagram $L$ by a sequence of long twists of even length. This section computes the effect on the top row of homology. Suppose the homology of $L$ vanishes above degree $H$, with top row $M$. After the twists, homology vanishes above a new degree $i$. The new top row is $M$ modulo one relation $X_{p_e}=\pm X_{p'_e}$ for each twist, as in a connected sum, where the two marked circles are identified in every resolution (Remark~\ref{rem:connected-sum}). The twists must be long enough that the terms in which some twist region is resolved by $I$ stay below the top degree. The main challenge is to bound the length (of the twists) needed.

Related bounds for the top homological degree occur in Sto\v{s}i\'c's work on torus links over $\Z$ \cite{Stosic2009} and Tagami's work on twisting two strands over $\Q$ \cite{Tagami2015}.  In Section~\ref{sec:realization} we apply the theorem to the split base $\assemblybase$ of Construction~\ref{con:assembly}. Its pieces are copies of $T(4,4)$ and auxiliary links $\Pk[\ell]$, and Section~\ref{sec:monomials} computes their top rows.

\begin{theorem}[Twist quotient]\label{thm:twist}
Let $L$ be an oriented link diagram with $\Kh^{a,*}(L;\Z)=0$
for $a>H$, and put $M=\Kh^{H,*}(L;\Z)$. Apply
Construction~\ref{con:fingers} to pairs $(p_e,p'_e)$,
$1\le e\le\twistbox$, of points on $L$, with $D_0$, $\Lambda$ and
$\rho$ as defined there. Let
\[
 t=\frac{c(D_0)-c(L)}2
\]
be the number of Reidemeister~II pairs removed when the capped
fingers retract. Let $D=D(\lambda_1,\dots,\lambda_{\twistbox})$,
where each $\lambda_e$ is even and
\begin{equation}\label{eq:length}
 \lambda_e\ge
 \frac{\rho}{2}+\max\{0,c(L)-H\}+2.
\end{equation}
Put
\begin{equation}\label{eq:twist-degrees}
 i=H+t+\Lambda,\qquad s=t+2\Lambda-\twistbox.
\end{equation}
Then $\Kh^{a,*}(D;\Z)=0$ for $a>i$, and there are signs
$\varepsilon_e\in\{1,-1\}$ such that
\begin{equation}\label{eq:twist-quotient}
 \Kh^{i,*}(D;\Z)\cong
 \left(
 M\Big/\sum_{e=1}^{\twistbox}
       (X_{p_e}-\varepsilon_e X_{p'_e})M
 \right)\{s\}.
\end{equation}
The isomorphism respects the basepoint action at every retained
exterior mark, up to sign.
\end{theorem}

\begin{remark}\label{rem:connected-sum}
The relation in \eqref{eq:twist-quotient} has a familiar form for connected sums. The connected-sum formula of \cite[Section~3]{Kh03}, obtained by identifying the two marked circles in every resolution, gives in bracket convention
\[
 C(D_1\mathbin{\#}D_2)\cong
 \bigl(C(D_1)\otimes_{A}C(D_2)\bigr)\{-1\}.
\]
If $M_t=\Kh^{h_t,*}(D_t;\Z)$ and the homology of $D_t$ vanishes in homological degrees above $h_t$, then
\begin{equation}\label{eq:connected-top}
 \Kh^{h_1+h_2,*}(D_1\mathbin{\#}D_2;\Z)
 \cong(M_1\otimes_{A}M_2)\{-1\},
\end{equation}
with no homology above $h_1+h_2$. Indeed, the marked complexes are free over $A$ in each degree. Starting at the highest degree, split off contractible pairs {above degree $h_t$ in each complex}. The top cohomology of the remaining tensor product is then given by right exactness. 
The tensor product over $A$ is the quotient of $M_1\otimes_{\Z}M_2$ by $X_p\otimes1-1\otimes X_{p'}$, explaining the relation in \eqref{eq:twist-quotient}.
\end{remark}

We first recall the two-strand calculation~\cite[Proposition~3.7 at $h=0$]{Schuetz2025}, keeping track of the sign at the two tips of a capped box.

\begin{lemma}\label{lem:twistcomplex}
Recall the notation of Definition~\ref{def:alpha beta gamma delta}. Let $\sigma^\lambda$ denote the two-strand braid with $\lambda\ge1$ crossings of the type whose $0$-smoothing is $I$. The unnormalized complex $\llbracket\sigma^\lambda\rrbracket$ is homotopy equivalent over $\Z$, relative to the boundary, to
\begin{equation}\label{eq:twistcomplex}
 I\xrightarrow{\ s\ }E\{1\}\xrightarrow{\ d_1\ }E\{3\}\xrightarrow{\ d_2\ }\cdots
 \xrightarrow{\ d_{\lambda-1}\ }E\{2\lambda-1\},
 \qquad d_r=\alpha+(-1)^r\beta,
\end{equation}
in homological degrees $0,1,\dots,\lambda$. In particular, for even $\lambda$ the last map is $\alpha-\beta$.
\end{lemma}

\begin{proof}
For one crossing this is the definition. Stack one more crossing below the complex for $\lambda$ crossings. Above the new crossing, each term $E\{2r-1\}$ with $r\ge1$ now gives a two-term complex. In the $1$-smoothing there is an extra circle between the two copies of $E$. Delooping \cite[Lemma~4.1]{BNfast} this circle in the basis $(1,x)$ gives, up to the sign of the differential,
\[
 E\{2r-1\}\xrightarrow{\binom{\beta}{1}}
 E\{2r+1\}\oplus E\{2r-1\}.
\]
Indeed the saddle splits the lower arc, and neck-cutting gives the two indicated components. Cancel the identity entry by Gaussian elimination \cite[Lemma~4.2]{BNfast}. The projection to the remaining term is $(1,-\beta)$. We can do this for every $r\ge1$ since the differentials between these pairs carry the image of one column into the image of the next.

The two terms coming from $I$ are $I\xrightarrow{s} E\{1\}$, where $E\{1\}$ sits in homological degree~$1$ and survives the cancellation. The horizontal saddle from this $E\{1\}$ into the delooped summand $E\{3\}\oplus E\{1\}$ splits the upper arc, so by neck-cutting it is given by $\binom{\alpha}{1}$ and composing it with the projection $(1,-\beta)$ yields $d_1 = \alpha-\beta$.

For each subsequent differential $d_r$ ($r\ge 1$), we restrict to the surviving summand (corresponding to the case when the extra circle is labeled~$1$). The upper dot
acts by $\alpha$ on the surviving summand. The old lower
dot acts on the extra circle, carrying its label $1$
to $x$. Under the projection $(1,-\beta)$ (from the paragraph before the previous one) this gives
$-\beta$. Thus replacing $\beta$ by $-\beta$ in $d_r$
gives $d_{r+1}$, completing the induction.
\end{proof}

Only two features of \eqref{eq:twistcomplex} are used below: all objects except the first one are $E$, and the last differential is $\alpha\pm\beta$.

\begin{proof}[Proof of Theorem~\ref{thm:twist}]
We first show that the quotient by the subcomplex where each term uses an $E$ resolution has no cohomology in degrees $i-1$ and above. The aforementioned subcomplex therefore computes the top row, where the last differential imposes the desired basepoint relations.

Replace each twist complex by the homotopy equivalent complex
of Lemma~\ref{lem:twistcomplex}, and call the resulting complex
$\mathcal C'$. Let $\mathcal C'_E$ be the subcomplex consisting
of terms that use $E$ in every box, and put
$Q=\mathcal C'/\mathcal C'_E$.
Retracting the capped fingers of $D_0$ removes $t$
Reidemeister~II pairs. Each pair shifts both bracket gradings
by one, so the homology of $D_0$ vanishes above $h=H+t$.

Filter $Q$ by the number of boxes that use $I$. In the associated
graded, fix a nonempty set $J$ of boxes using $I$ and retract the
capped fingers at the other boxes.
If $R_J$ routing crossings
remain, then
\[
 R_J\le |J|\rho.
\]
The retracted exterior diagram has at most $c(L)+R_J$ crossings,
so its bracket complex vanishes in higher homological degrees.
Restoring the removed Reidemeister~II pairs shifts this bound
by $t-R_J/2$. The twist terms contribute at most
$\Lambda-\sum_{e\in J}\lambda_e$ further degrees.

Put $\delta=\max\{0,c(L)-H\}$. Taking exterior cohomology first,
the part indexed by $J$ therefore contributes only in total
degrees at most
\[
 \begin{aligned}
 c(L)+R_J+t-\frac{R_J}{2}
       +\Lambda-\sum_{e\in J}\lambda_e
 &\le i+\delta+\frac{|J|\rho}{2}
             -\sum_{e\in J}\lambda_e\\
 &\le i+\delta-|J|(\delta+2)\\
 &\le i-2.
 \end{aligned}
\]
Here we used \eqref{eq:length} and $|J|\ge1$.
Since the filtration is finite, $H^a(Q)=0$ for $a\ge i-1$.
The long exact sequence of
\[
 0\longrightarrow\mathcal C'_E
 \longrightarrow\mathcal C'
 \longrightarrow Q\longrightarrow0
\]
then identifies $H^a(\mathcal C'_E)$ with $H^a(\mathcal C')$
for $a\ge i$.

We now compute the top row of $\mathcal C'_E$ using Lemma~\ref{lem:topcokernel}. 
A cochain group $(\mathcal C_E')^c$ of $\mathcal C'_E$ is specified by choosing a resolution $\gamma$ of the crossings outside the twist boxes, and a list of integers $(r_1, \ldots, r_{\twistbox})$ such that $1\leq r_e \leq \lambda_e$ for all $1 \leq e \leq \twistbox$, which specify for each twist box, one of the terms $E\{2r_e-1\}$ from Lemma~\ref{lem:twistcomplex}. 

Assign to $(\mathcal C_E')^c$ two gradings corresponding to resolutions inside twist boxes and those outside twist boxes respectively as
\[
r=\sum_{e=1}^{\twistbox} r_e, \qquad u=|\gamma|.
\]
Thus we have a splitting of $ \mathcal C_E'$ given by
\[
(\mathcal C'_E)^{r,u} =\bigoplus_{\substack{1\le r_e\le\lambda_e\\ r_1+\cdots+r_{\twistbox}=r}} \bigl(\llbracket D_0\rrbracket^u\bigr)\{2r-\twistbox\}.
\]

The differential separates into two depending on whether we are resolving a crossing inside a twist box or outside twist boxes respectively as
\begin{align*}
d_{\mathrm{tw}} & \colon(r,u)\longrightarrow(r+1,u), \\
    d_{\mathrm{ext}} & \colon(r,u)\longrightarrow(r,u+1).
\end{align*}

Each column has exterior cohomology only in
degrees $u\le h$, and $r\le\Lambda$.
Lemma~\ref{lem:topcokernel}, with the columns
shifted by $\Lambda$, gives vanishing above $h+\Lambda=i$.
It also identifies the row in degree $i$ with the cokernel
of the map from column $\Lambda-1$ to column $\Lambda$. We now compute this cokernel.

If $r=\Lambda$, then $r_e=\lambda_e$ for every $e$. Thus $(\mathcal C'_E)^{\Lambda,*}$ is isomorphic to $(\llbracket D_0\rrbracket)\{2\Lambda-\twistbox\}$. For $r=\Lambda-1$, exactly one index $e \in \{1,\ldots,\twistbox\}$ satisfies $r_e=\lambda_e-1$, while $r_f=\lambda_f$ for every $e \neq f \in \{1,\ldots, \twistbox\}$. Hence $(\mathcal C'_E)^{\Lambda-1,*}$ consists of $\twistbox$ copies of $(\llbracket D_0\rrbracket)\{2\Lambda-\twistbox-2\}$. On the $e$-th copy, $d_{\mathrm{tw}}$ increases $r_e$ from $\lambda_e-1$ to $\lambda_e$, so the map to $(\mathcal C'_E)^{\Lambda,*}$ is $\alpha\pm\beta$ in the $e$-th twist complex.

Retracting the fingers identifies its two dots with the basepoint actions at $p_e$ and $p'_e$. Multiplying an incoming map by $-1$ preserves its image, so this image can be written as
\[
 (X_{p_e}-\varepsilon_eX_{p'_e})M.
\]
Taking the cokernel gives the quotient in
\eqref{eq:twist-quotient}.

The final twist terms contribute homological degree $\Lambda$
and quantum shift $2\Lambda-\twistbox$. Together with the
routing shift $t$, these give \eqref{eq:twist-degrees}.
A dot on a retained exterior arc commutes with the twist
differentials, and retracting the fingers transports its action
up to sign.
\end{proof}

{Starting with the capped diagram $D_0$ gives the integral form of the calculation in~\cite[Lemma~20(1)]{LSRZL}.}

\begin{corollary}[Starting with the capped diagram]\label{cor:capped}
Let $D_0$ have $c_0$ crossings outside $\twistbox$ boxes filled by $E$. Suppose its homology vanishes above $h$, and let $x_e,y_e$ act at the two capped tips of box $e$. Replace the caps by even twists of lengths $\lambda_e\ge\max\{2,c_0-h+2\}$. For $M_0=\Kh^{h,*}(D_0;\Z)$ we have
\[
 \Kh^{h+\Lambda,*}(D;\Z)\cong
 \left(M_0\Big/\sum_e(x_e-y_e)M_0\right)\{2\Lambda-\twistbox\}.
\]
Homology vanishes above $h+\Lambda$, and the remaining exterior arc actions descend to the quotient.
\end{corollary}
\begin{proof}
If any box uses $I$, the total degree is at most $c_0+\Lambda-\min_e\lambda_e\le h+\Lambda-2$. {The proof of Theorem~\ref{thm:twist} therefore applies directly to $D_0$, without retracting any fingers.}
\end{proof}

The theorem, the corollary and Lemma~\ref{lem:local-length} below also hold over any field, using homological upper bounds over that field throughout.

\begin{lemma}[Local twist lengths]\label{lem:local-length}
Suppose $L=\bigsqcup_{\ell=1}^m L_\ell$, with the $L_\ell$ in
disjoint disks, and let $h_\ell$ be upper bounds for the
homological degrees of their bracket homology over $\Z$. Put
$H=\sum_\ell h_\ell$. For a box $e$ let $\tau(e)$ be the set of
pieces whose disks the fingers of $e$ enter, including the pieces
containing $p_e$ and $p'_e$. Then Theorem~\ref{thm:twist} holds
with \eqref{eq:length} replaced by
\begin{equation}\label{eq:local-deficit}
 \lambda_e\ge
 2+\frac{\rho_e}{2}
   +\sum_{\ell\in\tau(e)}
       \max\{0,c(L_\ell)-h_\ell\}.
\end{equation}
\end{lemma}

\begin{proof}
The bound \eqref{eq:length} enters the proof of
Theorem~\ref{thm:twist} only through the estimate for {the part of $Q$ indexed by}
a nonempty set $J$ of boxes using $I$. Put
$T_J=\bigcup_{e\in J}\tau(e)$. The pieces outside $T_J$ remain
split and retain their bounds $h_\ell$. The same argument (as in the proof of
Theorem~\ref{thm:twist}),
together with Lemma~\ref{lem:kunneth}, bounds the total
homological degree by
\[
 i+\sum_{\ell\in T_J}\max\{0,c(L_\ell)-h_\ell\}
   +\frac{R_J}{2}-\sum_{e\in J}\lambda_e.
\]
Since $R_J\le\sum_{e\in J}\rho_e$, the bound \eqref{eq:local-deficit}
makes this at most $i-2|J|$ (improving the bound $i-2$). 
\end{proof}

In the diagrams of Section~\ref{sec:torsion-growth} each $\rho_e$ and each $\tau(e)$ is bounded, so \eqref{eq:local-deficit} gives twist lengths independent of the size of the diagram. This is the source of the linear crossing bounds in Theorems~\ref{thm:main} and~\ref{thm:sharp-growth}.

\section{Products of basepoint actions to relations}\label{sec:monomials}

We use the marked tangle $\auxiliarytangle$ to compute the integral top rows of the links $\Pk$ from Section~\ref{sec:gadget-definitions}. Their quotients by the outer basepoint action turn the linear relations of Theorem~\ref{thm:twist} into monomial relations. Four copies of $T(4,4)$ then supply the three subspaces $W_0,W_1,W_+$ from Definition~\ref{def:product-rows}.

We originally obtained Lemmas~\ref{lem:tangle} and~\ref{lem:torus}
by direct computation from the cube of resolutions.
Here we give more conceptual proofs.

\subsection{Computations of marked complexes}

To compute the top row of $\Pk$ we need only the last differential of the tangle complex and the action of its marked point in the last degree. 

\begin{lemma}\label{lem:tangle}
Over $\Z$ the complex $\llbracket\auxiliarytangle\rrbracket$ is homotopy equivalent to a complex concentrated in degrees $0$ through $4$ and ending in
\begin{equation}\label{eq:tangle}
 E\{4\}\xrightarrow{\ \binom{0}{\alpha-\beta}\ }I\{5\}\oplus E\{6\}.
\end{equation}
In degree $4$ the action of the marked point on the closed strand is
\begin{equation}\label{eq:tangle-action}
 X_z=\begin{pmatrix}-\gamma&\bar s\\0&\alpha\end{pmatrix}.
\end{equation}
\end{lemma}
\begin{proof}
We use Sch\"utz's complex for the positive three-strand full twist~\cite[Figure~2 and Theorem~4.1(1)]{Schuetz2025} with $m=3$ and $h=0$, omitting the normalization shift $\{6\}$. The cited theorem says that the complex $\llbracket\auxiliarytangle\rrbracket$ is homotopy equivalent to a complex concentrated in degrees $0$ through $4$ and ending in

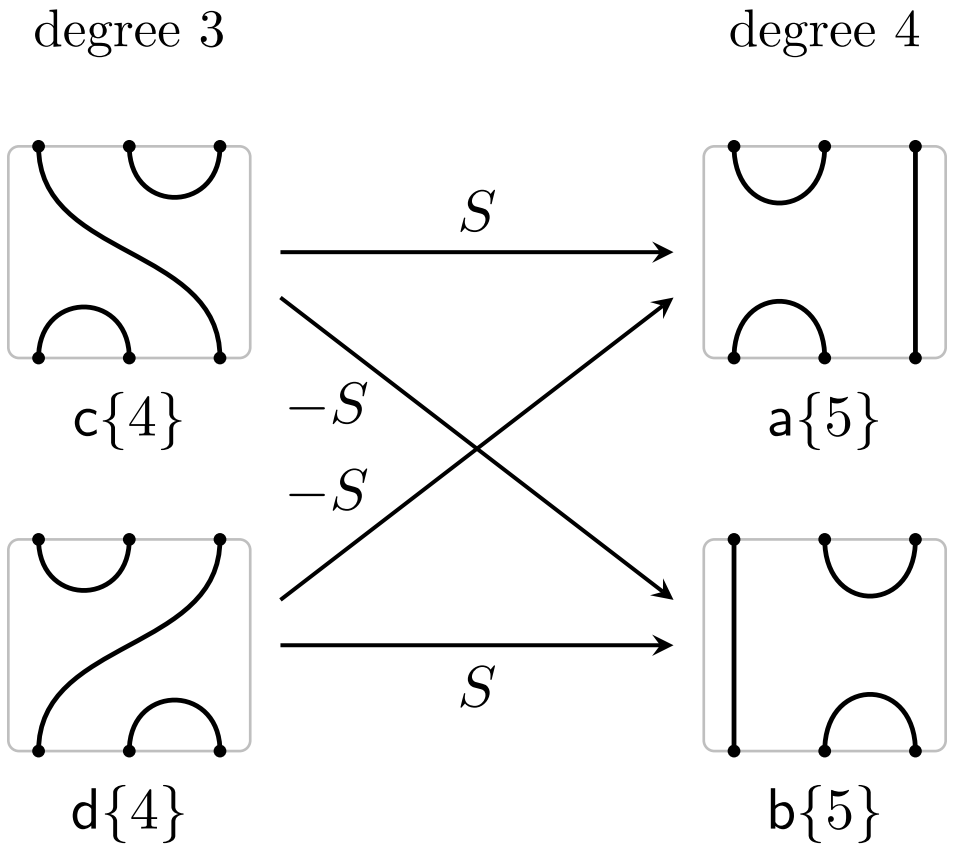
\begin{center}
\begin{tikzpicture}[
  x=1cm, y=1cm,
  line width=.9pt,
  tanglebox/.style={draw=black!25, rounded corners=2pt, line width=.5pt},
  arr/.style={->, >=stealth, line width=.75pt}
]
  \newcommand{\SchutzTangle}[4]{\begin{scope}[shift={(#1,#2)}]
      \draw[tanglebox] (-0.2,0) rectangle (1.4,1.4);
      #4
      \foreach \x/\lab in {0/1, 0.6/2, 1.2/3}{
        \fill (\x,1.4) circle (1.2pt);
        \fill (\x,0) circle (1.2pt);
      }
      \node[below] at (0.6,-0.08) {#3};
    \end{scope}
  }
  \SchutzTangle{0}{2.6}{$\mathsf c\{4\}$}{\draw (0.6,1.4) .. controls (0.6,0.95) and (1.2,0.95) .. (1.2,1.4);
    \draw (0,0)     .. controls (0,0.45)   and (0.6,0.45) .. (0.6,0);
    \draw (0,1.4)   .. controls (0,0.65)   and (1.2,0.75) .. (1.2,0);
  }

  \SchutzTangle{0}{0}{$\mathsf d\{4\}$}{\draw (0,1.4)   .. controls (0,0.95)   and (0.6,0.95) .. (0.6,1.4);
    \draw (0.6,0)   .. controls (0.6,0.45) and (1.2,0.45) .. (1.2,0);
    \draw (1.2,1.4) .. controls (1.2,0.65) and (0,0.75)   .. (0,0);
  }

  \SchutzTangle{4.6}{2.6}{$\mathsf a\{5\}$}{\draw (0,1.4)   .. controls (0,0.9)    and (0.6,0.9)  .. (0.6,1.4);
    \draw (0,0)     .. controls (0,0.5)    and (0.6,0.5)  .. (0.6,0);
    \draw (1.2,1.4) -- (1.2,0);
  }

  \SchutzTangle{4.6}{0}{$\mathsf b\{5\}$}{\draw (0.6,1.4) .. controls (0.6,0.9)  and (1.2,0.9)  .. (1.2,1.4);
    \draw (0.6,0)   .. controls (0.6,0.5)  and (1.2,0.5)  .. (1.2,0);
    \draw (0,1.4)   -- (0,0);
  }

  \draw[arr] (1.6,3.3) -- node[above] {$S$} (4.2,3.3);
  \draw[arr] (1.6,0.7) -- node[below] {$S$} (4.2,0.7);
  \draw[arr] (1.6,3.0) -- node[pos=0.25, below left, inner sep=1.5pt] {$-S$} (4.2,1.0);
  \draw[arr] (1.6,1.0) -- node[pos=0.25, above left, inner sep=1.5pt] {$-S$} (4.2,3.0);

  \node[font=\small] at (0.6, 4.75) {degree $3$};
  \node[font=\small] at (5.2, 4.75) {degree $4$};
\end{tikzpicture}
\end{center}

Close the right strand of the complex above. In degree~$4$, the diagrams $\mathsf a$ and $\mathsf b$ close to $E\sqcup\bigcirc$ and $I$, respectively, while in degree~$3$ both $\mathsf c$ and $\mathsf d$ close to $E$. Delooping \cite[Lemma~4.1]{BNfast} the circle in $\mathsf a$ in the basis $(1,x)$ replaces $\mathsf a\{5\}$ by $E\{6\}\oplus E\{4\}$. The saddles from $\mathsf c$ and $\mathsf d$ to $\mathsf a$ split off the circle from the upper and lower arcs of $E$, respectively, and both saddles to $\mathsf b$ close to $\bar s$. Ordering the columns by $(\mathsf c,\mathsf d)$ and the rows by $(E\{6\},E\{4\},I\{5\})$, the signs shown in the diagram give the last map
\[
 E\{4\}^{\oplus2}\xrightarrow{\ \left(\begin{smallmatrix}\alpha&-\beta\\1&-1\\-\bar s&\bar s\end{smallmatrix}\right)\ }
 E\{6\}\oplus E\{4\}\oplus I\{5\}.
\]
Cancel the entry \(-1\) by Gaussian elimination~\cite[Lemma~4.2]{BNfast}. In the order $I\{5\}\oplus E\{6\}$ of~\eqref{eq:tangle}, the (chain) projection sends $(u,v,w)$ to $(w+\bar s v,u-\beta v)$. Applying this projection to the first column gives~\eqref{eq:tangle}. The dot action on the closing arc maps $(u,v,w)$ to $(0,u,\delta w)$, so its matrix on the surviving summands is $X=\left(\begin{smallmatrix}\delta&\bar s\\0&-\beta\end{smallmatrix}\right)$.  
With $P=\left(\begin{smallmatrix}1&0\\-s&1
\end{smallmatrix}\right)$, the last differential is
unchanged and
\[
 P^{-1}XP=
 \begin{pmatrix}
 -\gamma&\bar s\\
 0&\alpha
 \end{pmatrix},
\]
using the neck-cutting relations $\bar s s=\gamma+\delta$,
$s\bar s=\alpha+\beta$ and dot sliding $s\delta=\alpha s$.  Compare Sch\"utz's calculation of the other partial
closure~\cite[Lemma~5.1]{Schuetz2025}, which gives
the same last differential.
\end{proof}

Recall that $\Pk=\cl(\auxiliarytangle^k\sigma_1)$ has $k$ internal basepoints $z_i$ and one outer basepoint $w$.

\begin{proposition}\label{prop:cyclic}
The diagram $\Pk$ has top degree at most $4k+1$ over $\Z$, and its top row is
\begin{equation}\label{eq:cyclic-integral}
 \Kh^{4k+1,*}(\Pk;\Z)=\bigoplus_{\{\}\ne S\subseteq\{1,\dots,k\}}\bigl(\Z e_S\oplus(\Z/2)\,te_S\bigr),
\end{equation}
where $e_S$ has quantum degree $5k+2|S|+2$ and $te_S$ has quantum degree $5k+2|S|$. With the convention $e_{\{\}}=te_{\{\}}=0$, the basepoint actions are
\begin{equation}\label{eq:cyclic-actions}
 X_{z_i}e_S=\begin{cases}e_{S\setminus\{i\}}+te_S,&i\in S,\\ te_S,&i\notin S,\end{cases}
 \qquad
 X_{z_i}(te_S)=\begin{cases}te_{S\setminus\{i\}},&i\in S,\\0,&i\notin S,\end{cases}
 \qquad
 \begin{aligned}X_we_S&=te_S,\\ X_w(te_S)&=0.\end{aligned}
\end{equation}
In particular $2X_w=0$ on the top row.
\end{proposition}

\begin{proof}
By planar composition, $\llbracket\Pk\rrbracket$ is obtained from $k$ copies of $\llbracket\auxiliarytangle\rrbracket$, the complex $I\to E\{1\}$ of the additional crossing $\sigma_1$, and the closure. Replacing each $\llbracket\auxiliarytangle\rrbracket$ by the complex of Lemma~\ref{lem:tangle} gives a homotopy equivalent complex, concentrated in degrees $0$ to $4k+1$, {which proves vanishing above degree $4k+1$.}

{Index the copies in $\auxiliarytangle^k=(\auxiliarytangle)_1\cdots(\auxiliarytangle)_k$ as in Section~\ref{sec:gadget-definitions}.} The homological degree $4k+1$ is spanned by $I\{5\}\oplus E\{6\}$ on the copies of $\auxiliarytangle$ and by $E\{1\}$ on the crossing of $\sigma_1$. We will index the terms of this homological degree by subsets $S\subseteq\{1,\dots,k\}$. For any $i\in S$ we pick the summand $E\{6\}$ on {$(\auxiliarytangle)_i$} and for any $i\notin S$ we choose $I\{5\}$. The closed diagram corresponding to $S$ consists of $|S|+1$ circles (stacked vertically).
Its chain group is $A^{\otimes(|S|+1)}\{5k+|S|+1\} \cong
\Z[t_0,\ldots,t_{|S|}]/(t_0^2,\ldots,t_{|S|}^2)$.

We analyze the terms in degree {$4k$ that map} to a summand corresponding to $S$. The first option is for some $i\in S$ to be in $E\{4\}$ instead of $E\{6\}$. By \eqref{eq:tangle} the differential has zero component when mapping from $E\{4\}$ to $I\{5\}$, so it does not change $S$, and its component mapping to $E\{6\}$ is $\alpha-\beta$.
Running over $i\in S$, the quotient of $A^{\otimes(|S|+1)}$ by the images of the maps $\alpha-\beta$ equals $\Z[t]/(t^2)$.

The other terms in degree $4k$ have the crossing $\sigma_1$ that is not in any of $\auxiliarytangle$ resolved in $I$. For $S=\{\}$ the saddle induces multiplication $m\colon A\otimes A\to A$, which is surjective. The summand indexed by $\{\}$ is therefore zero. For $S\ne\{\}$ the saddle induces comultiplication $\Delta$. {After identifying the $t_i$ with $t$, we have $\Delta(1)\mapsto 2t$ and $\Delta(x)\mapsto t^2=0$, so the image is generated by $2t$.} Hence the summand indexed by $S\ne\{\}$ of the top row is $\Z[t]/(t^2,2t)$, which gives \eqref{eq:cyclic-integral}.

The diagonal entries of the matrix in \eqref{eq:tangle-action} give multiplication by $t$ since $2t=0$, while its saddle entry removes $i$ from $S$ when $i\in S$. These are exactly the actions in \eqref{eq:cyclic-actions}.
\end{proof}

For $\ell\ge1$, put
\[
 Z_\ell^{\Z}
 =\Z[z_1,\dots,z_\ell]/
   (z_1^2,\dots,z_\ell^2,z_1\cdots z_\ell),
 \qquad \deg z_i=-2.
\]
Its underlying abelian group is free on the square-free monomials
$z_S=\prod_{i\in S}z_i$ with $S\subsetneq\{1,\dots,\ell\}$.
The following lemma identifies this algebra with the quotient
of the top row of $\Pk[\ell]$ by its outer basepoint action.

\begin{lemma}\label{lem:integral-cyclic}
For $\ell\ge1$, let $w$ be the outer basepoint of $\Pk[\ell]$. Then
\[
 \frac{\Kh^{4\ell+1,*}(\Pk[\ell];\Z)}
 {X_w\Kh^{4\ell+1,*+2}(\Pk[\ell];\Z)}
 \cong Z_\ell^{\Z}\{7\ell+2\}.
\]
The internal basepoint actions $X_{z_i}$ induce multiplication by $z_i$, and $2X_w=0$ on $\Kh^{4\ell+1,*}(\Pk[\ell];\Z)$.
\end{lemma}

\begin{proof}
By Proposition~\ref{prop:cyclic}, the image of $X_w$ on $\Kh^{4\ell+1,*}(\Pk[\ell];\Z)$ is the span of the classes $te_S$, which have order two. Modulo these the actions \eqref{eq:cyclic-actions} become $X_{z_i}e_S=e_{S\setminus\{i\}}$ for $i\in S$ and $X_{z_i}e_S=0$ for $i\notin S$, with $e_{\{\}}=0$. A direct check shows that this is the module $Z_\ell^{\Z}$ generated by $e_{\{1,\dots,\ell\}}$, in quantum degree $7\ell+2$.
\end{proof}

In particular, when $\ell=1$ the internal action on this quotient is zero.
Over $\C$ the outer action vanishes, so Lemma~\ref{lem:integral-cyclic} describes the entire top row over $\C$.

The product rows specify which relations the link must impose. The auxiliary top row contains the relation $z_1\cdots z_\ell=0$. The linear relations supplied by Theorem~\ref{thm:twist} identify $z_i$ with $\varepsilon_i X_i$. The following lemma says that this allows us to substitute the chosen basepoint actions into algebraic relations.

\begin{lemma}\label{lem:evaluation}
Let $k$ be a commutative ring, let $\ell\ge1$, and put
$Z_\ell=k\otimes_{\Z}Z_\ell^{\Z}$. Let $M$ be a $k$-module with
commuting endomorphisms $X_1,\dots,X_\ell$ satisfying $X_i^2=0$. 
On $M\otimes_k Z_\ell$, the $X_i$ acts on the $M$-factor and $z_i$ acts by multiplication on the $Z_\ell$-factor. For any choice of signs $\varepsilon_1,\dots,\varepsilon_\ell\in\{1,-1\}$ there is an isomorphism
\begin{equation}\label{eq:evaluation}
 (M\otimes_k Z_\ell)\Big/\sum_{i=1}^\ell(z_i-\varepsilon_iX_i)(M\otimes_k Z_\ell)\;\cong\;M/X_1X_2\cdots X_\ell M.
\end{equation}
The isomorphism commutes with every endomorphism of $M$ that commutes with the $X_i$, and it preserves gradings when $M$ is graded and every $X_i$ has degree $-2$.
\end{lemma}

\begin{proof}
Define the maps $\phi$ and $\psi$ as
\begin{align*}
    \phi&: M\otimes Z_\ell\Big/\sum_{i=1}^\ell(z_i-\varepsilon_iX_i)(M\otimes_k Z_\ell) \to M/X_1\cdots X_\ell M,\\
    \psi&:M/X_1\cdots X_\ell M \to M\otimes Z_\ell\Big/\sum_{i=1}^\ell(z_i-\varepsilon_iX_i)(M\otimes_k Z_\ell), \\
    \phi&:m\otimes z_S\mapsto\prod_{i\in S}\varepsilon_iX_im,  \qquad \qquad \psi: m \mapsto m\otimes1. \\
\end{align*}
It is straightforward to check that $\psi$ and $\phi$ are well defined and inverse to each other, proving \eqref{eq:evaluation}. 
\end{proof}

\subsection{Torus links \texorpdfstring{$T(4,4)$}{T(4,4)}}\label{sec:torus}

{Definition~\ref{def:product-rows} uses three lines} in a free abelian group of rank two, spanned by $e_0$, $e_1$ and $e_0+e_1$. To realize these lines by products of dots, we ran a computer search for a link with a rank-two group in its top homological degree and with nonzero component dot actions in that row. The smallest example we found with the required actions was the twelve-crossing diagram of $T(4,4)$ in Section~\ref{sec:gadget-definitions}.

On a knot all choices of basepoint give the same image, since sliding a dot along a component changes the induced map by at most a sign (Section~\ref{sec:basepoints}). In the top homological degree $8$ of $T(4,4)$, the group in the highest quantum degree $12$ is free of rank two. The dots on its four components map this group onto four distinct planes in the rank-three group in quantum degree $10$. {The following {lemma} allows us to convert these planes to {obtain} the three lines we need.  }

\begin{lemma}\label{lem:torus}
The diagram $T(4,4)$ has top degree at most $8$ over $\Z$, and $\Kh^{8,*}(T(4,4);\Z)$ is free, with pieces
\[
 M_0=\Kh^{8,12}\cong\Z^2,\qquad M_1=\Kh^{8,10}\cong\Z^3,\qquad M_2=\Kh^{8,8}\cong\Z
\]
and zero in the other quantum degrees. There are bases of $M_0,M_1,M_2$ in which the basepoint actions $X_a\colon M_0\to M_1$ and $X_a\colon M_1\to M_2$, $a=0,1,2,3$, are given by the matrices
\[
\begin{aligned}
 A_0&=\begin{pmatrix}0&0\\-1&-1\\0&1\end{pmatrix},&
 A_1&=\begin{pmatrix}-1&0\\0&-1\\1&1\end{pmatrix},&
 A_2&=\begin{pmatrix}-1&-1\\0&0\\1&0\end{pmatrix},&
 A_3&=\begin{pmatrix}0&-1\\-1&0\\0&0\end{pmatrix},
\end{aligned}
\]
\[
 B_0=\begin{pmatrix}1&0&0\end{pmatrix},\qquad
 B_1=\begin{pmatrix}1&1&1\end{pmatrix},\qquad
 B_2=\begin{pmatrix}0&1&0\end{pmatrix},\qquad
 B_3=\begin{pmatrix}0&0&-1\end{pmatrix}.
\]
Note that $B_0A_1=\begin{pmatrix}-1&0\end{pmatrix}$, so $X_0X_1$ maps $M_0$ onto $M_2$.
\end{lemma}

\begin{proof}
This result can be verified directly by computing the cube of resolutions.  Below we give a direct proof.   
Sto\v{s}i\'c's calculation \cite[Theorems~1 and~3]{Stosic2009} gives the vanishing above degree $8$ and the graded ranks of the torsion-free top row.  We use the center of the arc algebra to describe their images and to show that $X_0X_1$ is surjective.

Orient the four strands of the braid defining $T(4,4)$ alternately. The resulting diagram has four positive and eight negative crossings, so bracket bidegree $(8,q)$ is normalized bidegree $(0,q-12)$. By Manolescu and Neithalath \cite[Equation (6.17)]{ManolescuNeithalath2022}, \(\Kh^{8,*}(T(4,4))\) is the integral dual of the part of the center of the arc algebra $H^2$ in degree $q-8$. Write $S_r$ for the part of that center in degree $2r$. Thus $M_0=S_2^\vee$, $M_1=S_1^\vee$ and $M_2=S_0^\vee$.

Index the generators $u_0,\ldots,u_3$ of $Z(H^2)$ by the existing four marks on $T(4,4)$ from left to right. On the identity bimodule $H^2$, multiplication by $u_a$ is $(-1)^{a+1}$ times the map induced by a dot on strand $a$ of the identity tangle with four strands (this is the tangle used in the definition of $H^2$) \cite[Equation~(6.2), Proposition~6.4]{ManolescuNeithalath2022}.
The comparison, using notation of \cite[Section 6.1]{ManolescuNeithalath2022},
\begin{align*}
    {Kh}^{0,*}(T(4,4)) \cong HH_0\!\left(\mathcal F(\mathrm{Id}_ {2,2})\right)
\cong HH_0(H^2)
\end{align*}
is natural for the saddle merging an $x$-labeled circle at this mark \cite[Sections 6.1, 6.4]{ManolescuNeithalath2022}. Explicitly, merging the $x$-labeled circle at mark $a$ sends $b\in H^2$ to $(-1)^{a+1}u_a b$. The standard Frobenius pairing between $HH_0(H^2)$ and the center \(Z(H^2)\) of \(H^2\), given by $\langle[b],z\rangle=\operatorname{tr}(bz)$ is balanced over $Z(H^2)$ and in particular over $u_0,\ldots,u_3$. 
Hence, under the identification of \(\Kh^{8,*}(T(4,4))\) with $Z(H^2)^\vee$, the map $X_a$ is $(-1)^{a+1}$ times the transpose of the map $Z(H^2)\to Z(H^2)$ given by $z\mapsto u_a z$.

The integral presentation of the center \cite[Theorem~6.3]{ManolescuNeithalath2022} has generators $u_0,u_1,u_2,u_3$ of degree $2$, with relations $u_a^2=0$ and all elementary symmetric polynomials in these generators equal to zero. In degree $2$, the only relation is $u_0+u_1+u_2+u_3=0$. Thus $u_0,u_1,u_2$ form an integral basis of $S_1$.

After imposing $u_0^2=u_1^2=u_2^2=0$, the second elementary symmetric polynomial gives the relation 
\[
0=(u_0u_1+u_0u_2+u_1u_2).
\]
The higher elementary symmetric relations give no relations in $S_2$ due to degree constraints. Consequently,  $S_2$ has an integral basis $u_0u_1,u_0u_2$.

Multiplication by $u_0$ is given by
\[
S_1\longrightarrow S_2,\qquad
c_0u_0+c_1u_1+c_2u_2\longmapsto c_1u_0u_1+c_2u_0u_2.
\]
It is surjective and has kernel $\Z u_0$. Symmetrically, multiplication by any $u_a$ is surjective with kernel $\Z u_a$. The transpose of multiplication by $u_a$ is the map
\[
S_2^\vee\longrightarrow S_1^\vee,\qquad
f\longmapsto \bigl(z\longmapsto f(u_a z)\bigr).
\]
Its image consists of the homomorphisms $g\colon S_1\to\Z$ satisfying $g(u_a)=0$. 
Since $X_a\colon M_0\to M_1$ is this transpose up to sign, we obtain
\[
X_a(M_0)=\{g\in S_1^\vee:g(u_a)=0\}.
\]

To express these subgroups in coordinates, let $u_0^\vee,u_2^\vee,u_3^\vee$ be the basis of $M_1=S_1^\vee$ dual to the integral basis $u_0,u_2,u_3$ of $S_1$. For $g=v_0u_0^\vee+v_1u_2^\vee+v_2u_3^\vee$, where $v_0,v_1,v_2\in\Z$, we have
\[
g(u_0)=v_0,\qquad
g(u_1)=-v_0-v_1-v_2,\qquad
g(u_2)=v_1,\qquad
g(u_3)=v_2.
\]
Thus the conditions $g(u_a)=0$ for $a \in \{0,1,2,3\}$ yield
\[
v_0=0,\qquad v_0+v_1+v_2=0,\qquad v_1=0,\qquad v_2=0,
\]
which give precisely the four planes in \eqref{eq:planes}.

Finally, identify $M_2=S_0^\vee$ with $\Z$ by evaluation at $1\in S_0$. Consider the map
\[
X_0X_1\colon S_2^\vee\longrightarrow S_0^\vee = \Z,\qquad
f\longmapsto -f(u_0u_1).
\]
Since $u_0u_1$ is dual to $X_0X_1$, it holds that $X_0X_1$ maps $M_0$ onto $M_2$ as desired.

{The same description gives the matrices of the statement. Put $\theta_1=u_0u_1$ and $\theta_2=u_0u_2$, using the basis of $S_2$ found above, so that
\[
 u_2u_3=\theta_1,\qquad u_1u_3=\theta_2,\qquad u_0u_3=u_1u_2=-\theta_1-\theta_2.
\]
We use the bases
\[
 (-\theta_1^\vee+\theta_2^\vee,\theta_2^\vee),\qquad (u_0^\vee,u_2^\vee,u_3^\vee),\qquad (-\eta)
\]
of $M_0$, $M_1$ and $M_2$, where $\eta$ is evaluation at $1\in S_0$.
The two functionals in the first basis evaluate on $\theta_1,\theta_2,-\theta_1-\theta_2$ as $(-1,0),(1,1),(0,-1)$, respectively. Since $(X_af)(z)=(-1)^{a+1}f(u_az)$, reading off the values on $u_au_0,u_au_2,u_au_3$ gives $A_a$. In the last basis the coordinate of $X_ag$ is $(-1)^ag(u_a)$, giving $B_a$.}

\end{proof}

\begin{notation}\label{not:torus}
Write $M=M_0\oplus M_1\oplus M_2$ for the top row in Lemma~\ref{lem:torus}. We call $d$ the \emph{polynomial degree} of $M_d$. Let $e_0,e_1,e_2$ be the basis of $M_1=\Z^3$ used for the matrices in the lemma. Write $P_a=X_a(M_0)\subset M_1$ for the column span of $A_a$. Thus
\begin{equation}\label{eq:planes}
 P_0=\langle e_1,e_2\rangle,\qquad
 P_1=\{v:\ v_0+v_1+v_2=0\},\qquad
 P_2=\langle e_0,e_2\rangle,\qquad
 P_3=\langle e_0,e_1\rangle.
\end{equation}
On tensor powers we use the total polynomial degree
\[
 (M^{\otimes n})_d=\bigoplus_{\substack{d_1,\ldots,d_n\in\{0,1,2\}\\ d_1+\cdots+d_n=d}}
 M_{d_1}\otimes\cdots\otimes M_{d_n}.
\]
In general $(M^{\otimes n})_d\ne M_d^{\otimes n}$.
Let $\fourtoruslink$ be the disjoint union of four copies of $T(4,4)$. We write $a^{(c)}$ for the basepoint $a$ on copy $c$ and $X_a^{(c)}$ for its action, where $a\in\{0,1,2,3\}$ and $1\le c\le4$.
\end{notation}

The matrices in Lemma~\ref{lem:torus} give $P_a=\ker(B_a\colon M_1\to M_2)$ and
\[
 A_0-A_1+A_2-A_3=0,\qquad B_0-B_1+B_2-B_3=0.
\]
Thus the signed sum $X_0-X_1+X_2-X_3$ vanishes on the top row. The four planes have normals $(1,0,0)$, $(1,1,1)$, $(0,1,0)$ and $(0,0,1)$, any three of which form a basis of $\Z^3$.

In particular $P_0+P_2=M_1$ over $\Z$. A rank-two quotient of $M_1$ sending three planes to lines would have its kernel in their intersection, which is zero. We therefore use several copies.

There is a geometric interpretation of these planes. Khovanov~\cite{KhSpringer2004} identifies $Z(H^2)$ with the integral cohomology of the $(2,2)$ Springer fiber. Under the graded duality above, $P_a$ is the annihilator of $u_a$ in $S_1^\vee$, since multiplication by $u_a$ maps $S_1$ onto $S_2$ with kernel $\Z u_a$.

By Lemma~\ref{lem:kunneth}, the top row of $\fourtoruslink$ in homological degree $32$ is $M^{\otimes4}$, with polynomial degree $d$ in quantum degree $48-2d$. On each of the four copies the relation $X_0^{(c)}X_1^{(c)}$ kills exactly $M_2$, by Lemma~\ref{lem:torus}. We can therefore pass to $M_0\oplus M_1$ on each copy before imposing the next six relations.

\begin{proposition}\label{prop:frame}
Identify $M_0\oplus M_1$ with $M/M_2$, with its induced basepoint actions.
Let $S\subseteq M_1^{\otimes4}$ be the sum of the degree-four images of the following six monomials acting on $(M_0\oplus M_1)^{\otimes4}$:
\begin{gather*}
 Q_1 = X_0^{(1)}X_0^{(3)}X_0^{(4)},\qquad  Q_2 = X_0^{(2)}X_0^{(3)}X_0^{(4)},\qquad  Q_3 =X_0^{(1)}X_0^{(2)},\\
Q_4 = \prod_{c=1}^4X_1^{(c)},\qquad  Q_5 =\prod_{c=1}^4X_2^{(c)},\qquad Q_6 = \prod_{c=1}^4X_3^{(c)}.
\end{gather*}
That is 
\begin{align*}
    S = \displaystyle\sum_{k=1}^6 (Q_k \cdot (M_0 \oplus M_1)^{\otimes 4})_4
\end{align*}
Then $C=M_1^{\otimes4}/S$ is free of rank two. It has a basis $a,b$ such that the degree-four images of
\[
 X_0^{(1)},\qquad X_0^{(2)},\qquad X_0^{(3)}X_0^{(4)}
\]
project to $\Z a$, $\Z b$ and $\Z(a+b)$ in $C$, respectively. 
\end{proposition}

\begin{proof}
We use the notation surrounding \eqref{eq:planes}. On $M/M_2\cong M_0\oplus M_1$, the induced action $X_a$ maps
$M_0$ onto $P_a$ and kills $M_1$.
{Quotienting by the images of $Q_5$ and $Q_6$ leaves only tensors containing both $e_1$ and $e_2$, by~\eqref{eq:planes}. The images of $Q_1,Q_2,Q_3$ then remove those with fewer than two entries $e_0$ or with neither of the first two entries equal to $e_0$. This leaves a free group on the ten tensors $w_{cd}$}
with $c\ne d$ and $\{c,d\}\ne\{1,2\}$. Here $w_{cd}$ has
$e_1$ in position $c$, $e_2$ in position $d$, and $e_0$
on the remaining two positions. 

It remains to impose $P_1^{\otimes4}$. Expand its tensor basis
using $P_1=\Z(e_0-e_2)\oplus\Z(e_1-e_2)$.
Only choices with one or two factors $e_1-e_2$ survived the earlier truncation,
giving
\[
 \sum_{d\ne c}w_{cd}=0,\qquad w_{cd}+w_{dc}=0,
\]
with $w_{12}=w_{21}=0$. 
Put $a=w_{13}$ and $b=w_{23}$.
It follows that
\[
 w_{14}=-a,\qquad w_{24}=-b,\qquad w_{34}=a+b.
\]

The remaining row sum is then identically zero, leaving $a,b$ free. The image of $X_0^{(1)}$ is spanned by
$w_{13},w_{14},w_{31},w_{41}$, hence equals $\Z a$ (as the other generators quotient out).
Similarly, $X_0^{(2)}$ has image $\Z b$.
The image of $X_0^{(3)}X_0^{(4)}$ is spanned by
$w_{34},w_{43}$, hence equals $\Z(a+b)$.

Interchanging the first two copies preserves the list of relations and interchanges $w_{13}$ and $w_{23}$. It therefore interchanges $a$ and $b$ and fixes $a+b$.
\end{proof}

Proposition~\ref{prop:frame} gives exactly the {three lines of Definition~\ref{def:product-rows}. Under} $C\cong W$, the images $\Z a$, $\Z b$ and $\Z(a+b)$ become $W_0,W_1,W_+$. Taking multiple disjoint four-copies of $T(4,4)$ gives the tensor factors of $W^{\otimes n}$. The next section computes the homology of the diagram assembled in Construction~\ref{con:assembly}.

\section{Homology of the constructed link}\label{sec:realization}

The construction of Section~\ref{sec:construction} uses a copy of $\Pk$ to impose the image of a product of $k$ basepoint actions. We first show that we can do this for any marked link diagram. We then apply the result to the disjoint union of $4n$ copies of $T(4,4)$. To impose several products using a single basepoint, we need to know how reduction affects the top row.

\subsection{Reduced homology in the top degree}
Let $D$ be a link diagram and $w$ be a point of $D$ away from the crossings, and abbreviate $C=C(D)$ and $X=X_w$. The copy of $A=\Z[x]/(x^2)$ belonging to the circle through $w$ has $X(a+bx) = ax$. Hence, as subcomplexes of $C$,
\[
 \ker X=\im X=XC,
\]
and there is an isomorphism $C/XC\cong XC\{2\}$. By
\eqref{eq:reduced-complex}, this gives
$\widetilde C(D,w)\cong XC\{1\}$. The quotient map descends to
\[
 \Kh^{a,q}(D;\Z)\longrightarrow\widetilde\Kh^{a,q-1}(D,w;\Z).
\]
In general the kernel and cokernel of this map are governed by a long exact sequence. The following lemma describes it in the top homological degree.

\begin{lemma}\label{lem:reduced-top}
Let $D$ be a link diagram and $w$ be a point of $D$ away from the crossings. Suppose that $D$ has top homological degree of Khovanov homology at most $h$ over $\Z$. Then $\widetilde\Kh^{a,*}(D,w;\Z)=0$ for $a>h$, and for every $q$ the quotient map \eqref{eq:reduced-complex} induces an isomorphism
\begin{equation}\label{eq:reduced-top}
 \widetilde\Kh^{h,q-1}(D,w;\Z)
 \cong\Kh^{h,q}(D;\Z)\big/X_w\Kh^{h,q+2}(D;\Z).
\end{equation}
This isomorphism is natural for chain maps commuting with $X_w$ and commutes with the action of any other basepoint.
\end{lemma}
 
\begin{proof}
As above we write $C=C(D)$ and $X=X_w$. We have $XC\cong(C/XC)\{-2\}$. The long exact sequence of $0\to XC\to C\to C/XC\to0$ contains
\[
H^a(C)\longrightarrow H^a(C/XC)\longrightarrow
H^{a+1}(XC)\longrightarrow H^{a+1}(C).
\]
For $a>h$, the first and last terms vanish. Thus, $H^a(C/XC)\cong H^{a+1}(C/XC)\{-2\}$. The complex $C/XC$ is bounded, so $H^a(C/XC)=0$ for every $a>h$. In degree $h$ the same long exact sequence gives
\[
H^h(XC)\xrightarrow{\iota_*}H^h(C)
\xrightarrow{\pi_*}H^h(C/XC)\longrightarrow0.
\]
The action of $X$ on $C$ factors as
\[
C\xrightarrow{\pi}C/XC\xrightarrow{\overline X}XC\xrightarrow{\iota}C,
\qquad
c\longmapsto[c]\longmapsto Xc\longmapsto Xc.
\]
Since $\pi_*$ is surjective and $\overline X$ is an isomorphism, this factorization gives $\im X_*=\im\iota_*$. Hence $H^h(C)/\im X_*\cong H^h(C/XC)$. Finally $\widetilde C=(C/XC)\{-1\}$ gives the grading in \eqref{eq:reduced-top}. The commutativity with other basepoint actions follows from the naturality of the maps used in the proof.
\end{proof}

\subsection{Imposing products of basepoint actions}

\begin{proposition}\label{prop:monomial}
Let $L$ be a marked oriented link diagram of top degree at most $H$ over $\Z$, and put $M=\Kh^{H,*}(L;\Z)$. Let
\[
 F_a=X_{p_{a,1}}\cdots X_{p_{a,k_a}}\qquad (1\le a\le\mu)
\]
be products of basepoint actions on $M$, with $\mu\ge1$ and each $k_a\ge1$. Put $K=\sum_a k_a$. Take the split union $L'$ of $L$ with one copy of $\Pk[k_a]$ for each $a$. Attach the $s$-th internal mark of the $a$-th copy to $p_{a,s}$, using separate small arcs for repeated occurrences of a mark. Join the outer components of successive auxiliary links in a chain and retain a basepoint $w$ on the first outer component, as in Construction~\ref{con:assembly}.

Use Construction~\ref{con:fingers} and even twist lengths satisfying \eqref{eq:length} or \eqref{eq:local-deficit} for $L'$ with top degree bound $H+4K+\mu$. For the local bound, split $L$ into pieces with bounds summing to $H$ and keep each auxiliary link separate. Denote the resulting diagram by $D$. Let $D_0$ be the diagram with every box capped, $\twistbox=K+\mu-1$ the number of boxes, $t=(c(D_0)-c(L'))/2$ and $\Lambda=\sum_e\lambda_e$. Put
\begin{equation}\label{eq:assembly-shift}
 i=H+4K+\mu+t+\Lambda,\qquad \quantumshift=t+2\Lambda-\twistbox .
\end{equation}
Ordinary and reduced homology vanish above degree $i$, the action of $2X_w$ on $\Kh^{i,*}(D;\Z)$ is zero, and
\begin{equation}\label{eq:monomial-quotient}
 \widetilde\Kh^{i,*}(D,w;\Z)\cong
 \left(M\Big/\sum_{a=1}^{\mu} F_a M\right)\{7K+2\mu+\quantumshift-1\}.
\end{equation}
The isomorphism respects every retained basepoint action on $L$ up to sign.
\end{proposition}

\begin{proof}
By Lemma~\ref{lem:kunneth} and Proposition~\ref{prop:cyclic}, the top row of $L'$ in degree $H+4K+\mu$ is
\[
 M_{\Z}=M\otimes\bigotimes_{a=1}^\mu
 \Kh^{4k_a+1,*}(\Pk[k_a];\Z).
\]
Write $z_s^{(a)}$ for the $s$th internal action on the $a$th auxiliary link and $T_a$ for its outer action. Theorem~\ref{thm:twist} gives vanishing above $i$ and
\begin{equation}\label{eq:assembly-top}
 \Kh^{i,*}(D;\Z)\cong
 \bigl(M_{\Z}/(J+J_{\mathrm{ch}})\bigr)\{\quantumshift\},
\end{equation}
where, for suitable signs $\epsilon_{a,s}$ and $\delta_a$,
\begin{equation}\label{eq:chain-relations}
 J=\sum_{a,s}(z_s^{(a)}-\epsilon_{a,s}X_{p_{a,s}})M_{\Z},
 \qquad
 J_{\mathrm{ch}}=\sum_{a=1}^{\mu-1}(T_a-\delta_a T_{a+1})M_{\Z}.
\end{equation}
The action at $w$ is induced by $T_1$ up to sign, so $2X_w=0$ on this row by Proposition~\ref{prop:cyclic}.

By Lemma~\ref{lem:reduced-top}, reduced homology vanishes above $i$ and reduction in degree $i$ quotients by the image of $T_1$ and shifts the quantum degree by $-1$. Each outer attachment identifies two successive outer actions up to sign. Thus
\begin{equation}\label{eq:chain-quotient}
 J_{\mathrm{ch}}+T_1M_{\Z}=\sum_{a=1}^{\mu}T_a M_{\Z}.
\end{equation}
Indeed, starting with $T_1M_{\Z}$ on the left, the relation $T_a-\delta_a T_{a+1}$ gives $T_{a+1}M_{\Z}$ as soon as we have $T_aM_{\Z}$. If $\mu=1$ the chain is empty and the identity is immediate. It follows that
\begin{equation}\label{eq:assembled-reduced-quotient}
 \widetilde\Kh^{i,*}(D,w;\Z)\cong
 \left(M_{\Z}\Big/\Bigl(J+\sum_a T_aM_{\Z}\Bigr)\right)\{\quantumshift-1\}.
\end{equation}

Right exactness of tensor products and Lemma~\ref{lem:integral-cyclic} give
\[
 M_{\Z}\Big/\sum_a T_a M_{\Z}\cong
 M\otimes\bigotimes_{a=1}^{\mu}\left(Z_{k_a}^{\Z}\{7k_a+2\}\right),
\]
with $z_s^{(a)}$ acting by multiplication by $z_s$ in the $a$th algebra. The internal attachments substitute $\epsilon_{a,s}X_{p_{a,s}}$ for each such variable. By Lemma~\ref{lem:evaluation}, this imposes the image of $F_a$ on $M$, since the product of the signs is a unit. The evaluation (the map $\phi$ from Lemma~\ref{lem:evaluation}) commutes with all the other basepoint actions, so we may apply the lemma to the auxiliary factors in succession. The inverse (the map $\psi$ from Lemma~\ref{lem:evaluation}) sends the class of $m$ to the class of $m$ tensored with the unit of each auxiliary algebra. Hence, the grading shifts sum to $7K+2\mu$, giving \eqref{eq:monomial-quotient}.
\end{proof}

{Over $\C$ the outer actions vanish. This gives the calculation in ordinary homology used in~\cite[Section~5.3]{LSRZL}.}
\begin{corollary}\label{cor:monomial-complex}
Over $\C$ we may omit the joins between outer components and use ordinary homology. More precisely, suppose $L$ has top degree at most $H$ over $\C$, and put $M=\Kh^{H,*}(L;\C)$. Make just the $K$ internal attachments of Proposition~\ref{prop:monomial}, taking $t$ and $\Lambda$ for this drawing and $\twistbox=K$ in \eqref{eq:assembly-shift}. Then homology vanishes above $i$ and
\[
 \Kh^{i,*}(D;\C)\cong
 \left(M\Big/\sum_{a=1}^{\mu}F_a M\right)\{7K+2\mu+\quantumshift\},
\]
with the same compatibility with retained basepoint actions.
\end{corollary}

\begin{proof}
We apply Theorem~\ref{thm:twist} over $\C$. Since $\C$ is flat over $\Z$, Proposition~\ref{prop:cyclic} gives vanishing of every outer action over $\C$. The top row of each auxiliary link is therefore $(\C\otimes_{\Z} Z_{k_a}^{\Z})\{7k_a+2\}$ by Lemma~\ref{lem:integral-cyclic}. We apply Lemma~\ref{lem:evaluation} directly to the quotient by $J$ in \eqref{eq:assembly-top}.
\end{proof}

\begin{example}\label{ex:one-torus}
Figure~\ref{fig:one-torus} shows the smallest case with a product of two basepoint actions. Take $L=T(4,4)$ with $H=8$ and the single monomial $F=X_0X_1$, so that $\mu=1$, $K=2$ and the auxiliary link is $\Pk[2]$. There are $\twistbox=2$ boxes and no outer chain. The split diagram $L'=T(4,4)\sqcup\Pk[2]$ has $12+13=25$ crossings and top degree at most $8+9=17$. The fingers in the figure cross no other strand, so $\rho=0$ and $t=0$, and \eqref{eq:length} allows $\lambda=10$. Thus $D$ has $45$ crossings and $\Lambda=20$, and \eqref{eq:assembly-shift} gives $i=37$ and $\quantumshift=38$.

In the notation of Lemma~\ref{lem:torus} we have $M=M_0\oplus M_1\oplus M_2$. The product $X_0X_1$ maps $M_0$ onto $M_2$ and vanishes on $M_1\oplus M_2$, so $M/FM\cong M_0\oplus M_1$. Let $w$ be the basepoint on the outer component of $\Pk[2]$. Proposition~\ref{prop:monomial} gives
\[
 \widetilde\Kh^{37,65}(D,w;\Z)\cong\Z^2,\qquad
 \widetilde\Kh^{37,63}(D,w;\Z)\cong\Z^3,
\]
and $\widetilde\Kh^{37,q}(D,w;\Z)=0$ for all other $q$. The piece $M_2$ would appear in quantum degree $61$ and has been removed by the relation $X_0X_1=0$. Corollary~\ref{cor:monomial-complex} gives $\Kh^{37,66}(D;\C)\cong\C^2$ and $\Kh^{37,64}(D;\C)\cong\C^3$. With the orientation shown there are $21$ positive and $24$ negative crossings, so bracket bidegree $(37,j)$ corresponds to Khovanov bidegree $(13,j-27)$.
\end{example}

\subsection{The quotient of the torus factors}

Recall the notation of the disjoint union $\mathcal T=\bigsqcup_{i,c}T^{(i,c)}$ from Definition~\ref{def:monomials}. Let $M=\Kh^{8,*}(T(4,4);\Z)$ be the module from Lemma~\ref{lem:torus}. By Lemma~\ref{lem:kunneth}, $\mathcal T$ has top degree at most $32n$ over $\Z$, with top row isomorphic to $M^{\otimes4n}$. We grade $M^{\otimes4n}$ by polynomial degree. The part of degree $d$ is contained in quantum degree $48n-2d$.

\begin{proposition}\label{prop:corner}
Let $\mathcal S\subseteq M^{\otimes4n}$ be the sum of the images of all $\mu$ monomials \(F_1,\ldots,F_\mu\) defined in Definition~\ref{def:monomials}. Then $(M^{\otimes4n}/\mathcal S)_d=0$ for $d>4n$, and in polynomial degree $4n$ (which is contained in quantum degree $40n$),
\[
 (M^{\otimes4n}/\mathcal S)_{4n}\cong G_\wordset .
\]
\end{proposition}

\begin{proof}
All the monomial actions commute, so we compute the quotient in stages. First quotient by the images of $X_0^{(i,c)}X_1^{(i,c)}$ for all $i,c$. Since $X_0X_1(M_0)=M_2$, the result is $(M_0\oplus M_1)^{\otimes4n}$. This vanishes in polynomial degrees above $4n$, and its degree-$4n$ part is $M_1^{\otimes4n}$.

Using Notation~\ref{not:torus}, we next quotient by the six monomials of Proposition~\ref{prop:frame} at each factor $M_1^{\otimes4}$. The resulting quotient in degree $4n$ is $C^{\otimes n}$.

For $\omega\in\wordset$, the factors of $F_\omega$ act on distinct factors of $M^{\otimes4n}$. By the last assertion of Proposition~\ref{prop:frame}, the degree $4n$ image of $F_\omega$ is the subgroup of $C^{\otimes n}$ whose $i$-th tensor factor is $\Z a$, $\Z b$ or $\Z(a+b)$ when $\omega_i$ is $0$, $1$ or $+$, respectively, and is $C$ when $i\notin\operatorname{supp}\omega$.

Applying the isomorphism $C\cong W$, which sends $a\mapsto e_0$ and $b\mapsto e_1$, and quotienting completes the proof.
\end{proof}

\subsection{The gradings of the constructed link}

\begin{lemma}\label{lem:assembly-top}
Let $\assemblydiagram,w,k$ and $r$ be as in Construction~\ref{con:assembly}, and put $\twistbox=K+\mu-1$. The top homological degree bound for the split base $\assemblybase$, the quantum degree of the degree-$4n$ part tensored with the auxiliary generators, and the crossing count are
\begin{align}
 H_{\mathrm{base}}&=32n+4K+\mu=154n+4k+r,\label{eq:Hbase}\\
 q_{\mathrm{base}}&=40n+7K+2\mu=256n+7k+2r,\label{eq:qbase}\\
 c(\assemblybase)&=48n+6K+\mu=226n+6k+r.\label{eq:cbase}
\end{align}
Let $D_0$ be obtained from $\assemblydiagram$ by replacing every twist region with $E$, retaining all routing crossings, and put $c_0=c(D_0)$. Write $\Lambda=\sum_e\lambda_e$, so $\Lambda=\twistbox\lambda$ for a common twist length $\lambda$. Define
\begin{equation}\label{eq:final-degrees}
 \begin{aligned}
 i&=H_{\mathrm{base}}+\frac{c_0-c(\assemblybase)}2+\Lambda,\\
 j&=q_{\mathrm{base}}+\frac{c_0-c(\assemblybase)}2+2\Lambda-\twistbox.
 \end{aligned}
\end{equation}
Ordinary and reduced homology vanish above degree $i$, and $2X_w=0$ on $\Kh^{i,*}(\assemblydiagram;\Z)$. With the notation of Proposition~\ref{prop:corner},
\begin{equation}\label{eq:main qoutient using S}
 \widetilde\Kh^{i,*}(\assemblydiagram,w;\Z)
 \cong (M^{\otimes4n}/\mathcal S)\{j-40n-1\}.
\end{equation}
These formulas hold with either twist length bound, \eqref{eq:length} or Lemma~\ref{lem:local-length}.
\end{lemma}

\begin{proof}
We apply Proposition~\ref{prop:monomial} to $\mathcal T$ with $H=32n$. Each auxiliary link $\Pk[|F_a|]$ contributes $4|F_a|+1$ to the homological degree and its generator contributes $7|F_a|+2$ to the quantum degree. The degree-$4n$ part of $M^{\otimes4n}$ lies in quantum degree $40n$, giving \eqref{eq:Hbase} and \eqref{eq:qbase}.
The torus and auxiliary diagrams have $48n$ and $6K+\mu$ crossings and
\[
 c(\assemblybase)-H_{\mathrm{base}}
 =16n+2K=72n+2k.
\]
Thus the common twist length used in Construction~\ref{con:assembly} satisfies \eqref{eq:length} with $L=\assemblybase$ and $H=H_{\mathrm{base}}$ (alternatively we could use the bound from \eqref{eq:local-deficit}). It follows that  $j=q_{\mathrm{base}}+\quantumshift$, so the shift in \eqref{eq:monomial-quotient} is $j-40n-1$.
\end{proof}

\section{Realization over \texorpdfstring{$\Z$}{Z} and reduced Khovanov homology}\label{sec:integral}

Section~\ref{sec:realization} identifies the reduced top row of $\assemblydiagram$ with $M^{\otimes4n}/\mathcal S$, whose part of polynomial degree $4n$ is $G_\wordset$ (Lemma~\ref{lem:assembly-top} and Proposition~\ref{prop:corner}). Ordinary homology differs from reduced homology by the image of the basepoint action $X_w$, and over $\Z$ this image need not split off. Here it does, because $2X_w=0$ on the top row, and it contributes the summands $(\Z/2)^b$ of Theorem~\ref{thm:main}. We then deduce the statements over fields.

\subsection{Splitting off the image of the basepoint action}

The quotient in Lemma~\ref{lem:reduced-top} need not split over $\Z$. We will use a sufficient condition coming from the basepoint action modulo two.

\begin{lemma}\label{lem:integral-splitting}
Let $D$ be a nonempty link diagram and $w$ be a point of $D$ away from the crossings. Assume that $D$ has top homological degree at most $h$ over $\Z$, and let $X=X_w$ act on $M=\Kh^{h,*}(D;\Z)$. If $2X=0$ on $M$, then $XM$ is a graded direct summand of $M$, and there is a (noncanonical) isomorphism
\begin{align}\label{eq:integral-splitting}
 \Kh^{h,q}(D;\Z)&\cong \widetilde\Kh^{h,q-1}(D,w;\Z)\oplus \bigl(\widetilde\Kh^{h,q+1}(D,w;\Z)\otimes\Z/2\bigr) \\
 &\cong  \widetilde\Kh^{h,q-1}(D,w;\Z)\oplus(\Z/2)^{b_q}, \notag
\end{align}
where $b_q=\dim_{\Z/2}(\widetilde\Kh^{h,q+1}(D,w;\Z)\otimes\Z/2)$.
\end{lemma}

\begin{proof}
The universal coefficient theorem \cite[Theorem~3.6.2]{Weibel} and the vanishing in homological degrees above $h$ identify
\[
 M/2M\cong\Kh^{h,*}(D;\Z/2)
\]
naturally with respect to the basepoint action $X$. Let $\overline X$ denote the induced action of $X$ on $M/2M$. Shumakovitch \cite[Sections~3.1--3.2]{Shumakovitch2014} defines a chain map $\nu$ of bidegree $(0,2)$ on $C(D;\Z/2)$ by replacing the label $x$ on one circle by $1$, summed over all circles labelled $x$. The proof of \cite[Theorem~3.2.A]{Shumakovitch2014} gives for any basepoint $w$
\begin{equation}\label{eq:shumakovitch-identity}
 \nu X_w+X_w\nu=\mathrm{id}.
\end{equation}
Put $Q=M/XM$. We have $Q/2Q=(M/2M)/\im\overline X$. Using subscripts for quantum degrees, define 
\[
 \begin{aligned}
 \phi\colon (Q/2Q)_{q+2}&\longrightarrow M_q,& [u]&\longmapsto Xu,\\
 \psi\colon M_q&\longrightarrow (Q/2Q)_{q+2},& m&\longmapsto[\nu\overline m].
 \end{aligned}
\]
The first map is well defined since $X^2=2X=0$, and its image is $(XM)_q$. By \eqref{eq:shumakovitch-identity},
\[
 \psi\phi([u])=[\nu\overline X\overline u]
 =[\overline u-\overline X\nu\overline u]=[u].
\]
Thus $\psi$ restricts to an isomorphism on $(XM)_q$, with inverse $\phi$. It follows that
\[
 M_q\longrightarrow Q_q\oplus(Q/2Q)_{q+2},\qquad
 m\longmapsto([m],\psi(m))
\]
is an isomorphism, since the first coordinate is surjective and the second is an isomorphism on the kernel of the first coordinate. By Lemma~\ref{lem:reduced-top}, $Q_q\cong\widetilde\Kh^{h,q-1}(D,w;\Z)$, giving \eqref{eq:integral-splitting}.
\end{proof}

\subsection{The main statement over \texorpdfstring{$\Z$}{Z}}
We combine the integral quotient of Lemma~\ref{lem:assembly-top} with Lemma~\ref{lem:integral-splitting} to prove Theorem~\ref{thm:realization-Z}, realizing torsion in Khovanov homology.

\begin{theorem}\label{thm:realization-Z}
For $\assemblydiagram,w$ as in Construction~\textup{\ref{con:assembly}} and $i,j$ as in \eqref{eq:final-degrees}, ordinary and reduced homology vanish above degree $i$, and
\[
 \widetilde\Kh^{i,j-1}(\assemblydiagram,w;\Z)\cong G_\wordset,
 \qquad
 \Kh^{i,j}(\assemblydiagram;\Z)\cong G_\wordset\oplus(\Z/2)^b
\]
where
\begin{equation}\label{eq:torsion-multiplicity}
 b=\dim_{\Z/2}\bigl(\widetilde\Kh^{i,j+1}(\assemblydiagram,w;\Z)\otimes\Z/2\bigr)
  =\dim_{\Z/2}\bigl((M^{\otimes4n}/\mathcal S)_{4n-1}\otimes\Z/2\bigr).
\end{equation}
The subscript $4n-1$ denotes the polynomial degree. The decomposition of $\Kh^{i,j}(\assemblydiagram;\Z)$ is in general not canonical.
We also have $2X_w=0$ on $\Kh^{i,*}(\assemblydiagram;\Z)$ and
\begin{equation}\label{eq:below-corner}
 \widetilde\Kh^{i,q}(\assemblydiagram,w;\Z)=0\quad\text{for }q<j-1,
 \qquad
 \Kh^{i,j-2}(\assemblydiagram;\Z)\cong G_\wordset\otimes\Z/2 .
\end{equation}
\end{theorem}

\begin{proof}
Lemma~\ref{lem:assembly-top} gives vanishing above $i$ and $2X_w=0$ on the ordinary row in degree $i$. By \eqref{eq:main qoutient using S}, polynomial degree $d$ of $M^{\otimes4n}/\mathcal S$ lies in quantum degree
\[
 48n-2d+j-40n-1=j-1+2(4n-d)
\]
of the top row of reduced homology. Proposition~\ref{prop:corner} identifies the group in degree $j-1$ with $G_\wordset$ and gives vanishing in quantum degrees below $j-1$.

Lemma~\ref{lem:integral-splitting} now gives the stated direct sum in degree $j$, with
\[
 (\Z/2)^b\cong\widetilde\Kh^{i,j+1}(\assemblydiagram,w;\Z)\otimes\Z/2.
\]
Quantum degree $j+1$ corresponds to polynomial degree $4n-1$, proving \eqref{eq:torsion-multiplicity}. Lemma~\ref{lem:integral-splitting} in quantum degree $j-2$ gives
\[
 \Kh^{i,j-2}(\assemblydiagram;\Z)\cong\widetilde\Kh^{i,j-3}(\assemblydiagram,w;\Z)\oplus\bigl(\widetilde\Kh^{i,j-1}(\assemblydiagram,w;\Z)\otimes\Z/2\bigr)\cong G_\wordset\otimes\Z/2,
\]
because the first summand vanishes.
\end{proof}

\begin{proposition}\label{prop:coefficients}
Let $\assemblydiagram$, $w$ and $(i,j)$ be as in Theorem~\textup{\ref{thm:realization-Z}}, and let $\F$ be a field. Then
\[
 \begin{aligned}
 \widetilde\Kh^{i,j-1}(\assemblydiagram,w;\F)&\cong G_\wordset\otimes\F,\\
 \Kh^{i,j}(\assemblydiagram;\F)&\cong G_\wordset\otimes\F
     &&\text{if }\operatorname{char}\F\ne2,\\
 \Kh^{i,j-2}(\assemblydiagram;\F)&\cong G_\wordset\otimes\F
     &&\text{if }\operatorname{char}\F=2.
 \end{aligned}
\]
\end{proposition}

\begin{proof}
By Theorem~\ref{thm:realization-Z}, both homologies
vanish above degree $i$. The universal coefficient
theorem~\cite[Theorem~3.6.2]{Weibel} therefore gives
the result by tensoring the integral formulas with
$\F$, using \eqref{eq:below-corner} in characteristic two.
\end{proof}

In characteristic $2$ the group in the bidegree $(i,j)$ itself is $(G_\wordset\otimes\F)\oplus\F^b$, where $b$ may be positive. The summand that carries $G_\wordset$ appears a second time two quantum degrees lower, as the image of $X_w$, and there it appears alone.

\begin{corollary}\label{cor:odd}
Let $G$ be a finite abelian group. There are a link diagram $L$ and a bidegree $(i,j)$ with
\[
 \Kh^{i,j}(L;\Z)\cong G\oplus(\Z/2)^b,
 \qquad
 \Kh^{i,j}(L;\Q)=0,
 \qquad
 \Kh^{i,j}(L;\F_p)\cong G\otimes\F_p
\]
for every odd prime $p$. In characteristic two,
\[
 \Kh^{i,j}(L;\Z/2)\cong(G\otimes\Z/2)\oplus(\Z/2)^b.
\]
\end{corollary}

Theorem~\ref{thm:intro-realization} follows from Theorem~\ref{thm:realization-Z}, since Lemma~\ref{lem:routing} constructs the diagram in polynomial time and~\eqref{eq:final-degrees} computes the bidegree in the same time bound.

For finite $G$, applying Theorem~\ref{thm:realization-Z} and Proposition~\ref{prop:coefficients} to the words of Lemma~\ref{lem:word-existence} gives Corollary~\ref{cor:odd}. After inverting $2$, the additional summands vanish. Thus every finitely generated $\R$-module occurs in ordinary Khovanov homology with coefficients in $\R$.

To prove Theorem~\ref{thm:main} we still need to control the crossing number and to remove the extra summands of order two when $G$ has odd order. We do both in the next section.

\section{Prescribing abelian groups and the growth of torsion}\label{sec:torsion-growth}

\tikzset{
  s9site/.style={circle,draw,fill=white,inner sep=0pt,minimum size=2.2mm},
  s9on/.style={s9site,fill=black},
  s9free/.style={s9site,draw=black!35},
  s9bar/.style={draw,rounded corners=1.5pt,fill=black!8}
}

Theorem~\ref{thm:realization-Z} realizes every group $G_\wordset$
in reduced Khovanov homology. To control the number of crossings,
we need to control the supports of the words. For example, in
Lemma~\ref{lem:rows} the relation $x_1+x_2=0$ gives the word
$(+,+,0,\ldots,0)$ of length $n$. Each $0$ contributes a factor to the word
monomial, so the corresponding auxiliary link has attachments
at all $n$ sites.

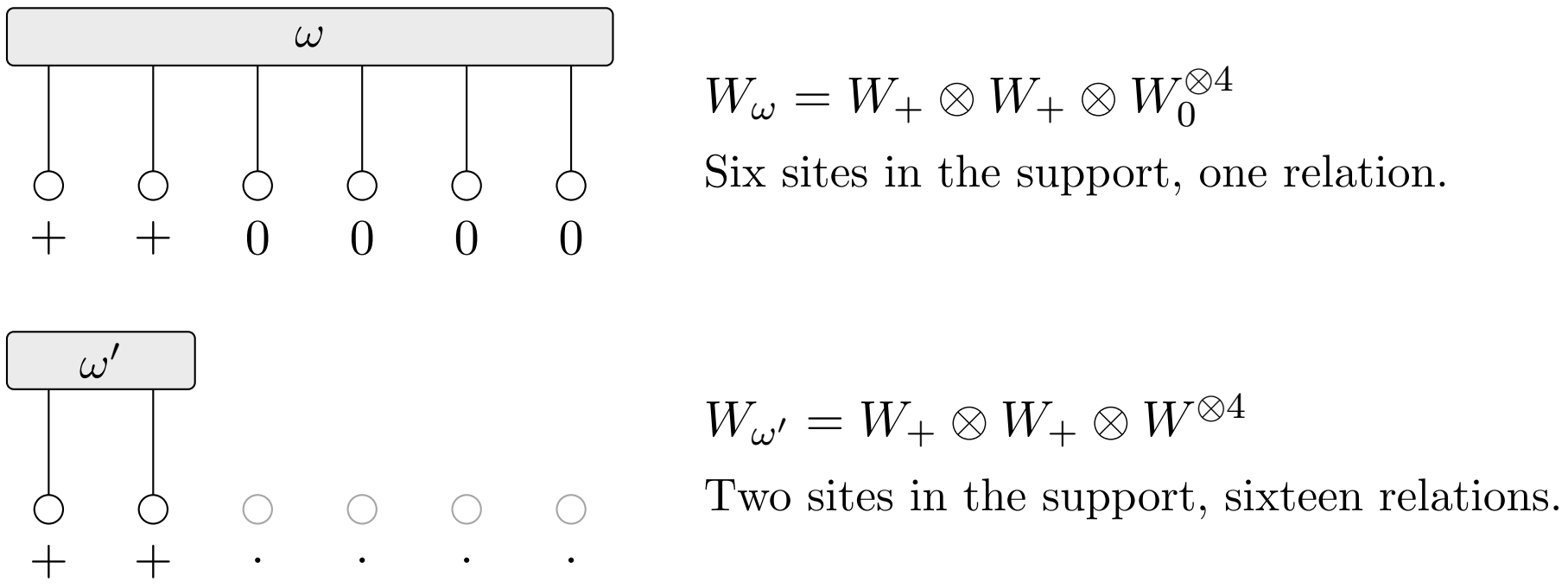
\begin{figure}[ht]
\centering
\begin{tikzpicture}[x=8mm,y=8mm]
  \draw[s9bar] (-.4,1.15) rectangle (5.4,1.7);
  \node[font=\small] at (2.5,1.425) {$\omega$};
  \draw[s9bar] (-.4,-1.95) rectangle (1.4,-1.4);
  \node[font=\small] at (.5,-1.675) {$\omega'$};
  \foreach \j/\letter in {0/+,1/+,2/0,3/0,4/0,5/0}{
    \draw (\j,1.15) -- (\j,.12);
    \node[s9site] at (\j,0) {};
    \node at (\j,-.5) {$\letter$};
  }
  \foreach \j in {0,1}{
    \draw (\j,-1.95) -- (\j,-2.98);
    \node[s9site] at (\j,-3.1) {};
    \node at (\j,-3.6) {$+$};
  }
  \foreach \j in {2,...,5}{
    \node[s9free] at (\j,-3.1) {};
    \node at (\j,-3.6) {$\cdot$};
  }
  \node[anchor=west] at (6.1,.85)
    {$W_\omega=W_+\otimes W_+\otimes W_0^{\otimes 4}$};
  \node[anchor=west,font=\small] at (6.1,.1)
    {Six sites in the support, one relation.};
  \node[anchor=west] at (6.1,-2.25)
    {$W_{\omega'}=W_+\otimes W_+\otimes W^{\otimes 4}$};
  \node[anchor=west,font=\small] at (6.1,-3)
    {Two sites in the support, sixteen relations.};
\end{tikzpicture}
\caption{The lines below each bar indicate the support of the word.
A dot leaves the corresponding tensor factor unrestricted.}
\label{fig:dots}
\end{figure}

A dot in a word contributes no factor. However, replacing the $0$'s by dots 
changes the product row. For the word $(+,+,0,0,0,0)$, the row has rank one. For the word $(+,+,\cdot,\cdot,\cdot,\cdot)$ the row has rank sixteen, since
the first two factors are tensored with each of the $2^4$ basis
tensors of the last four sites.  Figure~\ref{fig:dots} illustrates the difference between
the two words.

Both the small support and the large rank of the
second word will be important for what follows. By keeping the support of each word in a short
interval and bounding the number of supports meeting each site,
we obtain a linear bound on the number of crossings. At the
same time, a short list of words can impose exponentially many
relations. This is how we obtain the doubly exponential torsion
in Theorem~\ref{thm:sharp-growth}.

\subsection{Local presentations}\label{sec:local-words}\label{sec:tapes}

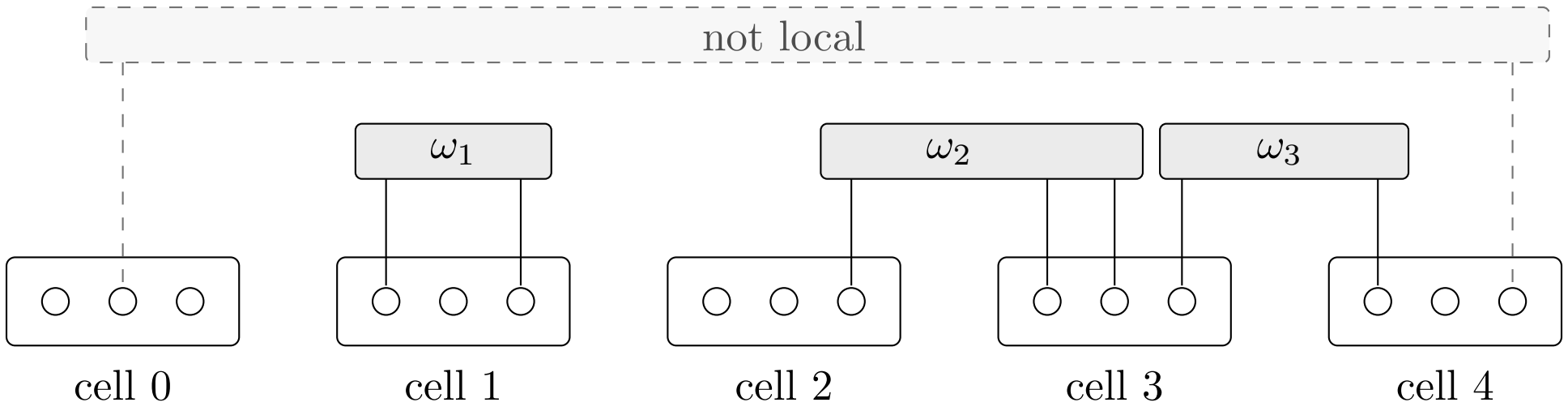
\begin{figure}[ht]
\centering
\begin{tikzpicture}[x=1cm,y=1cm]
  \draw[s9bar,dashed,draw=black!55,fill=black!3] (-.3,1.95) rectangle (11.65,2.4);
  \node[font=\small,text=black!70] at (5.4,2.17) {not local};
  \draw[dashed,black!55] (0,1.95) -- (0,.13);
  \draw[dashed,black!55] (11.35,1.95) -- (11.35,.13);
  \foreach \c in {0,...,4}{
    \draw[rounded corners=2pt] ({2.7*\c-.95},-.36) rectangle ({2.7*\c+.95},.36);
    \node[font=\small] at ({2.7*\c},-.68) {cell $\c$};
  }
  \draw[s9bar] (1.9,1.0) rectangle (3.5,1.45);
  \node[font=\small] at (2.7,1.22) {$\omega_1$};
  \draw (2.15,1.0) -- (2.15,.13);
  \draw (3.25,1.0) -- (3.25,.13);
  \draw[s9bar] (5.7,1.0) rectangle (8.33,1.45);
  \node[font=\small] at (6.75,1.22) {$\omega_2$};
  \draw (5.95,1.0) -- (5.95,.13);
  \draw (7.55,1.0) -- (7.55,.13);
  \draw (8.1,1.0) -- (8.1,.13);
  \draw[s9bar] (8.47,1.0) rectangle (10.5,1.45);
  \node[font=\small] at (9.45,1.22) {$\omega_3$};
  \draw (8.65,1.0) -- (8.65,.13);
  \draw (10.25,1.0) -- (10.25,.13);
  \foreach \c in {0,...,4}{
    \foreach \s in {-.55,0,.55}{
      \node[s9site] at ({2.7*\c+\s},0) {};
    }
  }
\end{tikzpicture}
\caption{Fifteen sites in five cells. The words $\omega_1,\omega_2$
and $\omega_3$ are local. The dashed bar represents a word whose
support meets cells $0$ and $4$.}
\label{fig:cells}
\end{figure}

Recall that a \emph{site} is one tensor factor of $W^{\otimes n}$.
Permuting the sites and the corresponding letters of every word
gives an isomorphic presentation. We choose an order and divide
the sites into $\nu$ nonempty blocks of consecutive sites, called
\emph{cells}, numbered $0,\ldots,\nu-1$ from left to right.
A word is \emph{local} if its support lies in one cell or two
consecutive cells (see Figure~\ref{fig:cells} for an example).

To describe generators of $G_\wordset$ (of Section~\ref{sec:arithmetic}), think of the cells as forming a tape with a head at one position, as in~\cite{AGIK}. Each cell stores a
value $a$ and the head also carries a state $q$. The finite sets of allowed
values and states may depend on the cell.
For a cell storing $a$, we use the symbols
\[
       L_a,\qquad H_{q,a},\qquad R_a
\]
depending on whether the cell lies to the left of the head, contains the head, or lies to the right of the head, respectively. We call $L_a, H_{q,a}, R_a$ \emph{cell symbols}. A string of cell symbols is \emph{legal}
if, suppressing subscripts, it has the form
\[
                  L\cdots L\,H\,R\cdots R.
\]
The string of $L$'s or the string of $R$'s (or both) may be
empty. We take one generator of our presentation for each legal string.
 
\begin{example}[Two cells]\label{ex:two-cells}
Suppose each of two cells admits a single value and the head
has a single state. The only legal strings are $x=HR$ and $y=LH$.
Give each cell three sites, ordered $L,H,R$. We identify
the cell symbols with the following basis tensors of
$W^{\otimes 3}$:
\[
 L=e_1\otimes e_0\otimes e_0,\qquad
 H=e_0\otimes e_1\otimes e_0,\qquad
 R=e_0\otimes e_0\otimes e_1.
\]
We write tensor products of cell symbols by juxtaposition,
so that $x=HR$ and $y=LH$ are basis tensors of $W^{\otimes 6}$.
In a word, we use a vertical bar to separate the cells.

For the word $(+,+,0\mid 0,+,+)$ we expand the generator of
the product row and keep only the terms with one $e_1$ in
each cell. This gives
\[
 (L+H)(H+R)=LH+LR+HH+HR.
\]
Of these, only $LH$ and $HR$ are legal. Thus, after we quotient
out all basis tensors except $x$ and $y$, this word imposes
$x+y=0$.
To impose $x-y=0$ as well, we give the second cell a fourth
site corresponding to a new head symbol $H^-$. This gives one
more legal string $y^-=LH^-$. With the sites of the second cell
ordered $L,H,R,H^-$, the following words impose the indicated
relations on the three legal strings.
\[
\begin{array}{c@{\qquad}l}
 (+,+,0\mid 0,+,+,0) & x+y=0,\\
 (\cdot,\cdot,\cdot\mid 0,+,0,+) & y+y^-=0,\\
 (+,+,0\mid 0,0,+,+) & x+y^-=0.
\end{array}
\]
We have extended the first word by a zero. A dot at the new
site would also impose $y^-=0$.

We recover the presentation of $\Z/2$ from
Section~\ref{sec:arithmetic}. Indeed, the second relation gives
$y^-=-y$, so the third gives $x-y=0$. Together with $x+y=0$
this leaves one generator $x$ with the single relation $2x=0$.
\end{example}

The following lemma carries out this construction in general.

\begin{lemma}\label{lem:local-relations}
Let $\mathcal L$ be the set of legal strings and write
$\Z[\mathcal L]$ for the free abelian group on $\mathcal L$.
Prescribe a finite list of relations of the following two types
with integer coefficients. We display only the cells involved
in each relation and impose it for every compatible choice of
symbols in the remaining cells, with the same choice in every term.
\begin{enumerate}[label=\textup{(\roman*)}]
\item\label{item:single-cell} A single-cell relation of the form
\[
 \sum_{j} c_j\, H_{q_j, a_j} = 0 \qquad (c_j \in \Z)
\]
at cell $i$.
\item\label{item:two-cell} A two-cell relation of the form
\[
 \sum_{j} m_j\, H_{q_j, a_j} R_b + \sum_{k} m'_k\, L_c H_{q'_k, d_k} = 0
 \qquad (m_j, m'_k \in \Z)
\]
at cells $i$ and $i+1$, with $R_b$ and $L_c$ fixed in each
relation. Either sum may be empty.
\end{enumerate}
Let $J\subseteq\Z[\mathcal L]$ be the subgroup generated by
these relations. There is a set of words $\wordset$ with
\[
                 G_\wordset\cong\Z[\mathcal L]/J.
\]
All words can be chosen local. If the numbers of symbols and
prescribed relations per cell and the absolute values of the
coefficients are bounded, so are the number of sites per cell
and the number of words whose support meets each cell.
\end{lemma}
\begin{proof}
Let $\mathcal A_i=\mathcal A_i^L\sqcup\mathcal A_i^H\sqcup
\mathcal A_i^R$ be the set of symbols at cell $i$, partitioned into its $L$-, $H$-, and $R$-symbols, respectively. 
To handle integer coefficients other than $1$, we enlarge each $\mathcal A_i^H$ to $\widetilde{\mathcal A}_i^H$ by adjoining finitely many auxiliary head symbols (specified in Step~2), yielding enlarged alphabets $\widetilde{\mathcal A}_i=\mathcal A_i^L\sqcup\widetilde{\mathcal A}_i^H\sqcup\mathcal A_i^R$ and a corresponding enlarged set $\widetilde{\mathcal L}$ of legal strings.

Assign one site to each pair $(i,x)$ with
$x\in\widetilde{\mathcal A}_i$. A basis tensor of $W^{\otimes n}$
is specified by the subsets $U_i\subseteq\widetilde{\mathcal A}_i$
of sites carrying $e_1$ in each cell. In what follows, every word is understood to have dots
at all sites not explicitly specified.

\smallskip
\noindent\emph{Step 1. Legal strings.}
For each cell $i$, add to $\wordset$ the word with $0$ at every site of
$\widetilde{\mathcal A}_i$, and for each pair of distinct sites in $\widetilde{\mathcal A}_i$, add
the word with $1$ at both. As in Lemma~\ref{lem:rows}, these
words kill precisely the basis tensors with $U_i=\emptyset$
or $|U_i|\ge 2$. What survives in the quotient are strings of cell symbols in $\prod_i \widetilde{\mathcal A}_i$.

For each pair of symbols $(x,y)\in\widetilde{\mathcal A}_i\times\widetilde{\mathcal A}_{i+1}$ in consecutive cells of one of the types
\[
              LR,\qquad HL,\qquad HH,\qquad RL,\qquad RH,
\]
add to $\wordset$ the word with $1$ at the two sites involved. 
Similarly, we exclude every $R$-symbol in the first cell and
every $L$-symbol in the last. The allowed adjacent pairs are
$LL,LH,HR,RR$. Together with the restrictions at the two ends,
these give precisely the legal strings in $\widetilde{\mathcal L}$.
Since the product rows used so far are spanned by individual
basis tensors, the quotient is $\Z[\widetilde{\mathcal L}]$.

\smallskip
\noindent\emph{Step 2. Signed copies of head symbols.}
As in Example~\ref{ex:two-cells}, we give a new head symbol
$H^-$ its own site in the same cell as $H$. We put $+$ at
the sites of $H$ and $H^-$, $0$ at all other sites of this
cell and dots elsewhere. By Step~1 the resulting word imposes
\[
                   uHv+uH^-v=0
\]
for every string $u$ of $L$-symbols in the preceding cells
and every string $v$ of $R$-symbols in the following cells.
We call $H^-$ a \emph{negative copy} of $H$. A negative copy
of $H^-$ is a \emph{positive copy} of $H$.

In each prescribed relation we discard terms with coefficient
zero and leave those with coefficient one unchanged. For $c<0$
we replace $cH$ by the sum of $|c|$ distinct negative copies
of $H$. For $c>1$ we replace $cH$ by the sum of $H$ and $c-1$
distinct positive copies, obtained by taking negative copies
of a single $H^-$. We include the defining word for each copy.
In a relation of type~\ref{item:two-cell} we leave the neighboring
symbol $R_b$ or $L_c$ unchanged. Each prescribed relation is now
a sum of terms with coefficient one, with distinct head symbols
in each cell. At this stage we have imposed only the defining
relations for the copies on $\Z[\widetilde{\mathcal L}]$.
Eliminating the auxiliary generators therefore leaves
$\Z[\mathcal L]$.

\smallskip
\noindent\emph{Step 3. The prescribed relations.}
For a type~\ref{item:single-cell} relation $\sum_j H_j=0$ at cell $i$, put $+$ at the
sites of the $H_j\in\widetilde{\mathcal A}_i^H$ and $0$ at the remaining sites of $\widetilde{\mathcal A}_i$.
Expanding and retaining the terms with $|U_i|=1$ gives
$\sum_j uH_jv=0$ for every $u,v$ as in Step~2.

For a type~\ref{item:two-cell} relation $\sum_j H_jR_b+\sum_k L_cH'_k=0$ at cells $i$ and $i+1$,
put $+$ at the sites of all the symbols occurring in the relation
and $0$ at the other sites of $\widetilde{\mathcal A}_i$ and $\widetilde{\mathcal A}_{i+1}$. When both sums are
nonempty, retaining one $e_1$ in each cell gives
\[
       \Bigl(L_c+\sum_j H_j\Bigr)
       \Bigl(R_b+\sum_k H'_k\Bigr).
\]
The terms of types $LR$ and $HH$ vanish by Step~1. Since $R_b$
and $L_c$ are fixed, what remains is exactly
$\sum_j H_jR_b+\sum_k L_cH'_k$. If one sum is empty, the
product gives the other sum directly. The dots impose these
relations for every compatible choice of the other symbols.

Eliminating the auxiliary generators as in Step~2 identifies these sums with the prescribed relations generating $J$, proving $G_\wordset\cong\Z[\mathcal L]/J$. With bounded alphabets $|\mathcal A_i|$,
there are boundedly many distinct terms in a local relation.
The coefficient bound and the bound on the number of prescribed
relations meeting cell $i$ therefore bound the number of auxiliary
symbols in $\widetilde{\mathcal A}_i^H$, and hence $|\widetilde{\mathcal A}_i|$. Each step uses only boundedly many words per cell.
\end{proof}

Locality also controls the number of crossings in the diagram.
In Section~\ref{sec:complexity} we will need to bound
the number of strands met by a vertical line as it sweeps
across the diagram. The events of the sweep are the crossings
and the local extrema of the horizontal coordinate.
We call a position of the line away from these events a
\emph{regular cut}.

\begin{lemma}[Drawing local presentations]\label{lem:local-drawing}
Let $\wordset$ be a finite set of words on $n$ sites, and let the sites be divided into $\nu$ nonempty cells numbered $0,\ldots,\nu-1$. Fix constants $C_1, C_2 \ge 1$ and suppose that
\begin{enumerate}[label=\textup{(\alph*)}]
\item each cell contains at most $C_1$ sites;
\item each word $\omega \in \wordset$ is local;
\item for each cell, at most $C_2$ words in $\wordset$ have support meeting that cell.
\end{enumerate}
Then, with constants depending only on $C_1$ and $C_2$, the diagram $\assemblydiagram$ of Construction~\ref{con:assembly} can be drawn with the following properties:
\begin{enumerate}[label=\textup{(\roman*)}]
\item Using the local twist-length bound~\eqref{eq:local-deficit}, we may choose a common even twist length $\lambda = O(1)$ (independent of $\nu$), yielding a diagram with $O(\nu)$ crossings.
\item A sweep of the diagram by vertical lines meets $O(1)$ strands at every regular cut. This bound on the number of strands remains valid for any choice of even twist lengths in the boxes (including the global choice in step~4 of Construction~\ref{con:assembly}).
\item Writing $\Lambda$ for the sum of the twist lengths across all twist boxes, both the diagram and its vertical sweep can be computed in time polynomial in $\nu + \Lambda$, with $O(\nu + \Lambda)$ sweep events.
\end{enumerate}
\end{lemma}

\begin{proof}
Assign each copy of $T(4,4)$ and each auxiliary link for a frame
monomial to the cell of its site. Assign the auxiliary link for a
word to the first cell meeting its support. Order the auxiliary
links by their assigned cells. Each cell contains at least one
site and hence has auxiliary links for its frame monomials.
Thus successive links in the outer chain lie in the same cell
or in neighboring cells. The same holds for the two links of
each internal attachment by locality.

Choose disjoint intervals on the horizontal axis in cell order.
In the drawing of Lemma~\ref{lem:routing} place the rectangles
for the pieces assigned to each cell over its interval.
A frame monomial has at most four factors and a word monomial
uses at most two factors at each of at most $2C_1$ sites.
Thus $\ell\le4C_1$ for every $\Pk[\ell]$. Each cell has at most
$C_1$ sites and meets the supports of at most $C_2$ words,
so only boundedly many pieces and attachment arcs lie over
each interval.

Fix a twist box $e$. As in the proof of Lemma~\ref{lem:routing},
each of its two fingers runs vertically from its attachment arc
and then horizontally to the box. The vertical part meets the
split base only in its starting rectangle, which has boundedly
many segments. The horizontal part lies above the split base
between the two attachment arcs. Thus the fingers of two boxes
can cross only if both boxes have an attachment arc over a
common cell interval. There are boundedly many such boxes for
$e$, and the paths for two boxes meet at most twice. This bounds
the number $\rho_e$ of routing crossings involving the fingers
of $e$, and hence $\rho$, independently of $\nu$.

For each piece the number of crossings in the chosen drawing
minus our upper bound on its homological degree is
\[
 12-8=4\quad\text{for }T(4,4),\qquad
 (6\ell+1)-(4\ell+1)=2\ell\quad\text{for }\Pk[\ell]
\]
by Lemma~\ref{lem:torus} and Proposition~\ref{prop:cyclic}.
The fingers of $e$ enter only the two rectangles containing
their attachment arcs, so these are the only pieces contributing
to the sum in~\eqref{eq:local-deficit}. Let $\Delta$ be the
maximum over the boxes of the sum of the two differences above.
We may use the least even integer
\[
 \lambda\ge 2+\frac{\rho}{2}+\Delta.
\]
Both $\Delta$ and $\rho$ are bounded independently of $\nu$, so the $O(\nu)$ boxes together with their fingers add only $O(\nu)$ crossings. This proves~\textup{(i)}.

Draw the two strands of each twist braid monotonically from left
to right. Perturb the rest of the drawing slightly so that no
segment is vertical and all events occur at distinct horizontal
coordinates. A regular cut over a cell interval can meet only the
pieces assigned to that cell and the boxes and fingers with an
attachment arc there. A cut in a gap meets only boxes and fingers
joining the two neighboring cells. In either case the cut meets
boundedly many segments outside the boxes and at most two strands
in each of boundedly many boxes, regardless of the twist lengths.
This proves~\textup{(ii)}.

There are $O(\nu)$ events outside the boxes and $\Lambda$ crossings
inside them. Using the coordinates of Lemma~\ref{lem:routing},
we can draw the diagram and sort the events by horizontal
coordinate in time polynomial in $\nu+\Lambda$, proving~\textup{(iii)}.
\end{proof}

We can now work directly with presentations on legal strings.
Under the bounds of Lemma~\ref{lem:local-relations}, a presentation
on $\nu$ cells gives a diagram with $O(\nu)$ crossings by
Lemma~\ref{lem:local-drawing}. Theorem~\ref{thm:realization-Z}
identifies the presented group with the reduced homology in the
specified bidegree.

\subsection{Binary multiplication and the proof of Theorem~\ref{thm:main}}\label{sec:multiplication}

We first use cells with just one possible value each. A legal
string is then determined by the position and state of its head.
We allow two head states, $u$ and $a$, and write $u_r$ and $a_r$
for the generators corresponding to the legal strings with
the head at cell $r$ in the indicated state.

To present $\Z/m$ we form successive multiples of a generator
$u$ by reading the binary digits of $m$ from left to right. 
Each digit doubles the previous multiple and adds $u$ if the
digit is $1$. To carry this out using local relations, we need
a representative of $u$ at each cell. We therefore impose
$u_{r+1}=u_r$ and write $u$ for their common image in the
quotient. The generators $a_r$ record the successive multiples
of $u$. For $13=(1101)_2$ this gives
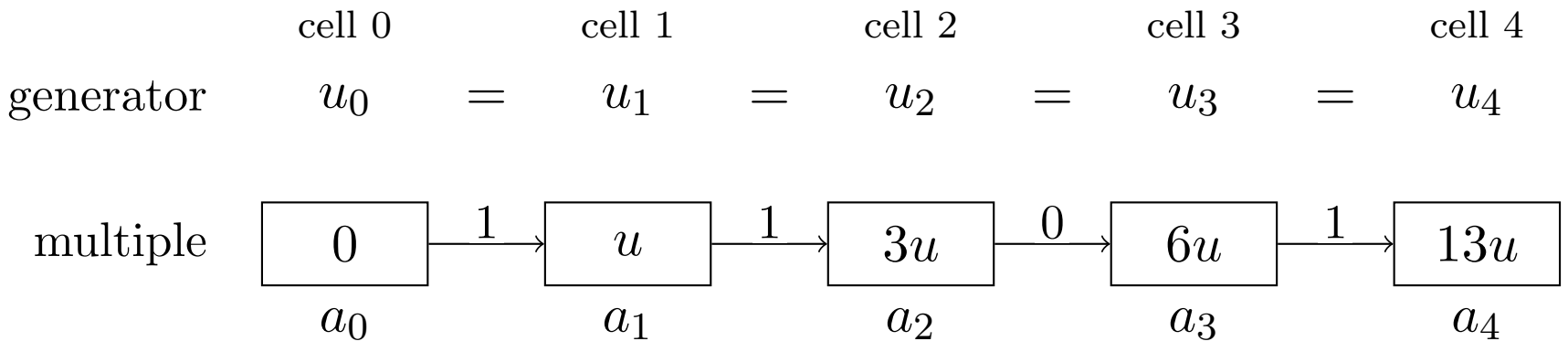
\[
\begin{tikzpicture}[x=2.05cm,y=1cm,baseline=(current bounding box.center),
  digit/.style={font=\small,inner sep=1pt,fill=white},
  val/.style={draw,minimum width=12mm,minimum height=6mm,
              inner sep=1pt}]
  \node[anchor=east,font=\small] at (-.42,0) {generator};
  \node[anchor=east,font=\small] at (-.42,-1.04) {multiple};
  \foreach \sNineIndex/\sNineValue in {0/0,1/u,2/3u,3/6u,4/13u}{
    \node (u\sNineIndex) at (\sNineIndex,0) {$u_{\sNineIndex}$};
    \node[val] (a\sNineIndex) at (\sNineIndex,-1.04) {$\sNineValue$};
    \node at (\sNineIndex,-1.62) {$a_{\sNineIndex}$};
    \node[font=\scriptsize] at (\sNineIndex,.55) {cell $\sNineIndex$};
  }
  \foreach \sNineFirst/\sNineNext/\sNineBit in {0/1/1,1/2/1,2/3/0,3/4/1}{
    \path (u\sNineFirst) -- node {$=$} (u\sNineNext);
    \draw[->] (a\sNineFirst) -- node[above,digit] {$\sNineBit$} (a\sNineNext);
  }
\end{tikzpicture}
\]

\begin{lemma}\label{lem:rows-general}
Let $G\cong\Z^s\oplus\bigoplus_{j=1}^t\Z/m_j$ with $m_j\ge 2$, and put $N=1+s+\sum_{j=1}^t\log_2 m_j$. There is a presentation $G_\wordset\cong G$ on $O(N)$ cells satisfying the hypotheses of Lemma~\textup{\ref{lem:local-drawing}} with constants independent of $G$.
\end{lemma}
\begin{proof}
If $G=0$, take a single cell with one head symbol $H$ and impose the type~\ref{item:single-cell} relation $H=0$ of Lemma~\ref{lem:local-relations}. Assume now that $G\neq 0$.

Write $m=(b_0b_1\cdots b_{\ell-1})_2$ in binary, with $\ell=\lfloor\log_2 m\rfloor+1$ and $b_0=1$.
Take $\ell+1$ cells numbered $0,\ldots,\ell$, each with a single value and two
head states $u$ and $a$. The legal strings are
\[
 u_r=L^rH_uR^{\ell-r},\qquad
 a_r=L^rH_aR^{\ell-r}\qquad(0\le r\le\ell).
\]
Impose the relations
\begin{equation}\label{eq:binary-multiply}
 a_0=0,\qquad u_{r+1}=u_r,\qquad
 a_{r+1}=2a_r+b_ru_r\qquad(0\le r<\ell).
\end{equation}
The first relation has type~\ref{item:single-cell} in
Lemma~\ref{lem:local-relations} and the others have
type~\ref{item:two-cell}. 
For example, writing the last relation in terms of the
cell symbols at positions $r$ and $r+1$ gives
\[
                 LH_a-2H_aR-b_rH_uR=0.
\]
Here $LH_a$ represents $a_{r+1}$, while $H_aR$ and
$H_uR$ represent $a_r$ and $u_r$, respectively.
By induction on $r$, $u_r=u_0$ and $a_r$ is the multiple of
$u_0$ given by the first $r$ digits of $m$. In particular,
$a_\ell=mu_0$. Eliminating the $a_r$ and the $u_r$ with $r>0$
leaves a free group on $u_0$. We call the presentation
\eqref{eq:binary-multiply} the \emph{multiplier} for $m$.
Adding the single-cell (type~\ref{item:single-cell}) relation $a_\ell=0$ presents $\Z/m$.

For general $G\cong\Z^s\oplus\bigoplus_{j=1}^t\Z/m_j$, concatenate the blocks of cells for the cyclic summands $\Z/m_1,\dots,\Z/m_t$ into a single line, and append $s$ additional cells, each with a single value, one head state, and no relations. We use a single head for the entire line. Because every cell has only one $L$-symbol and one $R$-symbol, a legal string is uniquely determined by the position and state of the head. Partitioning the legal strings according to which block (or appended cell) contains the head therefore writes the set of generators as a disjoint union: one set of generators for each $\Z/m_j$, plus one generator for each of the $s$ appended cells. Since each prescribed relation for $\Z/m_j$ involves only legal strings whose head lies in the $j$-th block, the presentation splits as the direct sum $\Z^s\oplus\bigoplus_{j=1}^t\Z/m_j\cong G$.

The number of cells is
$s+\sum_{j=1}^t(\lfloor\log_2m_j\rfloor+2)=O(N)$.
Each cell has at most four symbols and occurs in at most four
prescribed relations, with coefficients of absolute value at most
two. Lemma~\ref{lem:local-relations} gives the result.
\end{proof}

Applying Lemma~\ref{lem:local-drawing} and
Theorem~\ref{thm:realization-Z} to the cyclic case gives
Corollary~\ref{cor:all-orders}.

We will also use two independent presentations on disjoint sets
of sites. Each now has its own head, so a generator is a
\emph{pair} of legal strings, one from each presentation.
This gives the tensor product.

\begin{lemma}\label{lem:disjoint}
Let $\wordset$ and $\wordset'$ be finite sets of words of lengths $n$ and $n'$, all with nonempty support. Let $\wordset\sqcup\wordset'$ be the set of words of length $n+n'$ obtained by extending the words of $\wordset$ by dots on the last $n'$ sites and the words of $\wordset'$ by dots on the first $n$ sites. Then
\[
 G_{\wordset\sqcup\wordset'}\cong G_\wordset\otimes G_{\wordset'}.
\]
\end{lemma}

\begin{proof}
Let $P$ and $P'$ be the sums of the respective product rows in
$W^{\otimes n}$ and $W^{\otimes n'}$. Extending the words by dots
gives the subgroup
\[
 P\otimes W^{\otimes n'}+W^{\otimes n}\otimes P'
 \ \subseteq\ W^{\otimes n}\otimes W^{\otimes n'}.
\]
The quotient is $(W^{\otimes n}/P)\otimes(W^{\otimes n'}/P')$
by right exactness.
\end{proof}

By~\eqref{eq:torsion-multiplicity}, the extra summands of order
two in Theorem~\ref{thm:realization-Z} come from polynomial
degree $4n-1$ of $M^{\otimes 4n}/\mathcal S$. For $G$ of odd
order a tensor product allows us to make this graded piece
vanish modulo two while preserving $G$ in the top degree.

\begin{corollary}[Odd order]\label{cor:torsion-odd-exact}
For a finite abelian group $G$ of odd order the conclusions
of Theorem~\textup{\ref{thm:main}} hold with $b=0$.
If $G$ is cyclic and has a word presentation on $\nu$ cells
satisfying the hypotheses of Lemma~\textup{\ref{lem:local-drawing}},
we can achieve this with $O(\nu)$ crossings, with the constant
depending only on $C_1,C_2$.
\end{corollary}

\begin{proof}
Let $e$ be the exponent of $G$, that is, the least positive
integer annihilating $G$, and put $G'=\Z/e$. Use word presentations
of $G$ and $G'$ on disjoint sets of sites. By
Lemma~\ref{lem:disjoint}, the resulting group is
$G\otimes G'\cong G/eG\cong G$.

Let $Q_G$ and $Q_{G'}$ be the graded quotients of the form $M^{\otimes 4n}/\mathcal S$ from Proposition~\ref{prop:corner} associated to the word presentations of $G$ and $G'$, respectively. Write $a_G$ and $a_{G'}$ for four times the respective numbers of sites, so $(Q_G)_{a_G}\cong G$ and $(Q_{G'})_{a_{G'}}\cong G'$ and all higher pieces vanish. Because the two word presentations use disjoint sites, each monomial acts on just one set of factors. The same quotient calculation as in Lemma~\ref{lem:disjoint} gives the graded tensor product $Q_G\otimes Q_{G'}$. In degree $a_G+a_{G'}-1$ we have
\[
(Q_G\otimes Q_{G'})_{a_G+a_{G'}-1}
= \bigl((Q_G)_{a_G-1}\otimes G'\bigr)
\oplus
\bigl(G\otimes (Q_{G'})_{a_{G'}-1}\bigr).
\]
 As $G$ and $G'$ have odd order the multiplication by $2$ is invertible on $G$ and $G'$. Therefore both summands in the above equation vanish upon tensoring with $\Z/2$. Hence $b=0$ by~\eqref{eq:torsion-multiplicity}.

For general $G$, use Lemma~\ref{lem:rows-general} for both
groups. Since $e\le |G|$, the second presentation also has
$O(N)$ cells. This includes $G=0$, for which $e=1$.
If $G$ is cyclic, $G'\cong G$, so we may simply use two copies
of the given presentation. In either case placing the cells of
the two presentations side by side preserves the bounds
of Lemma~\ref{lem:local-drawing}. Theorem~\ref{thm:realization-Z}
now gives the stated conclusions.
\end{proof}

\begin{proof}[Proof of Theorem~\ref{thm:main}]
Lemmas~\ref{lem:rows-general} and~\ref{lem:local-drawing} give a
diagram with $O(N)$ crossings. By Theorem~\ref{thm:realization-Z}
its reduced group in bidegree $(i,j-1)$ is $G$ and its ordinary
group in $(i,j)$ is $G\oplus(\Z/2)^b$. Both homologies vanish
above homological degree $i$. For $G$ of odd order apply
Corollary~\ref{cor:torsion-odd-exact}.
\end{proof}

\subsection{A binary counter and the growth of torsion}\label{sec:counter}

In the multiplier~\eqref{eq:binary-multiply} from Lemma~\ref{lem:rows-general}, the binary digits of $m$ determined the coefficients in the relations. We now use the cell values to store the binary
digits of the \emph{index} of a generator. Put $U=2^k$, $k\ge1$.
For the lower bound in Theorem~\ref{thm:sharp-growth} we want
the presentation
\begin{equation}\label{eq:double-chain}
 h_{x+1}=2h_x\quad(0\le x<U-1),\qquad 2h_{U-1}=0.
\end{equation}
It presents $\Z/2^U$, generated by $h_0$. Writing $x = \sum_{i=0}^{k-1} x_i 2^i$ in binary ($x_i \in \{0,1\}$), we depict the case $k=2$, with the least significant bit $x_0$ written first. An arrow labelled $\times c$ from $h$ to $h'$ represents the relation
$h'=ch$.
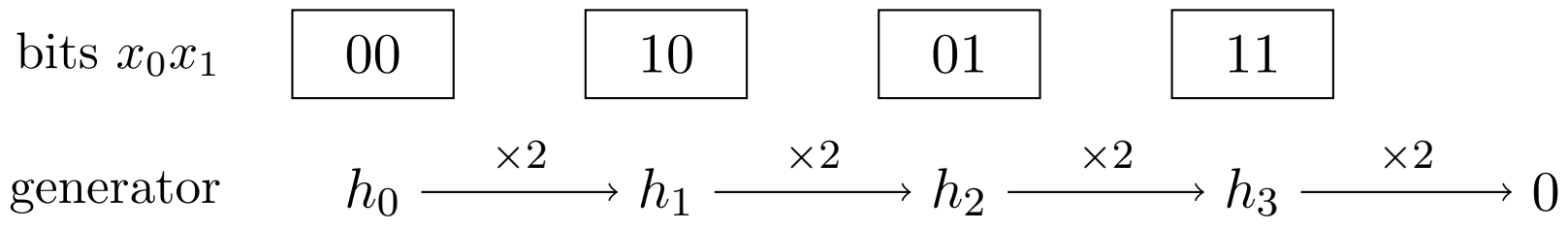
\[
\begin{tikzpicture}[x=1cm,y=1cm,baseline=(current bounding box.center),
  entry/.style={draw,minimum width=11mm,minimum height=6mm,inner sep=1pt}]
  \node[anchor=east,font=\small] at (-.9,0) {bits $x_0x_1$};
  \node[anchor=east,font=\small] at (-.9,-.94) {generator};
  \node[entry] at (0,0) {$00$};
  \node[entry] at (2,0) {$10$};
  \node[entry] at (4,0) {$01$};
  \node[entry] at (6,0) {$11$};
  \node (h0) at (0,-.94) {$h_0$};
  \node (h1) at (2,-.94) {$h_1$};
  \node (h2) at (4,-.94) {$h_2$};
  \node (h3) at (6,-.94) {$h_3$};
  \node (h4) at (8,-.94) {$0$};
  \draw[->] (h0) -- node[above] {$\scriptstyle\times 2$} (h1);
  \draw[->] (h1) -- node[above] {$\scriptstyle\times 2$} (h2);
  \draw[->] (h2) -- node[above] {$\scriptstyle\times 2$} (h3);
  \draw[->] (h3) -- node[above] {$\scriptstyle\times 2$} (h4);
\end{tikzpicture}
\]
Thus $16h_0=0$. To realize~\eqref{eq:double-chain} via Lemma~\ref{lem:local-relations}, we store the binary digits of $x$ in the cells of a tape. Because adding $1$ to $x$ can trigger a carry that flips all $k$ bits (and hence changes all $k$ cells at once), the relation $h_{x+1}=2h_x$ cannot be naively imposed as a local relation. Instead, we first implement the increment $x\mapsto x+1$ by a sequence of local relations (Lemma~\ref{lem:binary-counter}), and then impose the factor of two at cell~$0$ (encoding $h_{x+1} = 2h_x$).

Take $k+1$ cells numbered $0,\ldots,k$. Each cell $i<k$ has allowed values $\{0,1\}$ (storing the bit $x_i$ of $x=\sum_{i=0}^{k-1}x_i2^i$), while cell $k$ has a single allowed value (recording overflow). At every cell $0\le i\le k$, the allowed head states are $C$ (for carry) and $B$ (for the return to cell $0$). Write $C_i(x)$ and $B_i(x)$ for the legal strings with cell values given by $x$ and the head at cell $i$ in state $C$ or $B$, respectively. For example,
\[
 \begin{aligned}
 C_i(x)&=L_{x_0}\cdots L_{x_{i-1}}H_{C,x_i}
              R_{x_{i+1}}\cdots R_{x_{k-1}}R &&(i<k),\\
 C_k(x)&=L_{x_0}\cdots L_{x_{k-1}}H_C .
 \end{aligned}
\]
Set $h_x=B_0(x)$ and write $x^{(i)}$ for $x$ with bit $i$ flipped.

To implement $x\mapsto x+1$ locally, the head in state $C$ sweeps right from cell~$0$, flipping each leading $1$ to $0$ until it reaches the first $0$ (if there is one), which it flips to $1$ before switching to state $B$ and returning to cell~$0$ (Lemma~\ref{lem:binary-counter}). The following diagram shows an example with three bits, realizing
$C_0(3) = C_1(2) = C_2(0) = B_2(4) = B_1(4) = B_0(4) = h_4$ by adding $1$ to $3$.
Here the strings for $3$ and $4$ are $110$ and $001$, and the shaded cell marks the head.
\[
\begin{tikzpicture}[x=9mm,y=6.6mm,baseline=(current bounding box.center),
  bit/.style={draw,minimum width=9mm,minimum height=5.2mm,inner sep=1pt}]
  \foreach \srow/\sname/\bita/\bitb/\bitc/\posn in {
     0/{C_0(3)}/1/1/0/0,
     1/{C_1(2)}/0/1/0/1,
     2/{C_2(0)}/0/0/0/2,
     3/{B_2(4)}/0/0/1/2,
     4/{B_1(4)}/0/0/1/1,
     5/{B_0(4)}/0/0/1/0}{
    \fill[teal!16] ({\posn-.5},{-\srow-.394}) rectangle ({\posn+.5},{-\srow+.394});
    \node[bit] at (0,-\srow) {$\bita$};
    \node[bit] at (1,-\srow) {$\bitb$};
    \node[bit] at (2,-\srow) {$\bitc$};
    \node[bit] at (3,-\srow) {};
    \node[anchor=east] at (-.95,-\srow) {$\sname$};
  }
  \foreach \srow in {1,...,5}{\node at (-2.95,-\srow) {$=$};}
  \node[anchor=west] at (3.8,-5) {$=h_4$};
  \node[font=\scriptsize] at (0,.75) {$x_0$};
  \node[font=\scriptsize] at (1,.75) {$x_1$};
  \node[font=\scriptsize] at (2,.75) {$x_2$};
  \node[font=\scriptsize] at (3,.75) {$i=3$};
\end{tikzpicture}
\]
The following lemma generalizes this example.

\begin{lemma}[Binary counter]\label{lem:binary-counter}
Let $\varepsilon\in\{-1,0,1\}$. For every $0\le x<U$ impose
$C_k(x)=\varepsilon B_k(x)$ and, for $0\le i<k$,
\begin{equation}\label{eq:carry}
 B_i(x)=B_{i+1}(x),\qquad
 C_i(x)=
 \begin{cases}
 B_i(x^{(i)}) & x_i=0,\\
 C_{i+1}(x^{(i)}) & x_i=1.
 \end{cases}
\end{equation}
These relations are of types~\ref{item:single-cell} and~\ref{item:two-cell} from Lemma~\ref{lem:local-relations}. The quotient is free
on $h_0,\ldots,h_{U-1}$ and satisfies
\begin{equation}\label{eq:lem-binary-counter-second}
     C_0(x)=h_{x+1}\quad (x<U-1),\qquad
 C_0(U-1)=\varepsilon h_0 .
\end{equation}
\end{lemma}

\begin{proof}
The relation $C_k(x)=\varepsilon B_k(x)$ at cell $k$ and the relation $C_i(x)=B_i(x^{(i)})$ (for $x_i=0$) in~\eqref{eq:carry} have type~\ref{item:single-cell}. 
The other two relations are given on cells $i,i+1$ by
\[
 H_{B,a}R_b-L_aH_{B,b}=0,\qquad
 H_{C,1}R_b-L_0H_{C,b}=0
 \qquad(a,b\in\{0,1\})
\]
for $i<k-1$, and on cells $k-1,k$ by
\[
 H_{B,a}R-L_aH_B=0,\qquad
 H_{C,1}R-L_0H_C=0
 \qquad(a\in\{0,1\}).
\]
These have type~\ref{item:two-cell}.

The relations $B_i(x)=B_{i+1}(x)$ identify all $B_i(x)$ with
$h_x$. Starting with $C_k(x)=\varepsilon h_x$ and working by
downward induction on $i$, we obtain
\[
 C_i(x)=
 \begin{cases}
 h_{x+2^i} & \text{if } x+2^i<U,\\
 \varepsilon h_{x+2^i-U} & \text{if } x+2^i\ge U.
 \end{cases}
\]
Indeed, if $x_i=0$ then $x^{(i)}=x+2^i<U$ and
$C_i(x)=B_i(x^{(i)})=h_{x+2^i}$. If $x_i=1$ then
$x^{(i)}+2^{i+1}=x+2^i$, so the assertion follows from
$C_i(x)=C_{i+1}(x^{(i)})$. 

These substitutions use all of the relations in the lemma ($C_k(x)=\varepsilon B_k(x)$ and those in \eqref{eq:carry}) to eliminate the generators $B_i(x)$ and $C_i(x)$, leaving no relations among $h_0,\ldots,h_{U-1}$. Thus the quotient is free on $h_0,\ldots,h_{U-1}$ and taking $i=0$ gives \eqref{eq:lem-binary-counter-second}.
\end{proof}
We have thus far used the counter to pass from one generator
to the next. To obtain doubly exponential torsion, we arrange
that each increment of the counter doubles the generator.

\begin{proof}[Proof of Theorem~\ref{thm:sharp-growth}]
\emph{Lower bound.}
Take $\varepsilon=0$ in Lemma~\ref{lem:binary-counter} and impose
$C_0(x)=2B_0(x)$ for every $x$. These relations are encoded by two single-cell
relations $H_{C,a}-2H_{B,a}=0$ at cell~$0$, one for each
$a\in\{0,1\}$. By Lemma~\ref{lem:binary-counter} the remaining presentation is
exactly~\eqref{eq:double-chain}, that is $h_{x+1}=2h_x$ for $x<U-1$
and $2h_{U-1}=0$. Every cell has boundedly many
symbols and prescribed relations, with coefficients of absolute
value at most two. Hence Lemmas~\ref{lem:local-relations}
and~\ref{lem:local-drawing} and Theorem~\ref{thm:realization-Z}
give a diagram with at most $Ak+A'$ crossings, for global
constants $A,A'>0$, whose ordinary homology contains
$\Z/2^{2^k}$ as a direct summand. Taking
$k=\lfloor(c-A')/A\rfloor$ gives the lower bound for all
sufficiently large $c$.

\smallskip
\noindent\emph{Upper bound.}
First remove any crossingless components. Each of those contributes two
grading shifts of the same homology, so this preserves the maximum
order of a torsion element. If no crossings remain the homology
is free. Each circle in a complete smoothing of the remaining diagram contains at least one smoothing arc, so there are at most $2c$ circles per smoothing. Across at most $2^c$ smoothings, the direct sum $C$ of all chain groups therefore has rank at most $2^c\cdot 2^{2c}=2^{3c}$. In the enhanced state basis, each column of the differential $\partial$ has squared norm at most $2c$, since each crossing contributes at most two terms.
 
We take all bidegrees together to bound the order of a torsion
element with several homogeneous components. Since
$\Kh=\ker\partial/\im\partial$ is a subgroup of
$\coker\partial$, we have
\[
 |\operatorname{tors}\Kh|
 \leq |\operatorname{tors}\coker\partial|
 \leq (2c)^{\rank(\partial)/2}
 \leq (2c)^{2^{3c}/2},
\]
where the second inequality follows from
\cite[Lemma~3.1]{Sauer2016} and the bound on the column norms.
This proves the upper bound.  
\end{proof}

\subsection{Prescribed powers and applications}\label{sec:powers}

In the proof of Theorem~\ref{thm:sharp-growth}, we realized $h_{x+1}=2h_x$ at every index $x<U-1$ (and $2h_{U-1}=0$). We will now multiply $h_x$ by $m$ at exactly $d$ indices and leave it unchanged at the others.

\begin{theorem}\label{thm:torsion-powers}
Let $m\ge2$, $d\ge1$ and $\varepsilon\in\{-1,0,1\}$. There is a link diagram $D$ with basepoint $w$ and $O(1+\log m+\log d)$ crossings such that
\[
  \widetilde{\Kh}^{i,j-1}(D,w;\Z)\cong \Z/(m^d-\varepsilon),
  \qquad
  \Kh^{i,j}(D;\Z)\cong \Z/(m^d-\varepsilon)\oplus(\Z/2)^b
\]
for some bidegree $(i,j)$ and $b\ge0$. If $m^d-\varepsilon$ is odd
we may take $b=0$ with the same crossing bound.
\end{theorem}

\begin{proof}
Put $k=\lceil\log_2(d+1)\rceil$ and $U=2^k$, so $d<U$. Consider
generators $h_0,\ldots,h_{U-1}$ indexed by $0\le x<U$, where as in
Section~\ref{sec:counter} we write $x=\sum_{i=0}^{k-1}x_i 2^i$
($x_i\in\{0,1\}$) for the bits stored in cells $0,\ldots,k-1$.
Let $c_x=m$ at $d$ of these indices and $c_x=1$ elsewhere, and
consider the presentation
\begin{equation}\label{eq:power-chain}
 h_{x+1}=c_xh_x\quad(0\le x<U-1),\qquad
 \varepsilon h_0=c_{U-1}h_{U-1}.
\end{equation}
Eliminating $h_1,\ldots,h_{U-1}$ leaves
$(\prod_x c_x)h_0=\varepsilon h_0$, giving $\Z/(m^d-\varepsilon)$.
Since any choice of $d$ indices produces the same quotient, we are
free to choose them conveniently for the local relations below.
For instance, take $m=13$, $d=2$, and $k=2$ (using four indices in binary
$\{00,10,01,11\}$ represented by $x_0$ and $x_1$) as in Section~\ref{sec:counter}.
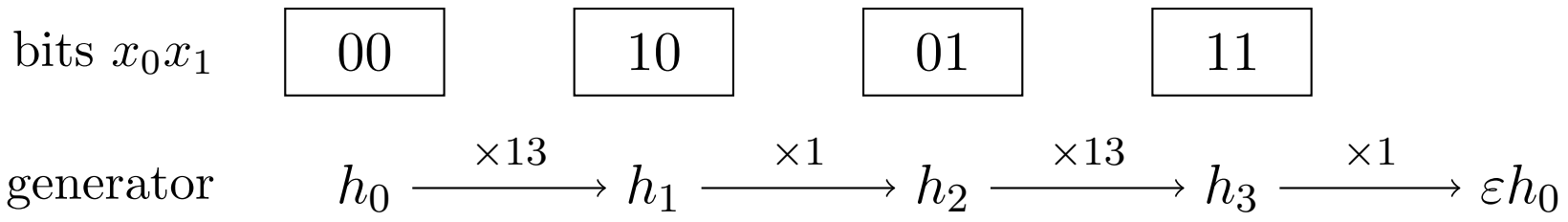
\[
\begin{tikzpicture}[x=1cm,y=1cm,baseline=(current bounding box.center),
  entry/.style={draw,minimum width=11mm,minimum height=6mm,inner sep=1pt}]
  \node[anchor=east,font=\small] at (-.9,0) {bits $x_0x_1$};
  \node[anchor=east,font=\small] at (-.9,-.94) {generator};
  \node[entry] at (0,0) {$00$};
  \node[entry] at (2,0) {$10$};
  \node[entry] at (4,0) {$01$};
  \node[entry] at (6,0) {$11$};
  \node (h0) at (0,-.94) {$h_0$};
  \node (h1) at (2,-.94) {$h_1$};
  \node (h2) at (4,-.94) {$h_2$};
  \node (h3) at (6,-.94) {$h_3$};
  \node (h4) at (8,-.94) {$\varepsilon h_0$};
  \draw[->] (h0) -- node[above] {$\scriptstyle\times 13$} (h1);
  \draw[->] (h1) -- node[above] {$\scriptstyle\times 1$} (h2);
  \draw[->] (h2) -- node[above] {$\scriptstyle\times 13$} (h3);
  \draw[->] (h3) -- node[above] {$\scriptstyle\times 1$} (h4);
\end{tikzpicture}
\]
Here $h_1=h_2=13h_0$ and $h_3=169h_0$, leaving
$(169-\varepsilon)h_0=0$.

We begin with the $k+1$ cells and the local relations of
Lemma~\ref{lem:binary-counter} with parameter $\varepsilon$.
Recall that the resulting group is free on the generators
$h_x=B_0(x)$ and that
\[
 C_0(x)=
 \begin{cases}
 h_{x+1} & x<U-1,\\
 \varepsilon h_0 & x=U-1.
 \end{cases}
\]
Thus, to obtain the presentation~\eqref{eq:power-chain},
it remains to impose
\begin{equation}\label{eq:power-start}
 C_0(x)=c_x B_0(x)\qquad(0\le x<U).
\end{equation}
However, we cannot impose~\eqref{eq:power-start} directly: we must
select the $d$ indices using relations of
types~\ref{item:single-cell} and~\ref{item:two-cell} in
Lemma~\ref{lem:local-relations}, and realize multiplication by $m$
using bounded coefficients.

\smallskip
\noindent\emph{Choosing the indices.}
The binary counter stores the digits of $x$ with the least
significant digit first. To compare two binary numbers
we would like to read their digits starting with the most
significant one, so that the first digit at which they
differ determines their order. 
Write
\[
 d=\sum_{i=0}^{k-1}\delta_i2^{k-1-i},\qquad
 \tilde x=\sum_{i=0}^{k-1}x_i2^{k-1-i},
\]
where $\delta_i\in\{0,1\}$.
Since $x\mapsto\tilde x$ is a bijection on
$\{0,\ldots,U-1\}$, the condition $\tilde x<d$ selects
exactly $d$ indices as required for the presentation. Recall that we set $c_x=m$ at these indices
and $c_x=1$ elsewhere. 
In the example above ($d=2$,
so $\delta_0\delta_1 = 10$), this selects the bit strings $00$ and
$01$, corresponding to $x=0$ and $x=2$.

In addition to the counter head states $B$ and $C$, adjoin a third
head state $K$ at each cell of the counter, with corresponding
generators $K_i(x)$. Impose $K_k(x)=0$ and
\[
 K_i(x)=
 \begin{cases}
 B_i(x) & x_i<\delta_i,\\
 K_{i+1}(x) & x_i=\delta_i,\\
 0 & x_i>\delta_i
 \end{cases}
 \qquad(0\le i<k).
\]
Only the middle case involves two cells. It is of
type~\ref{item:two-cell} for each value at cell $i+1$.
Eliminate the $K_i(x)$ in decreasing order of $i$. Since
$B_i(x)=h_x$, the first index where $x_i\ne\delta_i$ determines
$K_0(x)$. If all bits agree, we get $K_k(x)=0$. Thus,
\[
 K_0(x)=
 \begin{cases}
 h_x & \tilde x<d,\\
 0   & \tilde x\ge d,
 \end{cases}
 \qquad\text{and hence}\qquad c_xh_x=h_x+(m-1)K_0(x).
\]

\smallskip
\noindent\emph{Multiplication.}
Since $B_0(x)=h_x$, the relation~\eqref{eq:power-start}
can now be written as
\[
 C_0(x)-B_0(x)=(m-1)K_0(x).
\]
Recall from the proof of Lemma~\ref{lem:rows-general}
that the multiplier~\eqref{eq:binary-multiply} for $m$
uses $\ell+1$ cells, where $\ell=\lfloor\log_2 m\rfloor+1$,
and that eliminating the generators in the first $\ell$
cells leaves the single relation $a_\ell=mu_\ell$.

Place the multiplier immediately to the left of the counter,
using a single head for the combined tape. We retain the
numbering within each block. When the head lies in the counter,
each multiplier cell carries its unique $L$-symbol, so we
recover the generators $B_i(x),C_i(x),K_i(x)$ above.
When the head lies in the multiplier, the counter cells
carry the symbols
\[
 R_{x_0}\cdots R_{x_{k-1}}R,
\]
giving generators $u_r(x)$ and $a_r(x)$ for each
$0\le r\le\ell$ and $0\le x<U$.

The relations~\eqref{eq:binary-multiply} involve only the
multiplier cells and therefore hold for every $x$.
Eliminating the generators $u_r(x)$ and $a_r(x)$ for
$r<\ell$ leaves
\[
 a_\ell(x)=mu_\ell(x).
\]
Thus a single multiplier realizes multiplication by $m$
simultaneously for every index $x$.
Across the two adjacent cells, multiplier cell $\ell$
and counter cell $0$, impose
\[
 u_\ell(x)=K_0(x),\qquad
 a_\ell(x)-u_\ell(x)=C_0(x)-B_0(x).
\]
These are relations of type~\ref{item:two-cell} in
Lemma~\ref{lem:local-relations}, given by
\[
 H_uR_b=LH_{K,b},\qquad
 H_aR_b-H_uR_b=LH_{C,b}-LH_{B,b}
 \qquad(b=0,1).
\]
Eliminating $u_\ell(x)$ and $a_\ell(x)$ gives
\[
 C_0(x)-B_0(x)=(m-1)K_0(x),
\]
as required.

Each auxiliary generator has been eliminated using a relation in which
it appears with coefficient $\pm 1$, leaving precisely~\eqref{eq:power-chain}. Each
of the $k+\ell+2$ cells has boundedly many symbols and prescribed
relations, with coefficients of absolute value at most two.
Lemmas~\ref{lem:local-relations} and~\ref{lem:local-drawing}
and Theorem~\ref{thm:realization-Z} give the result. For odd
order apply Corollary~\ref{cor:torsion-odd-exact} to this cyclic
presentation.
\end{proof}

The prime divisors of $m^d$ are those of $m$. To obtain many distinct torsion primes in a single bidegree we use the cyclic summands of order $2^d-1$.

\begin{corollary}\label{cor:many-primes}
For each $r\ge2$ there is a link diagram $D$ with $O(r\log r)$ crossings for which the group $\Kh^{i,j}(D;\Z)$ in some bidegree is cyclic of odd order divisible by at least $2^r-1$ distinct primes.
\end{corollary}
\begin{proof}
Take $d$ to be the product of the first $r$ odd primes, so $\log d=O(r\log r)$ by the prime number theorem. Theorem~\ref{thm:torsion-powers} realizes $\Z/(2^d-1)$ with the stated crossing bound. For each of the $2^r-1$ divisors $e>1$ of $d$, Zsigmondy's theorem~\cite{Zsigmondy1892} gives a prime $p_e$ modulo which $2$ has order $e$, since $e$ is odd. These primes are distinct and all divide $2^d-1$.
\end{proof}

We now compare the order of torsion with the number of adjacent diagonals supporting Khovanov homology over $\Z/2$.

\begin{corollary}\label{cor:torsion-width}
For all sufficiently large $d$, the multicomponent links constructed in Theorem~\textup{\ref{thm:torsion-powers}} for $m=2$ and $\varepsilon=0$ disprove both assertions of Shumakovitch's Conjecture~$3$ in~\cite{Shumakovitch2018}.
\end{corollary}
\begin{proof}
For a diagram with $c$ crossings and $\ell$ components, a complete smoothing has at most $c+\ell$ circles. Its enhanced states therefore satisfy $0\le i\le c$ and $|j-i|\le c+\ell$ in bracket gradings. The values of $2i-j$ (indexing the diagonals in Khovanov homology) all have the same parity since changing one smoothing changes both $i$ and the number of circles by one. Thus the chain complex and the $\Z/2$ homology are supported on $r=O(c+\ell+1)$ adjacent diagonals (see \cite[Sections 1.A and 2.2]{Shumakovitch2018}).
For our links $c=O(1+\log d)$ by Theorem~\ref{thm:torsion-powers}
and $\ell=16n+1$ by Lemma~\ref{lem:routing}, where $n=O(1+\log d)$
is the number of sites, so $r=O(1+\log d)$. By Theorem~\ref{thm:torsion-powers}, the integral homology of our links contains a summand $\Z/2^d$, whereas the width bound in~\cite[Conjecture~3]{Shumakovitch2018} would require $d<r$, a contradiction for $d$ sufficiently large since
$r=O(1+\log d)$.

For the spectral sequence assertion, the $k$-th Turner differential has bidegree $(1,2k)$ and changes $2i-j$ by $2-2k$ \cite[Theorem~2.3.A(3)]{Shumakovitch2018}. On $r$ adjacent diagonals, the values of $2i-j$ form an arithmetic progression with common difference two and therefore differ by at most $2(r-1)$.  Hence, the $k$-th Turner differential vanishes whenever $k>r$. However, the Bockstein spectral sequence still has a nonzero differential on page $d$. Indeed, a summand $\Z/2^d$ corresponds in Smith normal form to the two-term complex $\Z\xrightarrow{2^d}\Z$. By \cite[Proposition~10.5]{McCleary2001}, the first nonzero Bockstein differential of the two-term complex occurs on page $d$. Hence, for $d>r$, the Turner spectral sequence collapses by page $r+1$ while the Bockstein spectral sequence does not.
\end{proof}

Finally, ribbon concordance allows us to retain a prescribed
summand while making the link hyperbolic.

\begin{corollary}\label{cor:hyperbolic}
Let $G$ be a finitely generated abelian group. There are integers $a,b$ and infinitely many pairwise distinct hyperbolic links $L'$ such that $G$ is a direct summand of the integral Khovanov homology of $L'$ in bidegree $(a,b)$, in the usual normalization.
\end{corollary}
\begin{proof}
Let $L$ be the link of Theorem~\ref{thm:main} with the orientation of its diagram $\assemblydiagram$, which has $n_+$ positive and $n_-$ negative crossings. The bracket bidegree $(i,j)$ is the bidegree $(a,b)=(i-n_-,\,j+n_+-2n_-)$ of Khovanov homology in the usual normalization, so $G$ is a direct summand of the Khovanov homology of $L$ in bidegree $(a,b)$. Chrisman and Mukherjee \cite[proof of Lemma~3.1 and Figure~4]{ChrismanMukherjee} construct ribbon concordances from $L$ to infinitely many pairwise distinct hyperbolic links $L'$. For a link with several components, their construction modifies one component and leaves the others fixed. By Levine and Zemke \cite[Theorem~1]{LevineZemke}, a ribbon concordance from $L$ to $L'$ induces a bigraded injection on integral Khovanov homology with a left inverse. Thus the group of $L$ in bidegree $(a,b)$ is a direct summand of the group of $L'$ in the same bidegree, and so is $G$.
\end{proof}

\section{The computational complexity of Khovanov homology}\label{sec:complexity}

We apply the local relations in Section~\ref{sec:local-words} to connect a polynomial space computation to Khovanov homology, following the plan in Section~\ref{sec:intro-presentations}.

\subsection{\texorpdfstring{The main reduction}{The main reduction}}\label{sec:complexity-statements}

A \emph{language} is a set of finite strings over a finite alphabet, and we identify a decision problem with the language of its yes instances, the inputs for which the answer is yes. A \emph{reduction} of a language $\mathcal L$ to a language $\mathcal K$ is a function $f$, computable in polynomial time, such that $x\in\mathcal L$ if and only if $f(x)\in\mathcal K$~\cite{AroraBarak2009}.

A link diagram is encoded by its planar diagram (PD) code, the list of its crossings, each recorded by the labels of the four edges that meet there. We list each crossingless component separately and, for oriented diagrams, record the direction of each arc. An \emph{instance} is a triple $(D,i,j)$ consisting of a link diagram and two integers written in binary. As in the rest of the paper, $\Kh$ denotes bracket homology. The change of grading in Section~\ref{sec:conventions} is computed from the encoding in polynomial time, so all statements of this section hold for the Khovanov homology of oriented link diagrams as well.

The hardness assertions of Theorem~\ref{thm:intro-detection} follow from the following theorem.

\begin{theorem}\label{thm:reduction}
 Let $\mathcal L\in\PSPACE$ and let $G$ be a nonzero finitely generated abelian group. There is an algorithm that computes from a string $x$, in time polynomial in the length of $x$, a set $\wordset_x$ of words with nonempty supports, a diagram $\assemblydiagram$ as in Construction~\ref{con:assembly} for $\wordset_x$ with its basepoint $w$, and the bidegree $(i,j)$ of \eqref{eq:final-degrees}, such that
\[
 \widetilde\Kh^{i,j-1}(\assemblydiagram,w;\Z)\cong G_{\wordset_x}\cong
 \begin{cases}
 G&\text{if }x\in\mathcal L,\\
 0&\text{if }x\notin\mathcal L.
 \end{cases}
\]
\end{theorem}

\subsection{\texorpdfstring{Presentations from computations}{Presentations from computations}}\label{sec:source}

\begin{lemma}\label{lem:machine-words}
Let $\mathcal L\in\PSPACE$. Given $x$, we can construct
in polynomial time a set of words $\wordset_x$ satisfying the
locality hypotheses of Lemma~\ref{lem:local-drawing} such that
\[
 G_{\wordset_x}\cong
 \begin{cases}
 \Z & \text{if }x\in\mathcal L,\\
 0  & \text{if }x\notin\mathcal L.
 \end{cases}
\]
\end{lemma}

\begin{proof}
Fix a deterministic Turing machine deciding $\mathcal L$ on a single tape whose length is bounded by a polynomial in the length of the input~\cite{AroraBarak2009}. A \emph{configuration} records the symbol in each cell of the tape, the position of the head and its state. A halting state either accepts or rejects. Choose a polynomial bound $S\ge2$ for the number of tape cells, large enough for the input and work space.

The relations $e_c=e_{\mathrm{next}(c)}$ imposed below present the free
abelian group on the connected components of the configuration graph,
with edges taken without orientation. Since the machine is deterministic,
each component contains either a single halting configuration or a single
cycle. The configuration space includes tapes that no computation from the
initial configuration produces, for instance tapes carrying several
simulated heads, and a cycle among these would contribute an unwanted free
summand. We therefore simulate the machine by one whose head sweeps across
the tape and keeps a counter, so that every configuration, including those
no computation visits, leads to a halting one. Deciding whether one
configuration reaches another is already $\PSPACE$-complete for reversible
substitutions on adjacent letters~\cite[Theorem~1]{Wrochna2014}, but the
group records every component at once, and the counter is what lets us
control them all.

\smallskip
\noindent\emph{The simulation.}
The head of Lemma~\ref{lem:local-relations} sweeps back and forth across the tape. The position and state of the simulated head are recorded separately, by decorating the symbol under it. The symbols on a tape need not describe a configuration of the simulated machine, since a tape may carry no simulated head or several. The sweep therefore updates every cell by the same local rule, so that each \emph{round}, in which the whole tape is updated once, is defined on every tape, and a counter incremented once per round bounds the number of rounds. When the symbols do describe a configuration, the next symbol at a cell is a function of the old symbols at that cell and its two neighbors, with end markers at the boundaries. Extend the function to all triples, leaving halted configurations fixed and treating an attempted exit from the tape as rejection.

If $Q$ and $\Gamma$ are the state set and tape alphabet of the simulated machine, choose a constant $d$ such that
\[
 2^{dS}>2+|Q|S|\Gamma|^S
 \qquad\text{for all } S\ge2.
\]
Each cell has \emph{tracks}, or separate entries, for a
simulated symbol, a saved symbol and $d$ counter bits. The head carrying out the sweeps has a start state $I$ and two terminal states, $Y$ for accept and $N$ for reject. Its state, which we call its \emph{control}, records which of the following \emph{passes}, or sweeps from one end of the tape to the other, it is making.

\begin{enumerate}[label=\textup{(\roman*)}]
\item The state $I$ is allowed only at the first cell. From $I$ sweep to the right, overwriting every track with the prescribed initial configuration for $x$, blank saved symbols and zero counter. What to write at a cell depends only on its position and $x$. Return to the left end. No transition enters $I$.
\item On a rightward pass save at each cell the old symbol of its left neighbor. On the return pass carry the old symbol of the right neighbor in the control. We can now update each cell from its three old symbols, passing its own old symbol to the next cell. Record any halt encountered on the old tape and enter $Y$ or $N$ at the left end accordingly. Fix a priority if both outcomes occur, as can happen on a tape with several simulated heads.
\item If there was no halt, increment the counter on a rightward pass, starting at its least significant block. Enter $N$ on overflow. Otherwise return to the left end and repeat \textup{(ii)}.
\end{enumerate}

A computation from $I$ gives the correct answer independently of the initial contents of the tracks. The counter cannot overflow on such a computation since a halting deterministic machine cannot visit a configuration twice.

The counter is there for the configurations that no computation from $I$ visits. Each pass moves monotonically to its endpoint, with only boundedly many stationary changes there. At each turn we initialize the control for the new pass. Hence from any configuration a partially executed pass still reaches its endpoint. The simulation leaves the counter track unchanged, and no transition returns to the initialization pass. After at most one partial round, every complete nonhalting round increments the counter. Thus every computation terminates.

\smallskip
\noindent\emph{The relations.}
Use the presentation of Lemma~\ref{lem:local-relations}, taking the data at each cell to be its track contents and the head state to be the control of the sweep. Write $e_c$ for the generator of configuration $c$, and call $c$ \emph{terminal} if its head state is $Y$ or $N$. At every nonterminal configuration impose
\[
 e_c=e_{\mathrm{next}(c)},
\]
where $\mathrm{next}(c)$ is the successor of $c$, the configuration after one step. A stationary step changes a head symbol. A step to the right replaces a pair $H_{q,a}R_b$ by $L_{a'}H_{q',b'}$, and a step to the left reverses the roles of the two types. Listing each choice of the local data separately gives precisely the two-term relations of the lemma, with a negative copy for the second term. Each rule imposes the relation for every choice of the exterior. The alphabet and control are fixed, so only boundedly many words per cell are required.

Since every computation terminates, following successors from a configuration $c$ ends at a unique terminal configuration $t(c)$. The quotient of the free abelian group on the configurations by the transition relations is therefore free on the terminal configurations. Indeed, $e_c\mapsto e_{t(c)}$ respects the transition relations, and the map it induces on the quotient is inverse to the one induced by the inclusion of the terminal generators.

Set every generator with head state $Y$ equal to zero. There are legal configurations in state $N$ even if no configuration in state $I$ reaches one. Identify their generators under moves of the head to either neighboring cell and arbitrary changes to the contents of the current cell. This identifies all configurations in state $N$ with a single generator $n$, since we can visit every cell and change its contents. These relations involve only terminal configurations, so the quotient is now infinite cyclic, generated by $n$.

Finally set every generator with head state $I$ equal to zero. All configurations in state $I$ reach the same outcome. If $x\in\mathcal L$, they already represent zero, and otherwise they represent $n$, so these relations kill it. The algorithm lists only the local rules on the $S$ cells.
\end{proof}

\begin{proof}[Proof of Theorem~\ref{thm:reduction}]
By Lemma~\ref{lem:machine-words}, testing $x\in\mathcal L$ gives the group $\Z$ or $0$. Adjoin the words for $G$ from Lemma~\ref{lem:rows-general} on separate sites. By Lemma~\ref{lem:disjoint} this tensors the group with $G$. Concatenating the two lists of cells preserves locality. Lemma~\ref{lem:local-drawing} supplies the diagram, and Theorem~\ref{thm:realization-Z} gives its reduced integral homology in the stated bidegree.
\end{proof}

\begin{remark}[Prescribed multiplicities]\label{rem:multiplicity}
Let $f$ be a function taking values in the nonnegative integers,
computable in polynomial space with polynomially bounded binary
output length. For every fixed finitely generated abelian group
$G$ we can construct in polynomial time from $x$ a
based diagram and a bidegree with
\[
 \widetilde\Kh^{i,j-1}(\assemblydiagram,w;\Z)\cong G^{\oplus f(x)} .
\]

Choose $\ell$ from the output length bound so that $2^\ell>f(x)$,
and apply the construction of Lemma~\ref{lem:machine-words}
to the polynomial-space test $y<f(x)$, reading the string $y\in\{0,1\}^\ell$ as a
binary integer with leading zeros allowed. Use one tape bound for
all $y$ and leave the bits of $y$ free. Give the tape one additional
read-only track, with one position for each bit of $y$ and
prescribed values elsewhere. The initialization pass overwrites
only the original tracks, copying each bit of $y$ into the input
for $(x,y)$ at the same cell. In the relations identifying
configurations in state $N$, allow changes only to the original
tracks. Every relation then preserves $y$, so the presented
group is a direct sum over $y$,
with a copy of $\Z$ exactly when $y<f(x)$. Exactly $f(x)$ strings
pass the test. The extra track enlarges the alphabet by
a constant factor, so the words still satisfy the locality
hypotheses of Lemma~\ref{lem:local-drawing}. Tensor with $G$ as
in the proof of Theorem~\ref{thm:reduction}.

For $G=\Z$, Proposition~\ref{prop:coefficients} gives
ordinary Betti number $f(x)$ in bidegree $(i,j)$ over every field
of characteristic different from two and in $(i,j-2)$ in
characteristic two.
\end{remark}

\subsection{\texorpdfstring{The Jones polynomial}{The Jones polynomial}}

\begin{corollary}\label{cor:jones}
The algorithms of Theorem~\ref{thm:reduction} and
Remark~\ref{rem:multiplicity} can also output the entire Jones
polynomial of the constructed link in polynomial time.
\end{corollary}

\begin{proof}
We compute the Kauffman bracket~\cite{Kauffman1987} along the sweep of Lemma~\ref{lem:local-drawing}. See also Makowsky and Mari\~no~\cite[Theorem~5]{MakowskyMarino2003} for bounded treewidth. At each cut keep a Laurent polynomial for each crossingless matching of the intersections of the cut line and the link diagram. The polynomial records the sum of the weights of all partial resolutions inducing that matching. Each event of the sweep, a crossing or a local extremum, updates these polynomials by a local rule. A crossing adds its two smoothings with weights $1$ and $-q$, and each circle that closes multiplies by $q+q^{-1}$. These are the contributions to the graded Euler characteristic in Section~\ref{sec:conventions}. At the end we have the coefficient of the empty matching. Multiplication by $(-1)^{n_-}q^{n_+-2n_-}$ gives the Jones polynomial with value $q+q^{-1}$ on the unknot.

The number of matchings at each cut is bounded by a constant. In a sweep with $E$ events all exponents are $O(E)$ in absolute value. The sum of the absolute values of the coefficients grows by at most a constant factor per event, so each coefficient has $O(E)$ bits. The sweep has polynomially many events, giving the claimed running time. This argument needs only a polynomial number of crossings and the bound on the strands at each cut. In particular the original global twist lengths suffice.
\end{proof}

\subsection{\texorpdfstring{Upper bounds and the proof of Theorem~\ref{thm:intro-detection}}{Upper bounds and the proof of the detection theorem}}\label{sec:upper-bounds}

The Khovanov complex can have exponentially many generators, but each entry of its differential is easy to compute. The rank of such a matrix can be computed in polynomial space.

\begin{lemma}\label{lem:rank}
Let $\F_0$ be $\Q$ or $\F_p$ for a prime $p$. Let $A$ be a matrix with entries in $\{-1,0,1\}$ whose rows and columns are indexed by $\{0,1\}^e$. If the entry $A_{uv}$ can be computed from $u$ and $v$ with memory at most $S$, then $\rank_{\F_0}A$ can be computed with memory bounded by a polynomial in $e$ and $S$.
\end{lemma}

\begin{proof}
Let $N=2^e$. Mulmuley \cite{Mulmuley1987} expresses the rank of an $N\times N$ matrix over a field through the characteristic polynomial of a matrix of size $2N$ whose entries are polynomials of degree less than $2N$ in one variable over the field. Berkowitz \cite{Berkowitz1984} computes characteristic polynomials over a commutative ring by an arithmetic circuit without divisions, of depth $O(\log^2N)$. The polynomials that occur have degree bounded by a polynomial in $N$, and for $\F_0=\Q$ they have integer coefficients with a number of binary digits bounded by a polynomial in $N$. Addition and multiplication of these polynomials can therefore be carried out by uniform Boolean circuits of depth polynomial in $\log N$. Altogether the rank is computed by a uniform family of Boolean circuits of size polynomial in $N$ and depth polynomial in $\log N=e$, see \cite{Cook1985}. We evaluate the output bits one at a time by depth-first traversal, storing only one path of gate addresses and the partial results along that path \cite[Theorem~4]{Borodin1977}. Both the depth and the length of each address are polynomial in $e$. Whenever the traversal reaches an input, the corresponding entry of $A$ is computed again with memory $S$.
\end{proof}

\begin{lemma}\label{lem:membership} Let $(D,i,j)$ be an instance.
\begin{enumerate}[label=\textup{(\roman*)}]
\item For every field $\F$ the dimension $\dim_{\F}\Kh^{i,j}(D;\F)$ can be computed in polynomial space.
\item For every prime $p$ we can decide in polynomial space whether $\Kh^{i,j}(D;\Z)$ contains an element of order $p$.
\end{enumerate}
\end{lemma}

\begin{proof}
Let $D$ have $c$ crossings and $c'$ crossingless components. Each resolution has at most $2c+c'$ circles, so $3c+c'$ bits suffice to record the resolution and its circle labels. Order the circles that meet a crossing by their least edge label (read from the PD data), followed by the crossingless components in their listed order, and pad with zeros as necessary. These strings suffice to encode the enhanced states,
compute the bidegrees and any differential entry in polynomial time using the merge and split rules of Section~\ref{sec:conventions}. Let $\partial^{i,j}$ be the matrix of the differential from bidegree $(i,j)$ to bidegree $(i+1,j)$, extended by zero to a matrix of size \(2^{3c+c'}\times 2^{3c+c'}\), and let $\nu_{i,j}$ be the number of enhanced states in bidegree $(i,j)$, which is found by enumeration using only polynomial memory.

(i) The complex is defined over $\Z$. Hence $\dim_{\F}\Kh^{i,j}(D;\F)$ depends only on the prime field $\F_0$ of $\F$ and equals
\[
 \nu_{i,j}-\rank_{\F_0}\partial^{i,j}-\rank_{\F_0}\partial^{i-1,j}.
\]
The two ranks are computed by Lemma~\ref{lem:rank}.

(ii) The kernel of $\partial^{i,j}$ over $\Z$ is a direct summand of the chain group, so the torsion subgroup of $\Kh^{i,j}(D;\Z)$ is the torsion subgroup of the cokernel of $\partial^{i-1,j}$. By the Smith normal form of $\partial^{i-1,j}$, the group $\Kh^{i,j}(D;\Z)$ contains an element of order $p$ if and only if
\[
 \rank_{\Q}\partial^{i-1,j}>\rank_{\F_p}\partial^{i-1,j}.
\]
Both ranks are computed by Lemma~\ref{lem:rank}.
\end{proof}

\begin{proof}[Proof of Theorem~\ref{thm:intro-detection}]
For a language $\mathcal L\in\PSPACE$ use the diagram of Theorem~\ref{thm:reduction} with $G=\Z$, and call its words $\wordset_x$ the \emph{decision words}. In characteristic zero, Proposition~\ref{prop:coefficients} gives dimension one at $(i,j)$ if $x\in\mathcal L$ and zero otherwise.

For $p=2$, use the same diagram two quantum degrees lower. By \eqref{eq:below-corner} the entire integral group at $(i,j-2)$ is $\Z/2$ or zero.

For an odd prime $p$, adjoin two independent presentations of $\Z/p$ to the decision words on disjoint sites. Group the first with the decision words. The top graded pieces of both resulting quotients vanish modulo two, so the argument of Corollary~\ref{cor:torsion-odd-exact} gives $b=0$. Thus the entire ordinary integral group at $(i,j)$ is $\Z/p$ or zero.

For every prime $p$ the universal coefficient theorem {in the top degree} then gives dimension one or zero in characteristic $p$ and zero over $\Q$. Corollary~\ref{cor:jones} supplies the full Jones polynomial. All the additional word systems are fixed, so the same sweep computes it in each case. Lemma~\ref{lem:membership} supplies the upper bounds for fields and fixed primes.
\end{proof}

In fact, the hardness assertions of {Theorem~\ref{thm:intro-detection}} hold with a sweep supplied that meets at most a fixed number of strands at each regular cut. First reduce to one fixed $\PSPACE$-complete language. The machine in Lemma~\ref{lem:machine-words} is then fixed, and the binary presentations in Section~\ref{sec:torsion-growth} have uniform bounds on the sites and words per cell. Lemma~\ref{lem:local-drawing} therefore gives a single width bound for all these reductions.

Closures of braids on a fixed number of strands also admit
such sweeps. Przytycki and Silvero~\cite[Conjecture~1.1(a)]{PrzytyckiSilvero2024}
conjecture that their Khovanov homology can be computed in
polynomial time. Kelom\"aki and Sch\"utz~\cite[Theorems~1.3 and~1.4]{KelomakiSchuetz2026}
proved this for closed $3$-braids and, for any fixed number
of strands, in homological degrees within a fixed distance
of either end of the chain complex. Our links have unbounded
braid index since their number of components is unbounded.

\begin{remark}\label{rem:reduced-hardness}
By Theorem~\ref{thm:reduction} the corresponding problems for the reduced Khovanov homology of based link diagrams are $\PSPACE$-hard as well. There the hard instances have reduced group $G$ or $0$ in the given bidegree, for any fixed nonzero finitely generated abelian group $G$. The proof of Lemma~\ref{lem:membership} applies to the reduced complex without change.

In ordinary homology it is also $\PSPACE$-hard to detect an element of any fixed order $m\ge3$ in a given bidegree. Use Theorem~\ref{thm:reduction} with $G=\Z/m$. By Theorem~\ref{thm:realization-Z} the ordinary group has a summand $\Z/m$ on a yes instance and is elementary $2$-torsion on a no instance. Thus an element of order $m$ distinguishes the two.
\end{remark}

\section{An example and open questions}\label{sec:example}
 
\subsection{The group \texorpdfstring{$\mathbb Z/13$}{Z/13} on five sites}\label{ex:thirteen}
We illustrate the construction with $13=(1101)_2$. Reading from the left,
we double the preceding integer and add the next digit. Thus we obtain
\[
  1,\qquad 2\cdot1+1=3,\qquad 2\cdot3=6,\qquad 2\cdot6+1=13.
\]
{The construction of Lemma~\ref{lem:word-existence} uses $12$ sites for $m = 13$. Here we use a different, smaller presentation (constructed synthetically and not via an application of previous results). We use ten of the $2^5$ basis vectors of $W^{\otimes5}$ as generators.}

{We omit commas and parentheses, writing $0{\cdot}{\cdot}01$ for $(0,\cdot,\cdot,0,1)$ and use the following ten words to}
set individual basis vectors equal to zero.
\[
\begin{array}{ccccc}
 0{\cdot}{\cdot}01&00{\cdot}10&001{\cdot}{\cdot}&0100{\cdot}&{\cdot}10{\cdot}1\\
 0{\cdot}110&100{\cdot}{\cdot}&10{\cdot}00&11{\cdot}1{\cdot}&11{\cdot}{\cdot}1
\end{array}
\]
The quotient is free on the ten remaining basis vectors, we label them as follows.
\[
\begin{array}{c@{\quad}ccc@{\quad}c@{\quad}cc@{\quad}c@{\quad}cc}
x&u_1&u_2&u_3&y&v_1&v_2&z&w_1&w_2\\
\hline
00000&01010&11000&01100&11100&10110&10101&10111&01111&00011
\end{array}
\]
The following nine words give the indicated relations. 
\[
\begin{array}{cl@{\qquad}cl}
\text{word}&\text{relation}&\text{word}&\text{relation}\\ \hline
0{+}0{+}0 & x+u_1 & 1{+}1{+}0 & y+v_1\\
{+}{+}00{\cdot} & x+u_2 & 1{+}10{+} & y+v_2\\
0{+}{+}{\cdot}{+} & x+u_3,\quad u_1+w_1+w_2 & 10{\cdot}{+}{+} & v_1+v_2+z\\
{+}1{+}{+}0 & u_1+u_2+u_3+y & {+}{+}111 & z+w_1\\
 & & {+}0{+}11 & z+w_2
\end{array}
\]
 For example, the fourth factor in $0{+}{+}{\cdot}{+}$ is $W$. Taking $e_0$
in that factor gives $x+u_3$, while taking $e_1$ gives $u_1+w_1+w_2$.
We obtain
\[
 u_i=-x,\qquad y=3x,\qquad v_i=-3x,\qquad z=6x,\qquad w_i=-6x .
\]
Each substitution eliminates a generator with coefficient one. The remaining
relation is $u_1+w_1+w_2=-13x=0$, so $G_\Sigma\cong\mathbb Z/13$.

The $19$ words have total physical length $96$. The construction uses
$20$ copies of $T(4,4)$ and $69$ auxiliary links. There are $236$ internal
attachments and $68$ joins between outer components. Thus the diagram
has $304$ twist boxes and $81$ components. The split base has $1725$
crossings and $(H_{\mathrm{base}},q_{\mathrm{base}})=(1173,1990)$.
If the capped diagram has $1725+2t$ crossings and the boxes all have
length $\lambda$, the specified bracket degrees are
\[
 i=1173+t+304\lambda,\qquad j=1686+t+608\lambda .
\]
In particular $\widetilde{\Kh}^{i,j-1}(\mathfrak D,w;\mathbb Z)\cong\mathbb Z/13$.
For the global twist-length choice in step~4 of Construction~\ref{con:assembly}, $\lambda$ is the least even integer larger or equal to $554+\rho/2$. The diagram then has $1725+2t+304\lambda$ crossings, which is at least $170{,}141$.

\subsection{Open questions}

For sufficiently large $c$, let $P(c)$ be the largest prime $p$ for which some link diagram with at most $c$ crossings has $p$-torsion in its integral Khovanov homology. Corollary~\ref{cor:all-orders} and Bertrand's postulate give $\log P(c)\ge\kappa c$ for some $\kappa>0$, while the bounds on minors of the Khovanov differential give $\log\log P(c)=O(c)$.

\begin{question}\label{q:torsion-primes}
How fast does $P(c)$ grow? In particular, is $\log P(c)$ bounded above by a polynomial in $c$?
\end{question}

If there are infinitely many Mersenne primes, the answer to the second question is no. Indeed, Theorem~\ref{thm:torsion-powers} with $m=2$ and $\varepsilon=1$ realizes $\Z/(2^d-1)$ with $O(1+\log d)$ crossings.

For torus links the integral model of Gorsky, Oblomkov and Rasmussen predicts $p$-torsion in $T(p,q)$ in the stable range (for $q$ large enough) for every prime $p>3$~\cite{GOR}. The proofs of the stable model over $\Q$~\cite{BGHW,ren2026gorskyoblomkovrasmussenconjecturemathbbq} leave the integral question open.

Theorem~\ref{thm:main} realizes every finitely generated abelian group in reduced homology. In ordinary homology Corollary~\ref{cor:torsion-odd-exact} gives every finite abelian group of odd order. Taking $G_\wordset=\Z^r$ in~\eqref{eq:below-corner} gives $(\Z/2)^r$ in bidegree $(i,j-2)$. For $r\ge1$ the $r$-component unlink has $\Kh^{0,r-2}\cong\Z^r$, since exactly one circle carries the label of degree $-1$.

\begin{question}\label{q:ordinary-exact}
Does every finitely generated abelian group occur as the entire group $\Kh^{i,j}(L;\Z)$ for some link $L$ and some bidegree $(i,j)$?
\end{question}

For the links constructed here, \eqref{eq:torsion-multiplicity} gives $b=0$ if and only if $\widetilde\Kh^{i,j+1}(\assemblydiagram,w;\Z)\otimes\Z/2=0$.

\begin{question}\label{q:knots}
Can the based link in Theorem~\ref{thm:main} be chosen to be a knot?
\end{question}

The link constructed above for $\Z/13$ has $81$ components. Joining components by bands or additional twist regions introduces relations in the top homological degree. To obtain a knot this way, one would need to control how those relations affect the prescribed group.

For knots, braid index already limits what one can do with three strands. Following work of Chandler, Lowrance, Sazdanovi\'c and Summers~\cite{CLSS} and Kelom\"aki~\cite{Kelomaki2026}, Sch\"utz proved that closed $3$-braids have only $\Z/2$ torsion~\cite{Schuetz2025}. Already at braid index four, however, the $2$-primary torsion exponent is unbounded: Liu and Liu~\cite{LiuLiu2026} constructed closed $4$-braid knots with $\Z/2^r$ direct summands for every $r\ge1$. The proposed bound on torsion primes in terms of braid index~\cite{PS2014} also fails in higher braid index. For example, Mukherjee found $\Z/7$ in a knot presented as a closed $6$-braid~\cite{Mukherjee2019}. See also D\'iaz and Manch\'on~\cite{DM}.

The $\PSPACE$-completeness of detecting $p$-torsion in
Theorem~\ref{thm:intro-detection} likewise relies on links with
many components (via Theorem~\ref{thm:reduction}), leaving open the question for knots.
\begin{question}\label{q:knot-torsion-complexity}
For a fixed prime $p$, is it still $\PSPACE$-hard to detect $p$-torsion in a specified bidegree of integral Khovanov homology when the input is a knot diagram?
\end{question}

\providecommand{\bysame}{\leavevmode\hbox to3em{\hrulefill}\thinspace}
\providecommand{\MR}{\relax\ifhmode\unskip\space\fi MR }
\providecommand{\MRhref}[2]{\href{http://www.ams.org/mathscinet-getitem?mr=#1}{#2}
}
\providecommand{\href}[2]{#2}

\end{document}